\documentclass[11pt,letterpaper]{article}
\usepackage[T1]{fontenc}
\usepackage{lmodern,microtype}
\usepackage[margin=1in]{geometry}
\usepackage{amsmath,amssymb,amsthm,mathtools,mathrsfs,booktabs,array}
\usepackage[numbers,sort&compress]{natbib}
\usepackage[hidelinks]{hyperref}
\hypersetup{pdftitle={On the convergence of interface-augmented finite difference methods for elliptic interface problems},pdfauthor={Han Zhou}}
\usepackage{graphicx}
\graphicspath{{figures/}}
\usepackage{subcaption}
\usepackage{enumitem}
\usepackage{placeins}
\usepackage{stmaryrd}
\SetSymbolFont{stmry}{bold}{U}{stmry}{m}{n}
\setlist[enumerate]{itemsep=3pt,topsep=5pt}
\allowdisplaybreaks[1]\numberwithin{equation}{section}
\newtheorem{theorem}{Theorem}[section]
\newtheorem{lemma}[theorem]{Lemma}
\newtheorem{proposition}[theorem]{Proposition}

\theoremstyle{definition}
\newtheorem{assumption}[theorem]{Assumption}
\theoremstyle{remark}\newtheorem{remark}[theorem]{Remark}
\newcommand{\R}{\mathbb R}
\newcommand{\dd}{\,\mathrm d}
\newcommand{\norm}[1]{\lVert#1\rVert}

\newcommand{\jump}[1]{\llbracket#1\rrbracket}
\newcommand{\avg}[1]{\{\!\!\{#1\}\!\!\}}
\newcommand{\Lap}{\Delta}\newcommand{\Laph}{\Delta_h}
\newcommand{\cP}{\mathcal P}\newcommand{\cS}{\mathcal S}\newcommand{\cK}{\mathcal K}
\newcommand{\cT}{\mathcal T}\newcommand{\cG}{\mathcal G}\newcommand{\cN}{\mathcal N}
\newcommand{\cQ}{\mathcal Q}\newcommand{\cC}{\mathcal C}
\newcommand{\cV}{\mathcal V}\newcommand{\cL}{\mathcal L}
\newcommand{\Kh}{\cK'_h}
\newcommand{\ee}{\boldsymbol e}\newcommand{\dist}{\operatorname{dist}}
\newcommand{\trinorm}[1]{\lvert\kern-0.25ex\lvert\kern-0.25ex\lvert#1\rvert\kern-0.25ex\rvert\kern-0.25ex\rvert}

\title{On the convergence of interface-augmented finite difference\\methods for elliptic interface problems}
\author{Han Zhou\thanks{Department of Mathematics, University of
Pennsylvania, Philadelphia, PA~19104
(\texttt{hzhou24@sas.upenn.edu}).}}
\date{}
\begin{document}
\maketitle
\begin{abstract}
We analyze a class of interface-augmented finite difference methods for
elliptic interface problems with piecewise constant coefficients in two
and three dimensions. These methods use a Cartesian grid of
spacing $h$ and introduce an unknown variable on an interface mesh of
spacing $h_\Gamma$, independent of $h$. The Schur complement equation for this variable, obtained by
eliminating the grid unknowns, is a discrete analog of a second-kind
boundary integral equation (BIE). For sufficiently small $h$,
$h_\Gamma$, and $h/h_\Gamma$, we show that the BIE matrix
has an inverse bounded in the maximum norm uniformly in $h$ and
$h_\Gamma$, and that the grid solution, the interface unknown, and the
one-sided values and normal derivatives recovered on the interface have errors $O(h^2+h_\Gamma^2)$ in the maximum norm. The gradient
of the grid solution has errors of the same order in the discrete $L^2$
norm, with an extra logarithmic factor in the maximum norm. We also introduce a
reconstruction of the interface unknown at a scale $h_{\mathcal R}\ge h_\Gamma$
which gives the same convergence
with $h_{\mathcal R}$ in place of $h_\Gamma$ but relaxes the restriction
on $h/h_\Gamma$. Numerical examples in two and three dimensions, using
a Fourier filter and a deconvolved Helmholtz filter for the
reconstruction, confirm the convergence rates and the improved
conditioning.
\end{abstract}


\setcounter{tocdepth}{2}
{\small\setlength{\parskip}{0pt}\tableofcontents}
\section{Introduction}\label{sec:intro}
Elliptic interface problems govern phenomena where material properties
jump across an internal curve or surface, such as heat conduction in
composites, electrostatics with discontinuous permittivity, and the
pressure Poisson equation in two-phase flow \cite{LiIto2006}. Because
the solution is only piecewise smooth across the interface, standard
stencils lose accuracy unless they account for the jump conditions, and
when the interface moves, the elliptic solve must be repeated at every
time step.

Fitted finite element methods \cite{ChenZou1998} align the mesh with the
interface at the cost of remeshing as the geometry evolves. Unfitted
methods instead keep a fixed background mesh, typically a Cartesian grid,
and incorporate the interface into the discretization. Finite difference
schemes of this type include Peskin's immersed boundary method
\cite{Peskin2002}, Mayo's fast Poisson method for irregular regions
\cite{Mayo1984,Mayo1985}, the immersed interface method (IIM) of LeVeque
and Li \cite{LeVequeLi1994}, the ghost fluid method \cite{LiuFedkiwKang2000},
and the matched interface and boundary method
\cite{ZhouZhaoFeigWei2006}; unfitted finite element counterparts
\cite{BarrettElliott1987} include immersed finite elements
\cite{LiLinWu2003}, the Nitsche-based method of Hansbo and Hansbo
\cite{HansboHansbo2002}, and cut finite element methods
\cite{BurmanHansbo2012,BurmanClausHansboLarsonMassing2015,BurmanHansboLarsonZahedi2025}.

To retain a standard fast Poisson solver on the Cartesian grid, many
unfitted methods introduce auxiliary unknowns on or near the interface
and enforce the jump conditions through a Schur complement system after
eliminating the grid values. Early examples are capacitance matrix
methods for irregular domains
\cite{BuzbeeDorrGeorgeGolub1971,ProskurowskiWidlund1976,OLearyWidlund1979}.
Mayo \cite{Mayo1984,Mayo1985} solved a boundary integral equation by
quadrature and evaluated the resulting layer potential on a Cartesian
grid via jump corrections. For piecewise constant coefficients, Li's
augmented IIM (AIIM) \cite{Li1998,LiIto2006}
treats the normal-derivative jump as an extra unknown, while the
kernel-free boundary integral method (KFBIM) of Ying and Henriquez
\cite{YingHenriquez2007} formulates the problem as a boundary integral
equation whose integral operators are evaluated through corrected
Cartesian grid solves rather than explicit kernels (with extensions to
variable coefficients \cite{YingWang2014,YinYingZhangZhou2026}, nonlinear
equations \cite{ZhouYangYing2023}, and higher order
\cite{XieLiYing2023,ZhouYing2024}). Related ideas appear in difference
potentials \cite{Ryabenkii2002,AlbrightEpshteynMedvinskyXia2017},
boundary Lagrange multiplier fictitious-domain methods
\cite{GlowinskiPanPeriaux1994}, the explicit-jump IIM
\cite{WiegmannBube2000}, the augmented matched interface and
boundary method \cite{FengLongZhao2019}, and rigid-body immersed boundary
formulations \cite{KallemovBhallaGriffithDonev2016,LeathersGuy2024}.

Here we analyze a second-order method of AIIM and KFBIM type for
piecewise constant coefficients in $d=2,3$ dimensions. The interface
unknown is the jump in the normal derivative, viewed as the density of a
single-layer potential and stored on an interface mesh of spacing
$h_\Gamma$ independent of the grid spacing $h$. For a given
density, the $(2d+1)$-point discrete Laplacian is modified only on the
right-hand side at irregular grid nodes, and imposing the flux condition
on normal derivatives recovered from the grid solution yields a Schur
complement system for the density. Because this system discretizes a
second-kind boundary integral equation (BIE), we call it the discrete BIE
and its matrix the BIE matrix, and refer to such schemes as
interface-augmented methods.

Rigorous convergence results for interface-augmented methods remain
limited because both consistency and Schur-complement stability are
needed. When the jumps are prescribed, the grid operator is simply the
discrete Laplacian, and $O(h)$ truncation errors at irregular nodes still
produce $O(h^2)$ solution accuracy: Beale and Layton
\cite[Theorem~2.1]{BealeLayton2006} proved $O(h^2)$ pointwise accuracy
for the solution and $O(h^2|\log h|)$ for its gradient (see also
\cite{HuangLi1999,LiIto2001} for the IIM). For piecewise linear finite
elements in two dimensions, Guzm\'an, S\'anchez, and Sarkis
\cite{GuzmanSanchezSarkis2016} proved second-order accuracy at the nodes
when correction terms are added to the right-hand side. Once the normal jump becomes
an unknown, however, one also needs a bound on the inverse of the BIE
matrix that is uniform in $h$ and $h_\Gamma$.
Classical compactness or collocation arguments for second-kind integral
equations
\cite{Atkinson1997,Kress2014,ArnoldWendland1983,SaranenVainikko2002}
(and grid-based quadrature analyses such as \cite{Beale2004}) do not
apply directly because the discrete operator is defined implicitly
through a Cartesian solve on an unfitted grid. Beale and Ying
\cite{BealeYing2019} established energy-norm solvability for a
Shortley--Weller discretization of the Dirichlet Laplace problem using
discrete potential theory, an argument tied to that specific low-order
stencil. For the AIIM, Li \cite[Theorem~4.1]{Li1998} argued fixed-grid
invertibility by applying consistency to a null vector (an argument
invoked in \cite{LiJiChen2017}), though null vectors can oscillate at
the mesh scale where consistency breaks down, and uniform stability as
$h,h_\Gamma\to0$ has remained open.

Computations also show that the conditioning of the BIE matrix depends
sensitively on the mesh ratio $h/h_\Gamma$. The jump corrections explain
why. A unit nodal vector oscillating at scale $h_\Gamma$ has tangential
derivatives of size $h_\Gamma^{-1}$, which enter the quadratic jump
corrections multiplied by $h$. The high-frequency modes on the interface
are therefore resolved by the Cartesian grid solver, and hence by the
discrete integral operator, only when $h/h_\Gamma$ is small. Analogous
mesh-ratio conditions are classical for boundary Lagrange multipliers
\cite{Pitkaranta1979} and fictitious-domain methods
\cite{GiraultGlowinski1995} unless stabilized
\cite{BarbosaHughes1991,BurmanHansbo2010}, and show up in rigid-body
immersed boundary markers \cite{KallemovBhallaGriffithDonev2016}.

In this paper we prove uniform maximum-norm stability of the BIE matrix
and second-order convergence in two and three dimensions for smooth
interfaces and data, using quadratic jump corrections about any
admissible class of expansion points (including closest points). When
$h$, $h_\Gamma$, and $h/h_\Gamma$ are sufficiently small, the inverse of
the BIE matrix is uniformly bounded in the maximum norm, giving
$O(h_\Gamma^2)$ maximum-norm errors for the density, the grid solution,
and the recovered interface values and normal derivatives, along with
$O(h_\Gamma^2|\log h_\Gamma|)$ maximum-norm errors for the gradient of
the grid solution. These estimates give a theoretical justification for the
second-order accuracy observed in computations with methods of AIIM and
KFBIM type, in which the interface variable is an unknown of the
discrete problem rather than prescribed data.

To remove the mesh-ratio restriction (a practical bottleneck when moving
interfaces stretch or cluster surface nodes), we evaluate the jump
corrections from a linear reconstruction of the nodal density at a scale
$h_{\mathcal R}\ge h_\Gamma$. Whenever the reconstruction satisfies natural
inverse and second-order approximation bounds at scale $h_{\mathcal R}$,
the stability and convergence theorem carries over with $h_{\mathcal R}$
replacing $h_\Gamma$, shifting the smallness condition from $h/h_\Gamma$
to $h/h_{\mathcal R}$. Choosing $h_{\mathcal R}=\max\{h_\Gamma,h/c\}$
with a suitable constant $c$ makes the method unconditionally stable across
all mesh ratios with $O(h^2+h_\Gamma^2)$ errors. In the numerical
examples we use two filters for the reconstruction: a Fourier filter on
curves, and a deconvolved Helmholtz filter on both curves and surfaces.

Our stability proof perturbs a reference matrix obtained by replacing the
discrete adjoint double-layer operator with the continuous operator
$\cK'$ acting on reconstructed densities and sampled at the interface
nodes. Unique solvability of the continuous BIE gives a uniform inverse
bound for the reference matrix once $h_{\mathcal R}$ is small. Bounding
the discrepancy between the discrete and continuous operators in terms of
$h$ times surface-gradient and H\"older norms of the reconstructed
density, using single-layer H\"older regularity
\cite{Miranda1965,Lanza2024} and the asymptotics of the discrete
free-space Green function \cite{LawlerLimic2010}, and applying the
reconstruction inverse estimate
makes the matrix difference small in powers of $h$ and
$h/h_{\mathcal R}$, closing a Neumann series argument. Combining
stability with prescribed-jump consistency yields the error estimates;
summing the discrete Green function directly over near-interface grid
layers also sharpens \cite{BealeLayton2006} by eliminating the
logarithmic factor from the recovered normal derivatives.

The remainder of the paper is organized as follows.
Section~\ref{sec:method} presents the method and the main theorem.
Sections~\ref{sec:preliminaries} and~\ref{ca:section} give the estimates
for the layer potentials, the discrete Green function, and the corrected
Cartesian grid solver. Section~\ref{sec:stability} proves the stability
of the BIE matrix and the main theorem. Section~\ref{sec:checks} reports
numerical experiments, and Section~\ref{sec:scope} contains concluding
remarks. Appendix~\ref{app:filters} verifies the assumption on the
reconstruction for the two filters in two dimensions.
\section{The method and main results}\label{sec:method}

\subsection{The interface problem and its integral formulation}\label{sec:problem}
Let $\Omega=\prod_{a=1}^d(0,L_a)$ with $d\in\{2,3\}$ be a box, and let
$\Gamma\Subset \Omega$ be a closed embedded surface enclosing $\Omega^-$,
with exterior region $\Omega^+=\Omega\setminus\overline{\Omega^-}$. The unit
normal $n$ points from $\Omega^-$ to $\Omega^+$, and
$\partial_n v=n\cdot\nabla v$ denotes the normal derivative. For a
piecewise continuous function $v$ with restrictions $v^\pm$ to
$\Omega^\pm$, we write $\jump{v}=v^+-v^-$ and
$\avg{v}=(v^++v^-)/2$ on $\Gamma$. Given constants $\beta^\pm>0$
and boundary data $u_{\partial\Omega}$ on $\partial\Omega$, we consider
the interface problem
\begin{equation}\label{eq:physical}
 \begin{aligned}
 \nabla\cdot(\beta^\pm\nabla u^\pm)&=f^\pm
                    &&\text{in }\Omega^\pm,\\
 \jump{u}&=g,\qquad \jump{\beta \partial_n u}=j&&\text{on }\Gamma,\\
 u&=u_{\partial\Omega}&&\text{on }\partial\Omega.
 \end{aligned}
\end{equation}
Throughout the paper, $\Gamma$ is $C^{4,\alpha}$ for a fixed
$0<\alpha<1$. Because $\Gamma$ is compact, embedded, and strictly inside
$\Omega$, it has a positive tubular radius and sits a positive distance
from $\partial\Omega$. We fix a finite cover of $\Gamma$ by graph charts,
each an open ball in which $\Gamma$ is the graph $x_d=\omega(x')$ of a
$C^{4,\alpha}$ function in local Cartesian coordinates $x=(x',x_d)$.

Let $\delta_y$ be the Dirac delta at $y$, let $G_0$ be the
free-space Green function, the fundamental solution satisfying
$\Lap G_0=\delta_0$, that is, $G_0(z)=(2\pi)^{-1}\log|z|$ for $d=2$ and
$G_0(z)=-(4\pi|z|)^{-1}$ for $d=3$, and let $G_\Omega$ be the Dirichlet
Green function of the box,
$\Lap G_\Omega(\cdot,y)=\delta_y$ for $y\in \Omega$, so that
$G_\Omega(x,y)-G_0(x-y)$ is harmonic in $x\in \Omega$. For a density
$q$ on $\Gamma$, the single-layer potential $\cS q$ and the adjoint
double-layer operator $\cK'$ are
\begin{equation}\label{eq:singlelayer}
 \cS q(x)=\int_\Gamma G_\Omega(x,y)q(y)\dd S_y,\qquad
 \cK'q(x)=\int_\Gamma n(x)\cdot\nabla_xG_\Omega(x,y)q(y)\dd S_y,
\end{equation}
for $x\in \Omega$ and $x\in\Gamma$, respectively. The potential $\cS q$
is harmonic on each side of $\Gamma$, continuous across $\Gamma$, and
zero on $\partial\Omega$. When $q$ is H\"older continuous, its one-sided
normal derivatives satisfy the jump relations
$\partial_n(\cS q)^\pm=\cK'q\pm\tfrac12q$ on $\Gamma$, giving
$\jump{\partial_n\cS q}=q$ and $\avg{\partial_n\cS q}=\cK'q$.

Setting $\tilde f^\pm=f^\pm/\beta^\pm$, we split $u$ into a particular
solution $u_0$ with zero normal-derivative jump,
\[
 \Lap u_0^\pm=\tilde f^\pm,\qquad \jump{u_0}=g,\qquad \jump{\partial_n u_0}=0,
 \qquad u_0|_{\partial\Omega}=u_{\partial\Omega},
\]
and a single-layer potential whose density $\varphi$ is the unknown jump
in $\partial_n u$:
\begin{equation}\label{eq:potentialdecomp}
 \varphi=\jump{\partial_n u},\qquad u=u_0+\cS\varphi .
\end{equation}
With the average coefficient
$\overline\beta=(\beta^++\beta^-)/2$, the contrast
$\theta=(\beta^+-\beta^-)/(\beta^++\beta^-)$, and the common normal
derivative $\zeta=\partial_n u_0^+=\partial_n u_0^-$ of $u_0$,
the representation \eqref{eq:potentialdecomp} gives
$\avg{\partial_n u}=\zeta+\cK'\varphi$. Since
$\beta^\pm=\overline\beta(1\pm\theta)$, any pair of functions $w^\pm$ on
$\Gamma$ satisfies the algebraic identity
\begin{equation}\label{eq:flux-identity}
 \jump{\beta w}=\overline\beta\bigl(\jump{w}+2\theta\avg{w}\bigr).
\end{equation}
Taking $w=\partial_n u$ turns the flux condition
$\jump{\beta\partial_n u}=j$ into the second-kind integral equation
\begin{equation}\label{eq:continuousBIE}
 \mathcal A\varphi=(I+2\theta\cK')\varphi=b,\qquad
 b=j/\overline\beta-2\theta\zeta .
\end{equation}

Equivalently, we can keep $u$ and $\varphi$ coupled. Let
$v=\cP(\tilde f,g,q;v_{\partial\Omega})$ denote the solution of the
Poisson interface problem with prescribed jumps,
\begin{equation}\label{eq:aux}
 v=\cP(\tilde f,g,q;v_{\partial\Omega}):\qquad
 \Lap v^\pm=\tilde f^\pm,\quad \jump{v}=g,\quad \jump{\partial_n v}=q,
 \quad v|_{\partial\Omega}=v_{\partial\Omega}.
\end{equation}
Then $u_0=\cP(\tilde f,g,0;u_{\partial\Omega})$ and
$\cS q=\cP(0,0,q;0)$, so $(u,\varphi)$ solves the augmented system
\begin{equation}\label{eq:continuous-augmented}
 u=\cP(\tilde f,g,\varphi;u_{\partial\Omega}),\qquad
 \varphi+2\theta\avg{\partial_n u}=j/\overline\beta,
\end{equation}
whose Schur complement after eliminating $u$ is \eqref{eq:continuousBIE}.
In this form, $\cK'q=\avg{\partial_n\cS q}$ is applied without an
explicit kernel: one solves a Poisson problem with normal jump $q$ and
takes the average normal derivative on $\Gamma$.

\subsection{Numerical method}\label{sec:numerical-method}

\begin{figure}[!htbp]\centering
\begin{subfigure}[t]{0.24\linewidth}\includegraphics[width=\linewidth]{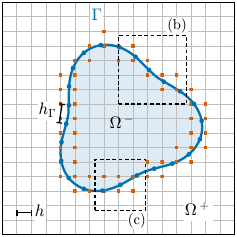}\caption{}\label{fig:method-meshes}\end{subfigure}\hfill
\begin{subfigure}[t]{0.24\linewidth}\includegraphics[width=\linewidth]{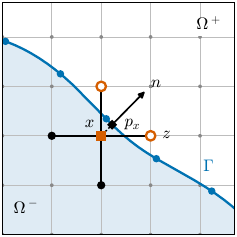}\caption{}\label{fig:method-stencil}\end{subfigure}\hfill
\begin{subfigure}[t]{0.24\linewidth}\includegraphics[width=\linewidth]{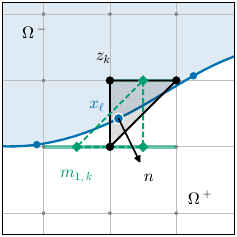}\caption{}\label{fig:method-recovery}\end{subfigure}\hfill
\begin{subfigure}[t]{0.24\linewidth}\includegraphics[width=\linewidth]{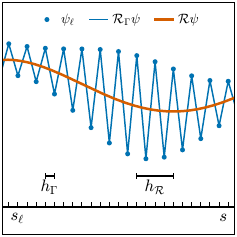}\caption{}\label{fig:method-reconstruction}\end{subfigure}
\caption{The method for $d=2$. (a) The Cartesian grid, the interface
mesh, and the irregular grid nodes (squares). (b) The stencil of an
irregular node $x$ and its expansion point $p_x$. (c) The grid nodes
$z_k$ and edge midpoints $m_{1,k}$ used for the recovery at an interface
node $x_\ell$. (d) An oscillating nodal vector $\psi$, its interpolant
$\mathcal R_\Gamma\psi$, and its reconstruction $\mathcal R\psi$ with
the Fourier filter.}\label{fig:method}
\end{figure}

We discretize \eqref{eq:continuous-augmented} with corrected finite
differences on a Cartesian grid and represent the density on an
independent interface mesh (Figure~\ref{fig:method}).

\subsubsection{The Cartesian grid and the interface mesh}\label{sec:triangles}
We place a uniform Cartesian grid $h\mathbb Z^d$ on $\Omega$, where each
$L_a$ is an integer multiple of the spacing $h$. We assume
$h\le\tfrac12$ throughout, so that $|\log h|\ge\log2$. The sets of grid
nodes in $\overline\Omega$, $\Omega$, and $\partial\Omega$ are denoted by
$\overline{\Omega_h}$, $\Omega_h$, and $\partial\Omega_h$. Each grid
node or edge midpoint $z$ is assigned the side $\sigma(z)\in\{-,+\}$ of
the region $\Omega^\pm$ that contains it; points on $\Gamma$ are
assigned a fixed side. We set $\chi(z)=1$ if $\sigma(z)=+$ and
$\chi(z)=0$ otherwise.

For $d=2$, let $x(s)$ be the parametrization of $\Gamma$ by arclength
$s\in[0,|\Gamma|]$. We place $M$ equally spaced nodes
$x_\ell=x(s_\ell)$ at $s_\ell=\ell h_\Gamma$, where
$h_\Gamma=|\Gamma|/M$. For a vector of nodal values
$\psi=(\psi_\ell)_{\ell=1}^M$, let $\mathcal R_\Gamma\psi$ be the
periodic piecewise linear interpolant in $s$. Let $\partial_s$ denote
the arclength derivative. At the nodes, we define the derivative of
$\mathcal R_\Gamma\psi$ by the centered difference
\begin{equation}\label{eq:nodal-derivative}
 \partial_s(\mathcal R_\Gamma\psi)(s_\ell)
 =\frac{\psi_{\ell+1}-\psi_{\ell-1}}{2h_\Gamma}.
\end{equation}
The surface gradient of a function $q$ on $\Gamma$ is
$\nabla_\Gamma q=\partial_sq\,\partial_sx$.

For $d=3$, let $\widehat\Gamma$ be a conforming triangulation inscribed
in $\Gamma$, with vertices $x_\ell\in\Gamma$, $1\le\ell\le M$. Its flat
triangles are shape regular and quasiuniform, with diameters in
$[c_Kh_\Gamma,h_\Gamma]$. Functions on $\widehat\Gamma$ are lifted to
$\Gamma$ by a bijective map $\pi_{h_\Gamma}:\widehat\Gamma\to\Gamma$
that fixes the vertices, so that the lifted triangles partition
$\Gamma$. On each flat triangle $K$, we assume that $\pi_{h_\Gamma}$ and
$\pi_{h_\Gamma}^{-1}$ have uniformly bounded tangential first
derivatives and that $\pi_{h_\Gamma}$ has uniformly bounded second
derivatives. The nearest-point projection is such a lift when $\Gamma$
is $C^3$. Piecewise linear interpolation on $\Gamma$ is defined by
\[
 (\mathcal R_\Gamma\psi)(\pi_{h_\Gamma}(y))
 =\sum_{x_\ell\in K}\lambda_{K,\ell}(y)\psi_\ell,\qquad y\in K,
\]
where $\lambda_{K,\ell}$ are the barycentric coordinates on $K$. The
constant $c_K$, the shape-regularity constant, and the bounds for the
derivatives of $\pi_{h_\Gamma}$ are the same for all interface meshes
considered.

In both dimensions, $\cQ_\Gamma$ denotes sampling at the interface
nodes, $(\cQ_\Gamma f)_\ell=f(x_\ell)$, so that
$\cQ_\Gamma \mathcal R_\Gamma=I$. The second-derivative jump relations
involve the shape operator $\mathsf B=-\nabla_\Gamma n$, extended to
$\R^d$ by $\mathsf Bn=0$. For $d=2$,
$\mathsf B=(n\cdot \partial_s^2x)\,\partial_sx\otimes \partial_sx$, where
$n\cdot \partial_s^2x$ is the signed curvature. Only the density is
interpolated on the interface mesh. The geometric quantities (the normal
$n$, the shape operator $\mathsf B$, the sides of the grid nodes, and
the expansion points) are taken from $\Gamma$ itself.

A density such as $\mathcal R_\Gamma\psi$ is continuous on $\Gamma$ and
$C^1$ on each cell of a fixed partition of $\Gamma$, which depends on
the mesh and has piecewise $C^1$ cell boundaries. Such a density is
Lipschitz when its surface gradients on the cells are bounded. The jump
corrections and the recovery formulas evaluate $\nabla_\Gamma q$ at
arbitrary points of $\Gamma$. On the cell boundaries we therefore define
$\nabla_\Gamma q$ as a fixed convex combination of the tangential
gradients on the adjacent cells. For $\mathcal R_\Gamma$ in $d=2$, equal
weights give \eqref{eq:nodal-derivative}; for a sum of densities we use
a common refinement of their partitions. The gradient defined in this
way is single valued and linear in $q$, agrees with the classical
surface gradient for smooth functions, and does not increase
$\|\nabla_\Gamma q\|_{\infty,\Gamma}$.
\subsubsection{Corrected Cartesian grid solver}\label{sec:solver}

Given the data $(\tilde f,g,q;v_{\partial\Omega})$ of \eqref{eq:aux},
the grid approximation $v_h=\cP_h(\tilde f,g,q;v_{\partial\Omega})$ is
the solution of
\begin{equation}\label{eq:poisson}
 \Laph v_h=\tilde f_h+\cC_h(\tilde f,g,q)\quad\text{in }\Omega_h,\qquad
 v_h|_{\partial\Omega_h}=v_{\partial\Omega}.
\end{equation}
Here $\tilde f_h$ is the restriction of $\tilde f$ to $\Omega_h$,
$\cC_h$ is the jump correction defined below, and $\Laph$ is the
standard $(2d+1)$-point Laplacian. With $\ee_a$ the $a$th coordinate
unit vector and $z\sim x$ denoting the $2d$ neighbors $x\pm h\ee_a$ of
$x$,
\begin{equation}\label{eq:lapgrid}
 \Laph v_h(x)=h^{-2}\sum_{z\sim x}(v_h(z)-v_h(x)).
\end{equation}
Throughout, grid functions and difference operators carry the subscript
$h$, and $I$ denotes the identity on the space in question.

Near a point $p\in\Gamma$, we approximate the jump across $\Gamma$ of a
smooth solution $v$ of \eqref{eq:aux} by its quadratic Taylor polynomial
$J_p^{(2)}$ at $p$, or by the affine part $J_p^{(1)}$:
\begin{align}
 J_p^{(2)}(z)&=g(p)+\jump{\nabla v}(p)\cdot(z-p)
                 +\tfrac12(z-p)^T\jump{\nabla^2v}(p)(z-p),\label{eq:J2}\\
 J_p^{(1)}(z)&=g(p)+\jump{\nabla v}(p)\cdot(z-p).\label{eq:J1}
\end{align}
Since $n\cdot\jump{\nabla v}=q$ and
$\operatorname{tr}\jump{\nabla^2v}=\jump{\tilde f}$, the polynomial
$J_p^{(2)}$ reproduces the prescribed jumps at $p$:
$J_p^{(2)}(p)=g(p)$, $\partial_n J_p^{(2)}(p)=q(p)$, and
$\Lap J_p^{(2)}(p)=\jump{\tilde f}(p)$.

Let $S_x=\{x,x\pm h\ee_a:1\le a\le d\}$ be the stencil of a node
$x\in\Omega_h$. We call $x$ an irregular node if $\chi$ is not constant
on $S_x$, and a regular node otherwise. For each irregular node we fix
an expansion point $p_x\in\Gamma$ within $O(h)$ of $S_x$, chosen
independently of the data and the density
(Figure~\ref{fig:method-stencil}). In \eqref{eq:lapgrid} we replace each
neighbor value $v_h(z)$ by $v_h(z)+(\chi(x)-\chi(z))J_{p_x}^{(2)}(z)$,
which shifts the values across $\Gamma$ to the side of $x$. Moving the
added terms to the right-hand side gives the correction
\begin{equation}\label{eq:source}
 \cC_h(\tilde f,g,q)(x)=h^{-2}\sum_{z\sim x}
       (\chi(z)-\chi(x))J_{p_x}^{(2)}(z)
\end{equation}
at an irregular node, and we set $\cC_h(x)=0$ at a regular node. Since
the correction enters only the right-hand side, solving
\eqref{eq:poisson} amounts to inverting the standard discrete Laplacian
with Dirichlet boundary conditions. The local truncation error is
$O(h^2)$ at regular nodes and $O(h)$ at irregular nodes, and this is
enough for $v_h$ to be accurate to $O(h^2)$
(Proposition~\ref{ca:prop:prescribed}).

To express $\jump{\nabla v}$ and $\jump{\nabla^2v}$ in terms of the data
$(\tilde f,g,q)$, we recall the standard jump relations in tangential
and normal components \cite{LiIto2006}, \cite[Section~5]{XuWang2006}.
Let $\mathsf P=I-n\otimes n$ be the tangential projection, and let
$\mathsf B$ be the shape operator of Section~\ref{sec:triangles}. Let
$\nabla_\Gamma^2$ denote the surface Hessian, regarded as a symmetric
bilinear form on the tangent plane and extended by zero along $n$, and
let $\Delta_\Gamma=\operatorname{tr}\nabla_\Gamma^2$ be the
Laplace--Beltrami operator.

\begin{lemma}\label{lem:jets}
Let $v$ solve \eqref{eq:aux}, with one-sided restrictions that are $C^2$
up to $\Gamma$. Then the jumps $\jump{\nabla v}$ and $\jump{\nabla^2v}$ satisfy
\begin{equation}\label{eq:jets}
 \begin{aligned}
 \jump{\nabla v}&=\nabla_\Gamma g+qn,\\
 \mathsf P\jump{\nabla^2v}\mathsf P&=\nabla_\Gamma^2g-q\mathsf B,\\
 \mathsf P\jump{\nabla^2v} n&=\nabla_\Gamma q+\mathsf B\nabla_\Gamma g,\\
 n^T\jump{\nabla^2v} n&=\jump{\tilde f}-\Delta_\Gamma g+q\,\operatorname{tr}\mathsf B.
 \end{aligned}
\end{equation}
\end{lemma}

\begin{proof}
Splitting $\jump{\nabla v}$ into its tangential part
$\nabla_\Gamma\jump{v}=\nabla_\Gamma g$ and normal part
$\jump{\partial_n v}=q$ gives the first identity.

For the tangential-tangential block, let $w$ be $C^2$ up to $\Gamma$ on
one side, and let $\boldsymbol t_1,\boldsymbol t_2$ be tangent vector
fields with ambient derivative $\partial_{\boldsymbol t_1}\boldsymbol t_2$
and tangential covariant derivative
$\nabla_{\boldsymbol t_1}\boldsymbol t_2
=\mathsf P \partial_{\boldsymbol t_1}\boldsymbol t_2$. Differentiating
$\boldsymbol t_2\cdot n=0$ along $\boldsymbol t_1$ and using
$\partial_{\boldsymbol t_1}n=-\mathsf B\boldsymbol t_1$ gives the normal
component
$(\partial_{\boldsymbol t_1}\boldsymbol t_2)\cdot n
=\boldsymbol t_2\cdot\mathsf B\boldsymbol t_1$. Since the surface Hessian
acts by
\[
 \nabla_\Gamma^2w(\boldsymbol t_1,\boldsymbol t_2)
 =\partial_{\boldsymbol t_1}(\partial_{\boldsymbol t_2}w)
 -(\nabla_{\boldsymbol t_1}\boldsymbol t_2)\cdot\nabla_\Gamma w ,
\]
decomposing $\partial_{\boldsymbol t_1}\boldsymbol t_2$ into tangential
and normal parts yields
\[
 \begin{aligned}
 \nabla^2w(\boldsymbol t_1,\boldsymbol t_2)
 &=\partial_{\boldsymbol t_1}(\partial_{\boldsymbol t_2}w)
   -(\partial_{\boldsymbol t_1}\boldsymbol t_2)\cdot\nabla w\\
 &=\partial_{\boldsymbol t_1}(\partial_{\boldsymbol t_2}w)
   -(\nabla_{\boldsymbol t_1}\boldsymbol t_2)\cdot\nabla w
   -(\boldsymbol t_2\cdot\mathsf B\boldsymbol t_1)\,\partial_n w\\
 &=\nabla_\Gamma^2w(\boldsymbol t_1,\boldsymbol t_2)
   -(\boldsymbol t_2\cdot\mathsf B\boldsymbol t_1)\,\partial_n w ,
 \end{aligned}
\]
or $\nabla_\Gamma^2w=\mathsf P \nabla^2w\,\mathsf P+\partial_n w\,\mathsf B$.
Subtracting the two one-sided identities gives
$\nabla_\Gamma^2g=\mathsf P\jump{\nabla^2v}\mathsf P+q\mathsf B$.

For the mixed block, differentiating $q=n\cdot\jump{\nabla v}$ along a
tangent vector $\boldsymbol t$ and using the symmetry of $\mathsf B$ and
$\jump{\nabla^2v}$ gives
\[
 \partial_{\boldsymbol t}q=(\partial_{\boldsymbol t}n)\cdot\jump{\nabla v}+n\cdot\jump{\nabla^2v}\boldsymbol t
   =-\boldsymbol t\cdot\mathsf B\jump{\nabla v}+\boldsymbol t\cdot\jump{\nabla^2v} n .
\]
Because $\mathsf Bn=0$, the first relation reduces
$\mathsf B\jump{\nabla v}$ to $\mathsf B\nabla_\Gamma g$, leaving
$\nabla_\Gamma q=\mathsf P\jump{\nabla^2v} n-\mathsf B\nabla_\Gamma g$.

Finally, we take the trace and use
$\operatorname{tr}\jump{\nabla^2v}=\jump{\Lap v}=\jump{\tilde f}$ and the
second identity:
\[
 n^T\jump{\nabla^2v} n=\operatorname{tr}\jump{\nabla^2v}-\operatorname{tr}(\mathsf P\jump{\nabla^2v}\mathsf P)
 =\jump{\tilde f}-\Delta_\Gamma g+q\operatorname{tr}\mathsf B .
 \qedhere
\]
\end{proof}

For the data $(0,0,q)$ of the single-layer potential $\cS q$,
Lemma~\ref{lem:jets} reduces to
\[
 \jump{\nabla v}=qn,\qquad \mathsf P\jump{\nabla^2v}\mathsf P=-q\mathsf B,\qquad
 \mathsf P\jump{\nabla^2v} n=\nabla_\Gamma q,\qquad
 n^T\jump{\nabla^2v} n=q\operatorname{tr}\mathsf B .
\]
Thus $J_p^{(2)}$ depends only on $q(p)$ and $\nabla_\Gamma q(p)$. With
$r=z-p$, and with $n$, $\mathsf P$, and $\mathsf B$ evaluated at $p$,
\begin{equation}\label{eq:layer-polynomial}
 J_p^{(2)}(z)
 =\left[n\cdot r+\tfrac12\bigl(
         \operatorname{tr}\mathsf B\,(n\cdot r)^2-(\mathsf Pr)^T\mathsf B\,\mathsf Pr\bigr)\right]q(p)
       +(n\cdot r)\,\mathsf Pr\cdot\nabla_\Gamma q(p).
\end{equation}

The recovery of the gradient in Section~\ref{sec:recovery} also uses
corrected differences on grid edges. An edge with endpoints $z_\pm$ and
midpoint $m=(z_-+z_+)/2$ has the stencil $S_m=\{z_-,m,z_+\}$. We call it
an irregular edge if $\chi$ is not constant on $S_m$, and a regular edge
otherwise. To each irregular edge we assign an expansion point
$p_m\in\Gamma$ within $O(h)$ of $S_m$, for example the closest point on
$\Gamma$ or a point where the edge crosses $\Gamma$.
\subsubsection{Recovery of interface values and derivatives}\label{sec:recovery}

To recover the one-sided values of $v_h$ at a point $x\in\Gamma$, we
choose grid nodes $z_0,\ldots,z_d$ that form a simplex around $x$, with
barycentric weights $\lambda_k$ such that
\begin{equation}\label{eq:weights}
 \lambda_k\ge0,\qquad \sum_k\lambda_k=1,\qquad
       \sum_k\lambda_kz_k=x,\qquad |z_k-x|\le C_\lambda h .
\end{equation}
Here $C_\lambda$ is a fixed constant, and the nodes are chosen by a rule
that does not depend on the data. For instance, the Kuhn triangulation
of the grid cell containing $x$ gives $C_\lambda=\sqrt d$. Before
interpolating, we shift each vertex value to the side
$\sigma\in\{-,+\}$ with the affine polynomial $J_x^{(1)}$. With
$\chi_-=0$ and $\chi_+=1$, this defines
\begin{equation}\label{eq:T}
 \cT_h^\sigma[v_h;\tilde f,g,q](x)
   =\sum_k\lambda_k\left\{
       v_h(z_k)+(\chi_\sigma-\chi(z_k))J_x^{(1)}(z_k)\right\}.
\end{equation}
Leaving out the quadratic terms of the jump changes the result by
$O(h^2)$, so the recovered values remain second-order accurate.

For the gradient, let $E_h^a$ be the set of midpoints $m$ of the grid
edges $[z_-,z_+]$ with $z_\pm=m\pm h\ee_a/2\in\overline{\Omega_h}$; at
nodes on $\partial\Omega_h$ the boundary data are used. On $E_h^a$, the
difference quotient $\partial_{h,a}v_h(m)=(v_h(z_+)-v_h(z_-))/h$ is the
$a$th component of the uncorrected differences
$\nabla_h=(\partial_{h,1},\ldots,\partial_{h,d})$. Shifting $v_h(z_\pm)$
to the side of $m$ with $J_{p_m}^{(2)}$ gives the corrected differences
$\widehat\nabla_h=(\widehat\partial_{h,1},\ldots,\widehat\partial_{h,d})$,
\begin{equation}\label{eq:edge}
 \widehat\partial_{h,a}[v_h;\tilde f,g,q](m)
 =\partial_{h,a}v_h(m)
 +\frac{
   (\chi(m)-\chi(z_+))J_{p_m}^{(2)}(z_+)
  -(\chi(m)-\chi(z_-))J_{p_m}^{(2)}(z_-)}h .
\end{equation}
On a regular edge the corrected difference equals
$\partial_{h,a}v_h(m)$. The definition makes sense even if $\Gamma$
crosses the edge more than once.

For small $h$, the interface stays away from $\partial\Omega$. For each
component $a$ we can therefore choose edge midpoints
$m_{a,0},\ldots,m_{a,d}\in E_h^a$ and barycentric weights $\mu_{a,k}$
around $x$ that satisfy \eqref{eq:weights}, for example from a Kuhn
simplex of the staggered grid of midpoints
(Figure~\ref{fig:method-recovery}). The same stencil is used on both
sides $\sigma=\pm$. We shift each $\widehat\partial_{h,a}v_h(m_{a,k})$
to the side $\sigma$ with $\partial_aJ_x^{(2)}(m_{a,k})$ and obtain the
recovered gradient
$\cG_h^\sigma=(\cG_{h,1}^\sigma,\ldots,\cG_{h,d}^\sigma)$ and the
recovered normal derivative:
\begin{align}
 \cG_{h,a}^\sigma[v_h;\tilde f,g,q](x)
   &=\sum_k\mu_{a,k}\left\{
       \widehat\partial_{h,a}[v_h;\tilde f,g,q](m_{a,k})
       +(\chi_\sigma-\chi(m_{a,k}))
                    \partial_aJ_x^{(2)}(m_{a,k})\right\},
       \label{eq:Gtrace}\\
 \cN_h^\sigma[v_h;\tilde f,g,q](x)
   &=n(x)\cdot\cG_h^\sigma[v_h;\tilde f,g,q](x).
       \label{eq:Ntrace}
\end{align}
All recovery operators are jointly linear in $v_h$ and
$(\tilde f,g,q)$. We drop the data arguments when they are clear from
the context.

Since the two sides $\sigma=\pm$ use the same weights and stencils, the
grid values cancel in the jumps across $\Gamma$. What remains is the
barycentric interpolation of the affine polynomials $J_x^{(1)}$ and
$\partial_aJ_x^{(2)}$, which is exact:
\[
 \begin{gathered}
 \jump{\cT_hv_h}(x)=\sum_k\lambda_kJ_x^{(1)}(z_k)=J_x^{(1)}(x)=g(x),\\
 \jump{\cG_{h,a}v_h}(x)=\sum_k\mu_{a,k}\,\partial_aJ_x^{(2)}(m_{a,k})
 =\partial_aJ_x^{(2)}(x).
 \end{gathered}
\]
Moreover,
$\nabla J_x^{(2)}(x)=\jump{\nabla v}(x)=\nabla_\Gamma g(x)+q(x)n(x)$ by
\eqref{eq:jets}. Hence the recovered values and derivatives satisfy the
jump relations exactly at every point of $\Gamma$, including the cell
boundaries, where both sides use the same assigned surface gradient:
\begin{equation}\label{eq:recovered-jumps}
 \jump{\cT_hv_h}=g,\qquad
 \jump{\cG_hv_h}=\nabla_\Gamma g+qn,\qquad
 \jump{\cN_hv_h}=q
 \quad\text{on }\Gamma .
\end{equation}
\subsubsection{Reconstruction and filtering of the density}\label{sec:reconstruction}\label{fi:sec:assumption}

The discrete unknown is a vector $\psi\in\R^M$ of values at the
interface nodes, but the jump corrections \eqref{eq:layer-polynomial}
need a density defined on all of $\Gamma$, together with its surface
gradient. We obtain this density from $\psi$ by a linear reconstruction
operator $\mathcal R:\mathbb R^M\to C(\Gamma)$. The reconstructed density
$\mathcal R\psi$ is piecewise $C^1$ on a fixed partition of $\Gamma$, as
in Section~\ref{sec:triangles}.

The simplest choice is piecewise linear interpolation,
$\mathcal R=\mathcal R_\Gamma$. When the interface mesh is much finer
than the Cartesian grid, however, $\mathcal R_\Gamma\psi$ can oscillate
at the scale $h_\Gamma$, which the Cartesian grid cannot resolve. Its
surface gradient is then of size $h_\Gamma^{-1}\|\psi\|_\infty$ and
enters the jump corrections multiplied by $h$, so the corrections grow
with $h/h_\Gamma$, and this degrades the stability of the method. We
therefore also consider reconstructions that vary only at a chosen scale
$h_{\mathcal R}\ge h_\Gamma$, obtained with a filter of width
$h_{\mathcal R}$ (Figure~\ref{fig:method-reconstruction}). We take
\begin{equation}\label{eq:filt-definition}
 h_{\mathcal R}=\max\{h_\Gamma,h/c\}
\end{equation}
with a constant $c>0$, so that $h/h_{\mathcal R}\le c$ whatever the
mesh ratio $h/h_\Gamma$.

For $d=2$, functions on the closed curve $\Gamma$ are periodic in the
arclength and have Fourier series, so the natural choice is a Fourier
filter. We set $\mathcal R=\mathcal F \mathcal R_\Gamma$, where
$\mathcal F$ multiplies the Fourier coefficient at the wavenumber
$\xi_k=2\pi k/|\Gamma|$ by $w(h_{\mathcal R}\xi_k)$. The profile $w$ is
smooth and even. It equals one for $|\xi|\le1/2$, vanishes for
$|\xi|\ge1$, and in between is given by
\begin{equation}\label{eq:filt-profile}
 w(\xi)=\frac{\mathrm e^{-1/(2-2|\xi|)}}
 {\mathrm e^{-1/(2|\xi|-1)}+\mathrm e^{-1/(2-2|\xi|)}}
 \qquad(1/2<|\xi|<1).
\end{equation}

On a surface in three dimensions there is no Fourier series, and we need
a filter that is defined on the interface mesh itself. We use a
deconvolved Helmholtz filter. Let $M_{\Gamma}$ and $S_{\Gamma}$ be the
consistent mass matrix and the stiffness matrix of the piecewise linear
finite elements on the interface mesh, assembled on the flat triangles
of $\widehat\Gamma$, and set
\begin{equation}\label{eq:helmholtz-two}
 H=(M_{\Gamma}+h_{\mathcal R}^2S_{\Gamma})^{-1}M_{\Gamma},
 \qquad
 \mathcal R\psi=\mathcal R_\Gamma(2H-H^2)\psi.
\end{equation}
The matrix $H$ discretizes the Helmholtz filter
$(I-h_{\mathcal R}^2\Delta_\Gamma)^{-1}$, which damps oscillations at
scales below $h_{\mathcal R}$, and $2H-H^2$ is its first van Cittert
approximate deconvolution \cite{BerselliLewandowski2012}. The
deconvolution makes the filter more accurate on smooth densities. On a
generalized eigenvector $S_{\Gamma} v=\lambda M_{\Gamma} v$, the matrix
$H$ acts as $(1+h_{\mathcal R}^2\lambda)^{-1}$, which differs from one
by $O(h_{\mathcal R}^2\lambda)$ at low frequencies, whereas $2H-H^2$
acts as
$1-h_{\mathcal R}^4\lambda^2/(1+h_{\mathcal R}^2\lambda)^2$, which
differs from one only by $O(h_{\mathcal R}^4\lambda^2)$. The same
definition can be used on the interface mesh of a curve, and we use it
for $d=2$ as well.

Other reconstructions at the scale $h_{\mathcal R}$ could be used
instead, for example piecewise linear interpolation on a coarser
interface mesh. We do not consider them here.

\subsubsection{The augmented system and the discrete BIE}\label{sec:schur}

To discretize \eqref{eq:continuous-augmented}, let
$\avg{\cN_h}=\tfrac12(\cN_h^++\cN_h^-)$ be the average of the recovered
normal derivatives. We seek a nodal vector $\psi\in\R^M$ and a grid
function $v_h$ on $\overline{\Omega_h}$ such that
\[
 v_h=\cP_h(\tilde f,g,\mathcal R\psi;u_{\partial\Omega}),\qquad
 \psi+2\theta \cQ_\Gamma
       \avg{\cN_h}[v_h;\tilde f,g,\mathcal R\psi]
       =\cQ_\Gamma(j/\overline\beta).
\]
The reconstruction $\mathcal R$ enters only through the Poisson solve
and the recovery of the normal derivative. The term $\psi$ itself is not
filtered, so the system keeps its second-kind form on $\R^M$.

To eliminate $v_h$, let
$u_{0,h}=\cP_h(\tilde f,g,0;u_{\partial\Omega})$ be the discrete analog
of $u_0$, with the average normal derivative
$\zeta_h=\avg{\cN_h}[u_{0,h};\tilde f,g,0]$, and define the discrete
single-layer potential $\cS_h$ and the discrete adjoint double-layer
operator $\Kh$ by
\begin{equation}\label{eq:Kh}
 \cS_hq=\cP_h(0,0,q;0),\qquad
 \Kh q=\avg{\cN_h}[\cS_hq;0,0,q].
\end{equation}
By linearity, $v_h=u_{0,h}+\cS_h\mathcal R\psi$ and
$\avg{\cN_h}[v_h;\tilde f,g,\mathcal R\psi]=\zeta_h+\Kh\mathcal R\psi$.
The second equation then becomes the discrete BIE for the nodal density
$\varphi_h$, from which the grid solution $u_h$ is obtained:
\begin{equation}\label{eq:reconstruction-system}
 \begin{aligned}
 A_h&=I+2\theta \cQ_\Gamma\Kh\mathcal R,
       &A_h\varphi_h&=b_h,\\
 b_h&=\cQ_\Gamma(j/\overline\beta)-2\theta \cQ_\Gamma\zeta_h,
       &u_h&=u_{0,h}+\cS_h\mathcal R\varphi_h.
 \end{aligned}
\end{equation}
We call $A_h$ the BIE matrix; its dependence on $h_\Gamma$ and
$\mathcal R$ is not shown in the notation. Each product $A_h\psi$
requires the reconstruction $q=\mathcal R\psi$ and its surface gradient,
one Poisson solve on the Cartesian grid for $\cS_hq$, and the recovery
of its average normal derivative at the interface nodes. One more
Poisson solve then gives $u_h$ from $\varphi_h$.
\subsection{Main results}\label{sec:main}

\paragraph{Notation and assumptions.}\label{sec:norms}
For a continuous or piecewise continuous function $v$ on a domain $D$
($\Omega$, $\Omega^\pm$, $\partial\Omega$, or $\Gamma$), let
$\|v\|_{\infty,D}=\sup_{x\in D}|v(x)|$. We write $C^\gamma=C^{0,\gamma}$
for $0<\gamma<1$. On a finite grid set $D$, such as $\Omega_h$,
$\overline{\Omega_h}$, or the set $E_h=\bigcup_aE_h^a$ of all edge
midpoints, we set
\begin{equation}\label{eq:edge-norms}
 \|v_h\|_{\infty,D}=\max_{z\in D}|v_h(z)|,\qquad
 \|v_h\|_{p,D}^p=h^d\sum_{z\in D}|v_h(z)|^p\quad(1\le p<\infty),
\end{equation}
where $\nabla_hv_h$ is regarded as the function on $E_h$ equal to
$\partial_{h,a}v_h(m)$ on $E_h^a$. For a nodal vector $\psi\in\R^M$, let
$\|\psi\|_\infty=\max_{1\le\ell\le M}|\psi_\ell|$. The induced maximum
norms are written $\|\cdot\|_{\infty\to\infty}$ on $\R^M$,
$\|\cdot\|_{C\to C}$ on $C(\Gamma)$, and $\|\cdot\|$ for operators
between the two spaces. For a continuous, piecewise $C^1$ density $q$,
we also use the scaled norm
$\trinorm{q}_h=\|q\|_{\infty,\Gamma}+h\|\nabla_\Gamma q\|_{\infty,\Gamma}$.

The operator $\cQ_h$ samples a function $v$ with one-sided limits on
$\Gamma$ at the grid nodes, on the assigned side of each node:
$(\cQ_hv)(z)=v^{\sigma(z)}(z)$. Similarly, for piecewise smooth $v$,
the gradient $\nabla v$ on $E_h$ takes the value
$\partial_av^{\sigma(m)}(m)$ at $m\in E_h^a$.

\begin{assumption}[Regularity]\label{ass:regularity}
For a fixed $0<\alpha<1$, the surface $\Gamma$ is $C^{4,\alpha}$, and
\[
 f^\pm\in C^{2,\alpha}(\overline{\Omega^\pm}),\qquad
 g\in C^{4,\alpha}(\Gamma),\qquad j\in C^{3,\alpha}(\Gamma).
\]
There is an open neighborhood $\mathcal U$ of $\partial\Omega$, disjoint from
$\Gamma$, such that $u_{\partial\Omega}$ extends to $C^{4,\alpha}(\mathcal U)$ and
\begin{equation}\label{eq:boundary-compatibility}
       \beta^+\Lap u_{\partial\Omega}=f^+\quad\text{in }\mathcal U\cap \Omega.
\end{equation}
\end{assumption}
Condition \eqref{eq:boundary-compatibility} excludes corner singularities
on $\partial\Omega$. It holds, for example, if $u_{\partial\Omega}$ and
$f^+$ vanish near $\partial\Omega$.

\begin{assumption}[Expansion points]\label{ass:anchors}
For each irregular node or edge, with stencil $S$, one expansion point
$p\in\Gamma$ is selected and used for all points of $S$. It lies
in a graph chart containing $S$, is chosen independently of
the density and the data, and satisfies
\[
             \max_{z\in S}|z-p|\le C_p h,
\]
with a constant $C_p$ independent of $h$ and $h_\Gamma$.
\end{assumption}

Each reconstruction $\mathcal R$ comes with a scale $h_{\mathcal R}$:
the mesh size $h_\Gamma$ for $\mathcal R_\Gamma$, and the filter width
\eqref{eq:filt-definition} for a filtered reconstruction.

\begin{assumption}[Reconstruction at scale \(h_{\mathcal R}\)]\label{fi:ass:reconstruction}
There are constants \(C_R\) and \(\varepsilon_0\), independent of
\(h\), \(h_\Gamma\), and \(h_{\mathcal R}\), such that
\(h_\Gamma\le h_{\mathcal R}\le \varepsilon_0\le1/2\) and
\begin{align}
 \norm{\mathcal R\psi}_{\infty,\Gamma}
 +h_{\mathcal R}\norm{\nabla_\Gamma\mathcal R\psi}_{\infty,\Gamma}
 &\le C_R\norm{\psi}_\infty
 &&\text{for every nodal vector }\psi,
 \label{fi:eq:R1}\\
 \norm{\mathcal R\cQ_\Gamma f-f}_{\infty,\Gamma}
 +h_{\mathcal R}\norm{\nabla_\Gamma(\mathcal R\cQ_\Gamma f-f)}_{\infty,\Gamma}
 &\le C_Rh_{\mathcal R}^2\norm{f}_{C^2(\Gamma)}
 &&\text{for every }f\in C^2(\Gamma).
 \label{fi:eq:R2}
\end{align}
\end{assumption}

Note that $\mathcal R$ need not interpolate the nodal values; in general
$\cQ_\Gamma\mathcal R\ne I$. Lemma~\ref{fi:lem:triangles} verifies
Assumption~\ref{fi:ass:reconstruction} for $\mathcal R_\Gamma$ in two
and three dimensions. Appendix~\ref{app:filters} verifies it for both
filters of Section~\ref{sec:reconstruction} when $d=2$, with $C_R$ and
$\varepsilon_0$ independent of $c$.

\paragraph{The main theorem.}
Let $u$ be the solution of \eqref{eq:physical}, with density
$\varphi=\jump{\partial_nu}$, and let $(\varphi_h,u_h)$ be the solution
of \eqref{eq:reconstruction-system}. We write $q_h=\mathcal R\varphi_h$
for the reconstructed density. The recovered values $\cT_h^\sigma u_h$
and normal derivatives $\cN_h^\sigma u_h$ are computed from the data
$(\tilde f,g,q_h)$.

\begin{theorem}[Convergence]\label{thm:convergence}
Suppose Assumptions~\ref{ass:regularity} and~\ref{ass:anchors} hold,
and \(\mathcal R\) satisfies Assumption~\ref{fi:ass:reconstruction} at
the scale \(h_{\mathcal R}\). There are constants \(\rho_0>0\),
\(h_*>0\), and \(C\) such that, if
\begin{equation}\label{cv:eq:main-condition}
 h_{\mathcal R}\le h_*,\qquad h\le\rho_0h_{\mathcal R},
\end{equation}
then the discrete BIE \eqref{eq:reconstruction-system} has a unique
solution, and
\begin{align}
 \norm{u_h-\cQ_hu}_{\infty,\Omega_h}
  +\norm{\nabla_h(u_h-\cQ_hu)}_{2,E_h}
 &\le Ch_{\mathcal R}^2,\label{cv:eq:main}\\
 \norm{\varphi_h-\cQ_\Gamma\varphi}_\infty
  +\max_{\sigma=\pm}\bigl(
   \norm{\cT_h^\sigma u_h-u^\sigma}_{\infty,\Gamma}
  +\norm{\cN_h^\sigma u_h-\partial_nu^\sigma}_{\infty,\Gamma}\bigr)
 &\le Ch_{\mathcal R}^2,\label{cv:eq:main-interface}\\
 \norm{\nabla_h(u_h-\cQ_hu)}_{\infty,E_h}
 &\le Ch_{\mathcal R}^2|\log h_{\mathcal R}|.
 \label{cv:eq:main-bulk-gradient}
\end{align}
The constants are independent of \(h\), \(h_\Gamma\), and
\(h_{\mathcal R}\), and \(\rho_0\) and \(h_*\) depend on \(\mathcal R\)
only through \(C_R\) and \(\varepsilon_0\).
\end{theorem}

Without filtering, $h_{\mathcal R}=h_\Gamma$, and condition
\eqref{cv:eq:main-condition} requires $h\le\rho_0h_\Gamma$: the
Cartesian grid must be sufficiently fine relative to the interface mesh.
The errors are then $O(h_\Gamma^2)$ in \eqref{cv:eq:main} and
\eqref{cv:eq:main-interface}, and $O(h_\Gamma^2|\log h_\Gamma|)$ in
\eqref{cv:eq:main-bulk-gradient}. With a filter of width
$h_{\mathcal R}=\max\{h_\Gamma,h/c\}$ and $c\le\rho_0$, the condition
$h\le\rho_0h_{\mathcal R}$ holds for every mesh ratio $h/h_\Gamma$. Such
a $c$ can be chosen whenever $C_R$ and $\varepsilon_0$ are independent
of $c$, because $\rho_0$ depends on $\mathcal R$ only through these two
constants. Since $h_{\mathcal R}^2\le h_\Gamma^2+c^{-2}h^2$ and, for
$c\le1$, $|\log h_{\mathcal R}|\le|\log h|$ when $h_{\mathcal R}=h/c$,
the error bounds become $O(h_\Gamma^2+c^{-2}h^2)$ and
$O(h_\Gamma^2|\log h_\Gamma|+c^{-2}h^2|\log h|)$. The price of a smaller
$c$ is a larger error constant.

\paragraph{Outline of the proof.}\label{sec:outline}
The proof is given in Section~\ref{sec:stability} and has three steps.

\emph{Step 1: uniform stability of $A_h$.}
The operator $\mathcal A=I+2\theta\cK'$ is invertible on $C(\Gamma)$
(Proposition~\ref{ct:operator}), and $\cK'$ maps $C(\Gamma)$ boundedly
into $C^\gamma(\Gamma)$ for any fixed $0<\gamma<1$. Therefore
$\mathcal R\cQ_\Gamma\cK'$ converges to $\cK'$ in norm as
$h_{\mathcal R}\to0$ (Lemma~\ref{fi:lem:holder}), and
$I+2\theta\mathcal R\cQ_\Gamma\cK'$ is invertible on $C(\Gamma)$ for
small $h_{\mathcal R}$. An algebraic identity carries this bound over to
the reference matrix $\widetilde A_h=I+2\theta \cQ_\Gamma\cK'\mathcal R$,
so that $\|\widetilde A_h^{-1}\|_{\infty\to\infty}\le M_*$ uniformly in
$h$, $h_\Gamma$, and $h_{\mathcal R}$ (Lemma~\ref{fi:lem:reference}). It
remains to compare $A_h$ with $\widetilde A_h$. For any continuous,
piecewise $C^1$ density $q$, Lemma~\ref{ca:lem:comparison} bounds the
difference of the discrete and continuous adjoint double-layer
operators:
\[
 \|\Kh q-\cK'q\|_{\infty,\Gamma}
 \le C\bigl(h^\gamma\|q\|_{C^\gamma(\Gamma)}
        +h\|\nabla_\Gamma q\|_{\infty,\Gamma}+h\|q\|_{\infty,\Gamma}\bigr).
\]
We take $q=\mathcal R\psi$. Then
$h\|\nabla_\Gamma q\|_{\infty,\Gamma}\le
C_R(h/h_{\mathcal R})\|\psi\|_\infty$ by \eqref{fi:eq:R1}, and
$h^\gamma\|q\|_{C^\gamma(\Gamma)}\le
C_\gamma((h/h_{\mathcal R})^\gamma+h^\gamma)\|\psi\|_\infty$ by
Lemma~\ref{fi:lem:holder}. For $h\le h_{\mathcal R}$, we obtain
\[
 \|A_h-\widetilde A_h\|_{\infty\to\infty}
 \le C_\gamma\bigl((h/h_{\mathcal R})^\gamma+h^\gamma\bigr).
\]
If $\rho_0\le1$ and $h_*$ are small enough, the right side is smaller
than $(2M_*)^{-1}$, and a Neumann series gives
$\|A_h^{-1}\|_{\infty\to\infty}\le 2M_*$
(Proposition~\ref{fi:thm:stability}).

\emph{Step 2: density error.}
We split the error of the reconstructed density into the nodal error
$\delta=\varphi_h-\cQ_\Gamma\varphi$ and the reconstruction error
$\eta=\mathcal R\cQ_\Gamma\varphi-\varphi$. Since
$\varphi\in C^{3,\alpha}(\Gamma)$ (Proposition~\ref{ct:regularity}),
\eqref{fi:eq:R2} and $h\le h_{\mathcal R}$ give
$\trinorm{\eta}_h\le Ch_{\mathcal R}^2$. Sampling the continuous
equation \eqref{eq:continuousBIE} at the interface nodes and subtracting
it from \eqref{eq:reconstruction-system}, we obtain an equation for
$\delta$:
\[
 A_h\delta=(b_h-\cQ_\Gamma b)
   -2\theta \cQ_\Gamma\bigl[(\Kh-\cK')\varphi+\Kh \eta\bigr].
\]
The exact density $\varphi$ is smooth, so the accuracy of the solver for
prescribed jumps (Proposition~\ref{ca:prop:prescribed}) bounds both
$b_h-\cQ_\Gamma b$ and $(\Kh-\cK')\varphi$ by $Ch^2$. The boundedness of
the discrete single-layer potential (Lemma~\ref{ca:lem:response}) bounds
$\Kh\eta$ by $C\trinorm{\eta}_h$. By Step~1,
$\|\delta\|_\infty\le C(h^2+h_{\mathcal R}^2)\le Ch_{\mathcal R}^2$.

\emph{Step 3: grid error and recovered values and derivatives.}
Let $w_h=\cP_h(\tilde f,g,\varphi;u_{\partial\Omega})$ be the grid
solution computed with the exact density. Since
$q_h-\varphi=\eta+\mathcal R\delta$, the grid error splits by linearity
as
\[
 u_h-\cQ_hu
  =(w_h-\cQ_hu)+\cS_h\eta+\cS_h\mathcal R\delta,
\]
and $\nabla_h(u_h-\cQ_hu)$ and the errors of the recovered values and
derivatives split in the same way. In the norms of \eqref{cv:eq:main}
and \eqref{cv:eq:main-interface},
Proposition~\ref{ca:prop:prescribed} bounds the first term by $Ch^2$, and
Lemma~\ref{ca:lem:response} bounds the other two by
$C\trinorm{\eta}_h$ and $C\trinorm{\mathcal R\delta}_h$. By
\eqref{fi:eq:R1}, $h\le h_{\mathcal R}$, and Step~2,
$\trinorm{\mathcal R\delta}_h\le C\|\delta\|_\infty\le Ch_{\mathcal R}^2$.
This proves \eqref{cv:eq:main} and \eqref{cv:eq:main-interface}.

For the maximum norm on $E_h$, we use the same splitting.
Proposition~\ref{ca:prop:prescribed} bounds $w_h-\cQ_hu$ by
$Ch^2|\log h|$, and Lemma~\ref{cv:lem:scaled-gradient} bounds
$\cS_h\eta$ and $\cS_h\mathcal R\delta$ by
$C(h^2+h_{\mathcal R}^2)|\log h_{\mathcal R}|$, which gives
\eqref{cv:eq:main-bulk-gradient}. The recovered normal derivatives
$\cN_h^\sigma u_h$ do not lose a logarithm. Summed with weight $h^d$
over a band of width $O(h)$ around $\Gamma$, the first differences of
the discrete Green function are $O(h|\log h|)$ (Lemma~\ref{gr:band}),
whereas in the normal derivative the leading singularity cancels and the
sum is $O(h)$ (Lemma~\ref{gr:normal}).

\section{Analytical estimates}\label{sec:preliminaries}

\subsection{Regularity and layer potential estimates}\label{sec:continuous-results}\label{sec:continuous}

\begin{lemma}[H\"older estimate and jump relations]\label{ct:holder}
Let $\Gamma$ be $C^2$. For every $0<\gamma<1$ and
$q\in C^\gamma(\Gamma)$,
\begin{equation}\label{ct:eq:holder}
 \sum_{\sigma=\pm}
   \|\cS q\|_{C^{1,\gamma}(\overline{\Omega^\sigma})}
 \le C_\gamma\|q\|_{C^\gamma(\Gamma)},
\end{equation}
where $C_\gamma$ is independent of $q$. The
single-layer potential $\cS q$ is continuous, vanishes on
$\partial\Omega$, and satisfies
\begin{equation}\label{ct:eq:jumps}
 \partial_n(\cS q)^\pm=\cK'q\pm\tfrac12q,
 \qquad \jump{\nabla\cS q}=qn.
\end{equation}
For continuous densities,
\begin{equation}\label{ct:eq:value-bound}
 \|\cS q\|_{\infty,\Omega}\le C\|q\|_{\infty,\Gamma},
\end{equation}
where $C$ is independent of $q$.
\end{lemma}

\begin{proof}
We write $\cS q$ as the free-space single-layer potential minus a
harmonic function. Let $H_\Omega(\cdot,y)$ be the harmonic function in
$\Omega$ with boundary values $G_0(\cdot-y)$, so that
$G_\Omega(x,y)=G_0(x-y)-H_\Omega(x,y)$, and let
\[
 \cS_0q(x)=\int_\Gamma G_0(x-y)q(y)\dd S_y ,\qquad
 \cV_\Omega q(x)=\int_\Gamma H_\Omega(x,y)q(y)\dd S_y .
\]
Then $\cS q=\cS_0q-\cV_\Omega q$, and $\cV_\Omega q$ is harmonic in
$\Omega$ with boundary values $\cS_0q$. Thus $\cS q$ vanishes on
$\partial\Omega$.

The properties of $\cS_0$ that we need are known. For continuous $q$,
$\cS_0q$ is continuous in $\R^d$ \cite[Theorem~6.15]{Kress2014}, and
$|\cS_0q|\le C\|q\|_{\infty,\Gamma}$ on $\overline\Omega$, since the
singularity of $G_0$ is integrable on $\Gamma$, uniformly in $x$.
Since $\Gamma$ is $C^2$, hence $C^{1,\gamma}$ for every $0<\gamma<1$,
$\cS_0$ maps $C^\gamma(\Gamma)$ boundedly into one-sided $C^{1,\gamma}$
functions \cite{Miranda1965}; see also \cite[Section~15.1]{Lanza2024}. For
H\"older continuous $q$, the one-sided normal derivatives satisfy the
jump relations \cite[Theorem~6.19]{Kress2014}
\[
 \partial_n(\cS_0q)^\pm(x)
 =\int_\Gamma n(x)\cdot\nabla G_0(x-y)\,q(y)\dd S_y\pm\tfrac12q(x),
 \qquad x\in\Gamma .
\]
The signs correspond to $\Lap G_0=\delta_0$; the fundamental solution
in \cite{Kress2014} is $-G_0$.

By the maximum principle,
$\|\cV_\Omega q\|_{\infty,\Omega}\le\|\cS_0q\|_{\infty,\partial\Omega}
\le C\|q\|_{\infty,\Gamma}$, which with the bound for $\cS_0q$ gives
\eqref{ct:eq:value-bound}. Let $N$ be a neighborhood of $\Gamma$ whose
closure lies in $\Omega$. The mapping property of $\cS_0$ and interior
estimates for the harmonic function $\cV_\Omega q$ give
\[
 \|\cS q\|_{C^{1,\gamma}(\overline{N\cap\Omega^\sigma})}
 \le\|\cS_0q\|_{C^{1,\gamma}(\overline{N\cap\Omega^\sigma})}
    +\|\cV_\Omega q\|_{C^2(\overline N)}
 \le C_\gamma\|q\|_{C^\gamma(\Gamma)}+C\|\cV_\Omega q\|_{\infty,\Omega}
 \le C_\gamma\|q\|_{C^\gamma(\Gamma)} .
\]
Outside $N$, $\cS q$ is harmonic and zero on $\partial\Omega$, so
interior estimates, applied after odd reflections across the faces of
the box, and \eqref{ct:eq:value-bound} give
$\|\cS q\|_{C^2(\overline\Omega\setminus N)}
\le C\|\cS q\|_{\infty,\Omega}\le C\|q\|_{\infty,\Gamma}$.
The last two bounds prove \eqref{ct:eq:holder}.

It remains to prove \eqref{ct:eq:jumps}. Since $\cV_\Omega q$ is smooth
near $\Gamma$, $\cS q$ is continuous across $\Gamma$, and
$\partial_n\cV_\Omega q$ is the integral of
$n(x)\cdot\nabla_xH_\Omega(x,y)q(y)$ over $\Gamma$. Subtracting it from
the jump relations for $\cS_0q$ and using $G_\Omega=G_0-H_\Omega$ in
the definition \eqref{eq:singlelayer} of $\cK'$, we obtain
$\partial_n(\cS q)^\pm=\cK'q\pm\tfrac12q$ on $\Gamma$. The tangential
derivatives of the continuous function $\cS q$ agree on the two sides,
and thus $\jump{\nabla\cS q}=qn$.
\end{proof}

In the next proposition, the regularity near the interface follows from
a regularity theorem for elliptic interface problems
\cite[Theorem~1.1]{Zhuge2021}.

\begin{proposition}[Existence and regularity]\label{ct:regularity}
Suppose Assumption~\ref{ass:regularity} holds.
\begin{enumerate}[label=(\alph*)]
\item The interface problem \eqref{eq:physical} has a unique weak
solution $u$ with the prescribed value jump, and
$u^\pm\in C^{4,\alpha}(\overline{\Omega^\pm})$. Problem \eqref{eq:aux}
is \eqref{eq:physical} with $\beta^\pm=1$ and the data
$(\tilde f,g,q,v_{\partial\Omega})$ in place of
$(f,g,j,u_{\partial\Omega})$. If these data satisfy
Assumption~\ref{ass:regularity} with $\beta^\pm=1$, then the same holds
for its solution $v$.
\item The decomposition \eqref{eq:potentialdecomp} holds, and
\begin{equation}\label{ct:eq:regularity}
 \varphi=\jump{\partial_n u}\in C^{3,\alpha}(\Gamma),\qquad
 u_0^\pm,\quad (\cS\varphi)^\pm
 \in C^{4,\alpha}(\overline{\Omega^\pm}).
\end{equation}
\end{enumerate}
The norms of these functions are bounded in terms of the norms of the
data.
\end{proposition}

\begin{proof}
Since \eqref{eq:aux} is a special case of \eqref{eq:physical}, it is
enough to prove (a) for \eqref{eq:physical}.

\emph{Extension of the value jump.}
For $g\in C^{4,\alpha}(\Gamma)$, we construct a piecewise
$C^{4,\alpha}$ function $\mathcal Eg$ with $\jump{\mathcal Eg}=g$,
which we call the extension of $g$. By a partition of unity subordinate
to the graph charts, we may take $g$ supported in one chart, where
$\Gamma$ is the graph $x_d=\omega(x')$. We extend $g(x',\omega(x'))$ to
the chart independently of $x_d$ and multiply it by a smooth cutoff
function of $x_d-\omega(x')$ that equals one near zero. Summing over the
charts gives a $C^{4,\alpha}$ function equal to $g$ on $\Gamma$ and
supported away from $\partial\Omega$, with norm at most
$C\|g\|_{C^{4,\alpha}(\Gamma)}$. We let $\mathcal Eg$ be this function
in $\Omega^+$ and zero in $\Omega^-$.

\emph{Existence and uniqueness.}
Let $\mathcal U$ be the neighborhood of $\partial\Omega$ in
Assumption~\ref{ass:regularity}, on which $u_{\partial\Omega}$ is
extended. Since $\overline{\Omega^-}$ is a compact subset of $\Omega$,
we may shrink $\mathcal U$ so that $\mathcal U\cap\Omega\subset\Omega^+$.
Let $\eta$ be a smooth cutoff function equal to one near
$\partial\Omega$ and supported in $\mathcal U$; thus $\eta=0$ near
$\Gamma$. We seek
$u=\mathcal Eg+\eta u_{\partial\Omega}+w$ with $w\in H^1_0(\Omega)$ and
\begin{equation}\label{ct:eq:weak}
 \sum_{\sigma=\pm}\int_{\Omega^\sigma}
          \beta^\sigma\nabla w\cdot\nabla\psi\dd x
 =-\sum_{\sigma=\pm}\int_{\Omega^\sigma}f^\sigma\psi\dd x
  -\int_\Gamma j\psi\dd S
  -\sum_{\sigma=\pm}\int_{\Omega^\sigma}
          \beta^\sigma\nabla(\mathcal Eg+\eta u_{\partial\Omega})\cdot\nabla\psi\dd x
\end{equation}
for all $\psi\in H^1_0(\Omega)$. This is the weak form of
\eqref{eq:physical}; the surface term comes from Green's formula on each
side, with $n$ pointing out of $\Omega^-$. Since $\beta^\pm>0$, the
Lax--Milgram theorem gives a unique $w$.

\emph{Regularity near $\Gamma$.}
In a smaller graph
chart, we extend $\tilde f^\pm$ from $\overline{\Omega^\pm}$ as
$C^{2,\alpha}$ functions, cut them off, and let $P^\pm$ be their
Newtonian potentials. By the Schauder estimate, $P^\pm\in C^{4,\alpha}$
and $\Lap P^\pm=\tilde f^\pm$ there. Thus $u^\pm-P^\pm$ is harmonic, and
its value jump $g_1=g-\jump{P}$ is $C^{4,\alpha}$. Let
$w_1=u-P-\mathcal Eg_1$, where the extension $\mathcal Eg_1$ is
constructed in the chart as above. Then $w_1$ has no value jump, is
locally in $H^1$, and
\[
 \nabla\cdot(\beta^\pm\nabla w_1^\pm)
       =\nabla\cdot\boldsymbol F^\pm,
 \qquad \boldsymbol F^\pm=-\beta^\pm\nabla(\mathcal Eg_1)^\pm,
 \qquad
 \jump{\beta \partial_nw_1}
   =j-\jump{\beta\partial_n(P+\mathcal Eg_1)}.
\]
These relations hold in the weak sense of \cite[(2.3)]{Zhuge2021}, by
\eqref{ct:eq:weak} and Green's formula for $P$ and $\mathcal Eg_1$ on
each side. The interface is $C^{4,\alpha}$, the coefficients are constant
on each side, and $\boldsymbol F^\pm$ and the flux jump are
$C^{3,\alpha}$. By \cite[Theorem~1.1, with $k=4$]{Zhuge2021}, which
allows a prescribed jump of the conormal derivative, $w_1$ is
$C^{4,\alpha}$ up to $\Gamma$ on each side in a smaller neighborhood.
Adding $P$ and $\mathcal Eg_1$ gives the same for $u$.

\emph{Regularity away from $\Gamma$.}
Interior estimates apply except near $\partial\Omega$. In
$\mathcal U\cap \Omega$,
$u-u_{\partial\Omega}$ is harmonic by \eqref{eq:boundary-compatibility}
and vanishes on the faces. Successive odd reflections across the
incident faces give a harmonic extension near each face, edge, and
corner, and interior estimates for it give regularity up to
$\partial\Omega$. A finite cover and the $H^1$ bound from the
Lax--Milgram theorem give the global estimate. This proves (a).

\emph{Proof of (b).}
Since $u^\pm\in C^{4,\alpha}(\overline{\Omega^\pm})$ and the normal is
$C^{3,\alpha}$, we have
$\varphi=\jump{\partial_n u}\in C^{3,\alpha}(\Gamma)$. The function
$u_0$ solves \eqref{eq:aux} with the data
$(\tilde f,g,0,u_{\partial\Omega})$. These data satisfy
Assumption~\ref{ass:regularity} with $\beta^\pm=1$, since
$\Lap u_{\partial\Omega}=\tilde f^+$ in $\mathcal U\cap\Omega$ by
\eqref{eq:boundary-compatibility}. Thus
$u_0^\pm\in C^{4,\alpha}(\overline{\Omega^\pm})$ by (a). The difference
$u-u_0$ is harmonic on each side, continuous across $\Gamma$, zero on
$\partial\Omega$, and has normal jump $\varphi$. By its definition
\eqref{eq:singlelayer} and Lemma~\ref{ct:holder}, $\cS\varphi$ has the
same properties. Both functions are therefore weak solutions of
\eqref{eq:aux} with the data $(0,0,\varphi,0)$, and the uniqueness in
(a) gives $u-u_0=\cS\varphi$. This is \eqref{eq:potentialdecomp}, and
$(\cS\varphi)^\pm=u^\pm-u_0^\pm\in C^{4,\alpha}(\overline{\Omega^\pm})$.
\end{proof}

\begin{proposition}\label{ct:operator}
For every fixed $0<\gamma<1$ and $q\in C(\Gamma)$,
\begin{equation}\label{ct:eq:K-holder}
 \|\cK'q\|_{C^\gamma(\Gamma)}
       \le C_\gamma\|q\|_{\infty,\Gamma},
\end{equation}
where $C_\gamma$ is independent of $q$. Thus $\cK'$
is compact on $C(\Gamma)$. Moreover,
$\mathcal A=I+2\theta\cK'$ in \eqref{eq:continuousBIE} is an isomorphism of
$C(\Gamma)$; in particular,
\[
 \|\mathcal A^{-1}b\|_{\infty,\Gamma}\le C\|b\|_{\infty,\Gamma},
 \qquad b\in C(\Gamma),
\]
where $C$ is independent of $b$.
Under Assumption~\ref{ass:regularity}, the density $\varphi=\mathcal A^{-1}b$
and $u=u_0+\cS\varphi$ solve \eqref{eq:physical}, and the second-kind
integral equation \eqref{eq:continuousBIE} and the augmented system
\eqref{eq:continuous-augmented} are equivalent to the interface problem.
\end{proposition}

\begin{proof}
We write $\cK'$ as the adjoint double-layer operator of free space minus
an operator whose kernel is Lipschitz in $x$. With
$G_\Omega=G_0-H_\Omega$ as in the proof of Lemma~\ref{ct:holder}, we
have $\cK'=\cK'_0-\cK'_\Omega$, where
\[
 \cK'_0q(x)=\int_\Gamma n(x)\cdot\nabla G_0(x-y)\,q(y)\dd S_y,
 \qquad
 \cK'_\Omega q(x)=\int_\Gamma n(x)\cdot\nabla_xH_\Omega(x,y)\,q(y)\dd S_y .
\]
Since $\Gamma$ is $C^2$,
$\|\cK'_0q\|_{C^\gamma(\Gamma)}\le C_\gamma\|q\|_{\infty,\Gamma}$; this
is shown in the proof of \cite[Theorem~7.5]{Kress2014}, where the
operator $K'$ is $-2\cK'_0$.

For $\cK'_\Omega$, recall that $H_\Omega(\cdot,y)$ is harmonic in
$\Omega$ with the boundary values $G_0(\cdot-y)$. For $y\in\Gamma$
these are bounded uniformly in $y$, since $\Gamma$ has a positive
distance from $\partial\Omega$. The points of $\Omega$ at distance at
least $\dist(\Gamma,\partial\Omega)$ from $\partial\Omega$ form a closed
box that contains $\Gamma$. By the maximum principle and interior
estimates, the first and second $x$-derivatives of $H_\Omega(x,y)$ are
bounded on this box, uniformly in $y\in\Gamma$. Since $n$ is Lipschitz
on $\Gamma$, the kernel $n(x)\cdot\nabla_xH_\Omega(x,y)$ of $\cK'_\Omega$
is bounded and Lipschitz in $x\in\Gamma$, uniformly in $y\in\Gamma$.
Hence
$\|\cK'_\Omega q\|_{C^\gamma(\Gamma)}\le C\|q\|_{\infty,\Gamma}$, which
with the bound for $\cK'_0$ proves \eqref{ct:eq:K-holder}. The embedding
$C^\gamma(\Gamma)\hookrightarrow C(\Gamma)$ is compact by the
Arzel\`a--Ascoli theorem, so $\cK'$ is compact on $C(\Gamma)$.

By the Fredholm alternative, it is now enough to show that $\mathcal A$
is injective. Suppose $\mathcal Aq=0$. Then
$q=-2\theta\cK'q\in C^\gamma(\Gamma)$ by \eqref{ct:eq:K-holder}, so
Lemma~\ref{ct:holder} applies to $w=\cS q$. By
\eqref{eq:flux-identity} and \eqref{ct:eq:jumps},
$\jump{\beta \partial_n w}=\overline\beta\,(q+2\theta\cK'q)
=\overline\beta\,\mathcal Aq=0$.
Since $w$ is harmonic on each side, continuous across $\Gamma$, and zero
on $\partial\Omega$, Green's formula gives
\[
 \sum_{\sigma=\pm}\int_{\Omega^\sigma}
             \beta^\sigma|\nabla w^\sigma|^2\dd x
       =-\int_\Gamma w\jump{\beta \partial_n w}\dd S=0 .
\]
Since $\beta^\pm>0$, this gives $w=0$, and thus
$q=\jump{\partial_n w}=0$.

Finally, suppose Assumption~\ref{ass:regularity} holds. By
Proposition~\ref{ct:regularity}, the solution of \eqref{eq:physical} is
$u=u_0+\cS\varphi$ with
$\varphi=\jump{\partial_n u}\in C^{3,\alpha}(\Gamma)$, and
$u=\cP(\tilde f,g,\varphi;u_{\partial\Omega})$ by linearity of $\cP$. By
\eqref{ct:eq:jumps}, $\avg{\partial_nu}=\zeta+\cK'\varphi$ with
$\zeta=\partial_nu_0$. By \eqref{eq:flux-identity}, the flux condition
$\jump{\beta\partial_nu}=j$ is therefore
$\varphi+2\theta(\zeta+\cK'\varphi)=j/\overline\beta$. This is the second
equation of \eqref{eq:continuous-augmented} and the equation
$\mathcal A\varphi=b$ in \eqref{eq:continuousBIE}, so
$\varphi=\mathcal A^{-1}b$.
\end{proof}

The next lemma bounds $\nabla\cS q$ for a Lipschitz density in terms of
$\|q\|_{\infty,\Gamma}$ and $\|\nabla_\Gamma q\|_{\infty,\Gamma}$
separately. It gives the factor $|\log h_{\mathcal R}|$ in
Lemma~\ref{cv:lem:scaled-gradient}.

\begin{lemma}\label{ct:dini}
Let $\Gamma$ be $C^2$, let $q$ be Lipschitz on $\Gamma$, and interpret
$\|\nabla_\Gamma q\|_{\infty,\Gamma}$ as an essential supremum. Then
\begin{equation}\label{ct:eq:dini}
 \max_{\sigma=\pm}
       \|\nabla\cS q\|_{\infty,\Omega^\sigma}
 \le C\left(
       \|q\|_{\infty,\Gamma}+
       \int_0^{t_*}
       \frac{\min\{2\|q\|_{\infty,\Gamma},
                       s\|\nabla_\Gamma q\|_{\infty,\Gamma}\}}{s}\dd s
                         \right),
\end{equation}
including one-sided limits on $\Gamma$, where $C$ and $t_*>0$ are
independent of $q$.
\end{lemma}

\begin{proof}
Let $t_0>0$ be smaller than the tubular radius of $\Gamma$ and than half
the distance from $\Gamma$ to $\partial\Omega$. We first bound
$\nabla\cS q(x)$ at $x=p+tn(p)$ with $p\in\Gamma$ and $0<|t|\le t_0$, so
that $p$ is the point of $\Gamma$ nearest to $x$. Subtracting the
constant density $q(p)$, we write
\begin{equation}\label{ct:eq:subtract-constant}
 \nabla\cS q(x)
 =q(p)\nabla\cS1(x)
   +\int_\Gamma\nabla_xG_\Omega(x,y)\bigl(q(y)-q(p)\bigr)\dd S_y .
\end{equation}
By \eqref{ct:eq:holder} in Lemma~\ref{ct:holder}, applied to the constant
density $1$, the first term is at most $C\|q\|_{\infty,\Gamma}$.

In the integral, we bound the kernel in terms of the distance from $p$.
For $y\in\Gamma$ we have $|x-p|\le|x-y|$, and thus $|y-p|\le2|x-y|$. We
write $G_\Omega=G_0-H_\Omega$ as in the proof of
Lemma~\ref{ct:holder}. Since $x$ and $y$ stay at a positive distance
from $\partial\Omega$, interior estimates bound $\nabla_xH_\Omega(x,y)$
uniformly, and thus
$|\nabla_xG_\Omega(x,y)|\le C|x-y|^{1-d}+C\le C|y-p|^{1-d}$.

We integrate in a graph chart about $p$, in which
$y=p+z+\omega_p(z)n(p)$ with $z$ in the tangent plane at $p$ and
$s=|z|<t_*$. Since $\Gamma$ is $C^2$, compact, and embedded, the radius
$t_*$ and a bound for $\nabla\omega_p$ can be chosen independently of $p$,
and the points of $\Gamma$ outside the chart have distance at least
$c_*>0$ from $p$. In the chart, $s\le|y-p|$, $\dd S_y\le C\dd z$, and
the surface distance from $p$ to $y$ is at most $Cs$, so that
$|q(y)-q(p)|\le\min\{2\|q\|_{\infty,\Gamma},Cs\|\nabla_\Gamma q\|_{\infty,\Gamma}\}$.
Outside the chart, the integrand is at most $C\|q\|_{\infty,\Gamma}$.
With polar coordinates in $\R^{d-1}$, we obtain
\[
 \begin{aligned}
 \Bigl|\int_\Gamma\nabla_xG_\Omega(x,y)\bigl(q(y)-q(p)\bigr)\dd S_y\Bigr|
 &\le C\|q\|_{\infty,\Gamma}
   +C\int_{|z|<t_*}\frac{\min\{2\|q\|_{\infty,\Gamma},
        s\|\nabla_\Gamma q\|_{\infty,\Gamma}\}}{s^{d-1}}\dd z\\
 &\le C\|q\|_{\infty,\Gamma}
   +C\int_0^{t_*}\frac{\min\{2\|q\|_{\infty,\Gamma},
        s\|\nabla_\Gamma q\|_{\infty,\Gamma}\}}s\dd s,
 \end{aligned}
\]
uniformly for $0<|t|\le t_0$. This proves \eqref{ct:eq:dini} at these
points. A Lipschitz density lies in $C^\gamma$ for every $\gamma<1$, so
$\nabla\cS q$ has one-sided limits on $\Gamma$ by
Lemma~\ref{ct:holder}, and the bound passes to them as $t\to0^\pm$.

At the remaining points of $\Omega$, at distance more than $t_0$ from
$\Gamma$, $\cS q$ is harmonic and vanishes on $\partial\Omega$. Interior
gradient estimates, with odd reflections across the faces of the box
near $\partial\Omega$, and \eqref{ct:eq:value-bound} in
Lemma~\ref{ct:holder} give
$|\nabla\cS q(x)|\le C\|\cS q\|_{\infty,\Omega}\le C\|q\|_{\infty,\Gamma}$
there.
\end{proof}

\subsection{Estimates for the discrete Green function}
\label{gr:section}

For a source $z\in \Omega_h$, the discrete Green function
$G_{\Omega,h}(\cdot,z)$ of the box is defined by
\[
 \Laph G_{\Omega,h}(\cdot,z)=h^{-d}\mathbf1_{\{z\}}\quad\text{in }\Omega_h,
 \qquad G_{\Omega,h}(\cdot,z)=0\quad\text{on }\partial\Omega_h.
\]
Here and below, sums over sources $z$ run over $\Omega_h$. If $e=0$ on
$\partial\Omega_h$ and $\Laph e=\tau$ in $\Omega_h$, then
\begin{equation}\label{gr:representation}
 e(x)=h^d\sum_zG_{\Omega,h}(x,z)\tau(z).
\end{equation}
Let $G_{0,h}$ be the discrete free-space Green function, the function
on the lattice $h\mathbb Z^d$ with
$\Laph G_{0,h}=h^{-d}\mathbf1_{\{0\}}$ for which $G_{0,h}-G_0$ tends to
zero at infinity. At nonzero lattice points,
\begin{equation}\label{gr:lattice}
 G_{0,h}(x)=G_0(x)+O(h^2|x|^{-d}).
\end{equation}
This expansion follows by scaling from
\cite[Theorems~4.3.1 and~4.4.4]{LawlerLimic2010}:
$G_{0,h}(x)=-\tfrac1{6h}G_{\mathbb Z^3}(x/h)$ for $d=3$, and
$G_{0,h}(x)-\tfrac14a_{\mathbb Z^2}(x/h)$ is constant for $d=2$. Here
$G_{\mathbb Z^3}$ and $a_{\mathbb Z^2}$ are the Green's function and the
potential kernel of simple random walk, denoted $G$ and $a$ in
\cite{LawlerLimic2010}. For $r>0$ let $\mathcal E_2(r)=1+|\log r|$ and
$\mathcal E_3(r)=r^{-1}$. By \eqref{gr:lattice} and
\cite[(3--6)--(3--9)]{BealeLayton2006}, the values of $G_{0,h}$ and its
first and second differences satisfy
\begin{equation}\label{gr:lattice-bounds}
 |G_{0,h}|\le C\mathcal E_d(r+h),\qquad
 |\partial_{h,a}G_{0,h}|\le C(r+h)^{1-d},\qquad
 |\partial_{h,b}\partial_{h,a}G_{0,h}|\le C(r+h)^{-d},
\end{equation}
where $r$ is the distance from the origin to the point at which the left
side is evaluated.

The next lemma gives the first two bounds for the discrete Green
function of the box. For the values it is the theorem of Bramble and Thom\'ee
\cite{BrambleThomee1969}. We also need the differences, at all edges
including those next to $\partial\Omega$.

\begin{lemma}\label{gr:pointwise}
The discrete Green function satisfies
\begin{equation}\label{gr:pointwise-bounds}
 |G_{\Omega,h}(x,z)|\le C\mathcal E_d(|x-z|+h),\qquad
 |\partial_{h,a}G_{\Omega,h}(m,z)|\le C(|m-z|+h)^{1-d}
\end{equation}
for all sources $z$, all nodes $x\in\overline{\Omega_h}$, and all edges
$m\in E_h^a$, including those next to $\partial\Omega$. The constant $C$
is independent of $h$.
\end{lemma}

\begin{proof}
Let $\mathbb T=\prod_{a=1}^d\R/(2L_a\mathbb Z)$ be the torus obtained by
doubling each side of $\Omega$, with volume
$|\mathbb T|=2^d\prod_{a=1}^dL_a$ and the grid of spacing $h$. We write
$|y|_{\mathbb T}$ for the distance from $y$ to $0$ on $\mathbb T$. The
method of images reduces the lemma to bounds for the discrete Green
function of $\mathbb T$. Near the origin we compare this function with $G_{0,h}$; the
remainder and its first differences are bounded.

\emph{Reduction to the torus.}
The discrete Green function of $\mathbb T$ with mean zero is
\[
 G_{\mathbb T,h}(x)
 =-\frac1{|\mathbb T|}
       \sum_{\xi\ne0}\frac{\mathrm e^{\mathrm i\xi\cdot x}}{\Lambda_h(\xi)},
 \qquad
 \Lambda_h(\xi)=\frac4{h^2}\sum_{a=1}^d\sin^2(h\xi_a/2),
\]
where $\xi$ runs over the grid frequencies, the points of the period
cell $[-\pi/h,\pi/h)^d$ with $\xi_a\in(\pi/L_a)\mathbb Z$. Since
$\Laph\mathrm e^{\mathrm i\xi\cdot x}=-\Lambda_h(\xi)\mathrm e^{\mathrm i\xi\cdot x}$,
it satisfies
$\Laph G_{\mathbb T,h}=h^{-d}\mathbf1_{\{0\}}-|\mathbb T|^{-1}$ on
$\mathbb T$.

For $\mathcal I\subseteq\{1,\ldots,d\}$, let $z^{\mathcal I}$ be the point
obtained from $z$ by changing the sign of $z_a$ for every $a\in\mathcal I$.
Then
\[
 G_{\Omega,h}(x,z)=
 \sum_{\mathcal I\subseteq\{1,\ldots,d\}}
   (-1)^{\#\mathcal I}\,
   G_{\mathbb T,h}\bigl(x-z^{\mathcal I}\bigr).
\]
Indeed, $G_{\mathbb T,h}$ is even and $2L_a$-periodic in each $x_a$, so
the right side is odd about every face of the box and vanishes there. The
constants $-|\mathbb T|^{-1}$ cancel because
$\sum_{\mathcal I}(-1)^{\#\mathcal I}=0$, and $z$ is the only image
source in the box. Thus both sides solve the same discrete Dirichlet
problem.

For $u,v\in[0,L_a]$, the distance from $u$ to $-v$ on
$\R/(2L_a\mathbb Z)$ is $\min\{u+v,2L_a-u-v\}\ge|u-v|$. Thus
$|y-z^{\mathcal I}|_{\mathbb T}\ge|y-z|$ for every node or edge midpoint
$y$ of the closed box. Moreover,
$\mathcal E_d(r'+h)\le C\mathcal E_d(r+h)$ for $0\le r\le r'$, since
distances on $\mathbb T$ are bounded and $\mathcal E_2\ge1$. Applied to
each term of the image sum, these two facts reduce the lemma to the
bounds
\begin{equation}\label{gr:torus-bounds}
 |G_{\mathbb T,h}(x)|\le C\mathcal E_d(|x|_{\mathbb T}+h),\qquad
 |\partial_{h,a}G_{\mathbb T,h}(m)|\le C(|m|_{\mathbb T}+h)^{1-d}
\end{equation}
for all nodes $x$ of the grid on $\mathbb T$ and all midpoints $m$ of its
edges in direction $a$.

\emph{Comparison with $G_{0,h}$.}
Let $L_*=\min_aL_a$, and let $\Theta$ be a smooth function on $\R^d$,
equal to one for $|x|\le L_*/4$ and to zero for $|x|\ge L_*/2$. Its
support lies in one period cell, so $\Theta G_{0,h}$, extended by zero, is
a grid function on $\mathbb T$, and $|y|_{\mathbb T}=|y|$ for $|y|<L_*$.
We set $w=G_{\mathbb T,h}-\Theta G_{0,h}$. By the product rule for
differences and $\Theta(0)=1$,
\begin{equation}\label{gr:cutoff}
 \begin{aligned}
 \Laph(\Theta G_{0,h})&=h^{-d}\mathbf1_{\{0\}}+F,\\
 F(x)&=G_{0,h}(x)\Laph\Theta(x)
   +\sum_{a=1}^d\sum_\pm\partial_{h,a}\Theta(x\pm h\ee_a/2)\,
        \partial_{h,a}G_{0,h}(x\pm h\ee_a/2),
 \end{aligned}
\end{equation}
and therefore $\Laph w=-|\mathbb T|^{-1}-F$ on $\mathbb T$.

The differences of $\Theta$ of every order are bounded, and for small
$h$ those in $F$ vanish unless $|x|\ge L_*/8$. At distance at least
$L_*/16$ from the origin, \eqref{gr:lattice-bounds} bounds $G_{0,h}$ and
its first and second differences by a constant. Thus $F$ and its first
differences $\partial_{h,a}F$ are bounded on $\mathbb T$.

Next we bound $w$. Let $\|v\|_{2,\mathbb T}=(h^d\sum|v|^2)^{1/2}$ be the
discrete $L^2$ norm of a function $v$ on the nodes of $\mathbb T$, or on
its edges in one direction. On the period cell $|h\xi_a|\le\pi$, so that
$\Lambda_h(\xi)\ge4|\xi|^2/\pi^2$, and Parseval's identity gives
\[
 \|G_{\mathbb T,h}\|_{2,\mathbb T}^2
 =\frac1{|\mathbb T|}\sum_{\xi\ne0}\frac1{\Lambda_h(\xi)^2}
 \le\frac{\pi^4}{16\,|\mathbb T|}\sum_{\xi\ne0}\frac1{|\xi|^4}\le C.
\]
The last sum, extended to all $\xi\ne0$ with
$\xi_a\in(\pi/L_a)\mathbb Z$, converges because $d\le3$. Let
$\overline w$ be the mean of $w$ over the nodes of $\mathbb T$. Since
$\Laph G_{\mathbb T,h}=h^{-d}\mathbf1_{\{0\}}-|\mathbb T|^{-1}$ and
$G_{\mathbb T,h}$ has mean zero, summation by parts on $\mathbb T$ gives
\[
 w(x)-\overline w=h^d\sum_yG_{\mathbb T,h}(x-y)\,\Laph w(y)
 =-h^d\sum_yG_{\mathbb T,h}(x-y)F(y).
\]
Taking the difference in $x$ and shifting the summation index, we obtain
$\partial_{h,a}w(x+h\ee_a/2)
 =-h^d\sum_yG_{\mathbb T,h}(x-y)\,\partial_{h,a}F(y+h\ee_a/2)$.
By the Cauchy--Schwarz inequality and the bounds for $F$,
\[
 |w(x)-\overline w|
   \le\|G_{\mathbb T,h}\|_{2,\mathbb T}\|F\|_{2,\mathbb T}\le C,
 \qquad
 |\partial_{h,a}w(x+h\ee_a/2)|
   \le\|G_{\mathbb T,h}\|_{2,\mathbb T}
      \|\partial_{h,a}F\|_{2,\mathbb T}\le C.
\]
Since $G_{\mathbb T,h}$ has mean zero, $\overline w$ is minus the mean of
$\Theta G_{0,h}$, which is bounded by the first bound in
\eqref{gr:lattice-bounds}, since $\mathcal E_d(|y|)$ is integrable near
the origin. Thus $|w|\le C$ and $|\partial_{h,a}w|\le C$ on $\mathbb T$.

We return to $G_{\mathbb T,h}=\Theta G_{0,h}+w$. At a node $x$ and at a
midpoint $m=x+h\ee_a/2$, the first two bounds in
\eqref{gr:lattice-bounds} and the product rule
\[
 \partial_{h,a}(\Theta G_{0,h})(m)
 =\Theta(x+h\ee_a)\,\partial_{h,a}G_{0,h}(m)
  +\partial_{h,a}\Theta(m)\,G_{0,h}(x),
\]
in which $G_{0,h}(x)$ is bounded where $\partial_{h,a}\Theta(m)\ne0$,
give
\[
 |G_{\mathbb T,h}(x)|\le C\mathcal E_d(|x|_{\mathbb T}+h)+C,
 \qquad
 |\partial_{h,a}G_{\mathbb T,h}(m)|\le C(|m|_{\mathbb T}+h)^{1-d}+C.
\]
The additive constants are absorbed, since distances on $\mathbb T$ are
bounded and $\mathcal E_2\ge1$. This proves \eqref{gr:torus-bounds}, and
thus \eqref{gr:pointwise-bounds}.
\end{proof}

\begin{lemma}[Discrete $L^1$ bounds]\label{gr:whole}
The discrete Green function satisfies
\begin{equation}\label{gr:whole-bounds}
 \sup_x h^d\sum_z|G_{\Omega,h}(x,z)|\le C,\qquad
 \sup_{a,m}h^d\sum_z|\partial_{h,a}G_{\Omega,h}(m,z)|\le C,
\end{equation}
where $x$ runs over the nodes in $\overline{\Omega_h}$ and $m$ over the edges
in $E_h^a$, and $C$ is independent of $h$.
\end{lemma}

\begin{proof}
Let $R_\ell=2^\ell h$ for $\ell\ge0$. We sum over the ball $|z-x|<R_0$
and the annuli $R_{\ell-1}\le|z-x|<R_\ell$, $\ell\ge1$, up to the first
radius $R_\ell$ that exceeds the diameter of the box; for the
differences, $m$ replaces $x$. Thus $R_\ell\le C$, and there are at most
$C|\log h|$ annuli. The ball or annulus with index $\ell$ contains at
most $C(R_\ell/h)^d$ grid points, and
$R_\ell/2\le|z-x|+h\le2R_\ell$ on it. With
\eqref{gr:pointwise-bounds} of Lemma~\ref{gr:pointwise}, this gives
\[
 \begin{aligned}
 h^d\sum_z|G_{\Omega,h}(x,z)|
   &\le h^d\sum_\ell C\Bigl(\frac{R_\ell}h\Bigr)^d\mathcal E_d(R_\ell)
    \le C\sum_\ell R_\ell\le C,\\
 h^d\sum_z|\partial_{h,a}G_{\Omega,h}(m,z)|
   &\le h^d\sum_\ell C\Bigl(\frac{R_\ell}h\Bigr)^dR_\ell^{1-d}
    =C\sum_\ell R_\ell\le C.
 \end{aligned}
\]
The first line uses $R_\ell^d\mathcal E_d(R_\ell)\le CR_\ell$ for
$R_\ell\le C$, and both use that $R_\ell$ doubles with $\ell$.
\end{proof}

Let $t(z)=\dist(z,\Gamma)$. We choose $r_*>0$ such that the
closed tube of radius $2r_*$ about $\Gamma$ lies in a tubular
neighborhood of $\Gamma$ and is separated from $\partial\Omega$, and
define the distance layers
\[
 \Omega_h^\nu=\{z\in \Omega_h:\nu h\le t(z)<(\nu+1)h,\ t(z)<r_*\},
 \qquad \nu=0,1,\ldots.
\]
For a fixed integer $\nu_*\ge5$, the interface band is the union of the
first $\nu_*$ layers,
\begin{equation}\label{eq:interface-band}
 \mathcal B_h=\bigcup_{\nu=0}^{\nu_*-1}\Omega_h^\nu
 =\{z\in \Omega_h:t(z)<\nu_* h\},
\end{equation}
where the second equality holds for $\nu_*h\le r_*$. We take $\nu_*$
large enough that $\mathcal B_h$ contains the stencils of all irregular
nodes and edges for small $h$.

\begin{lemma}\label{gr:count}
For every ball $\mathbb B_R(x)$ with $R\ge h$ and every distance layer
$\Omega_h^\nu$,
\begin{equation}\label{gr:count-bound}
 \#(\Omega_h^\nu\cap \mathbb B_R(x))\le C\bigl(1+(R/h)^{d-1}\bigr),
 \qquad
 \#\Omega_h^\nu\le Ch^{1-d},
\end{equation}
where $C$ is independent of $h$ and $\nu$. The same bounds hold for
$\mathcal B_h$.
\end{lemma}

\begin{proof}
We compare the number of points with a volume. The cubes of side $h$
centered at the points of $\Omega_h^\nu\cap\mathbb B_R(x)$ have disjoint
interiors. Since $t$ is Lipschitz with constant one, they lie in the set
$U=\{y\in\mathbb B_{R+h}(x):(\nu-1)h<t(y)<(\nu+2)h\}$, which for small
$h$ lies in the tube of radius $2r_*$ about $\Gamma$. In this tube we
write $y=p+sn(p)$, where $p$ is the point of $\Gamma$ closest to $y$ and
$|s|=t(y)$. The Jacobian of the map $(p,s)\mapsto y$ is bounded, and
$p$ is a Lipschitz function of $y$. Hence, for $y\in U$, $p$ lies in a
part of $\Gamma$ of surface measure at most $C(R+h)^{d-1}$ and $s$ in
two intervals of length $3h$. Integrating in the coordinates $(p,s)$
and using $R\ge h$, we obtain
\[
 h^d\,\#(\Omega_h^\nu\cap\mathbb B_R(x))\le|U|
 \le C(R+h)^{d-1}h\le ChR^{d-1}.
\]
This gives the first bound in \eqref{gr:count-bound}, and a ball that
contains $\Omega$ gives the second. Since $\mathcal B_h$ is the union
of $\nu_*$ layers, the same bounds hold for $\mathcal B_h$.
\end{proof}

\begin{lemma}[Discrete $L^1$ bounds near $\Gamma$]\label{gr:band}
For every distance layer $\Omega_h^\nu$, the discrete Green function
satisfies
\begin{equation}\label{gr:band-bounds}
 \sup_x h^d\sum_{z\in\Omega_h^\nu}|G_{\Omega,h}(x,z)|\le Ch,\qquad
 \sup_{a,m}h^d\sum_{z\in\Omega_h^\nu}|\partial_{h,a}G_{\Omega,h}(m,z)|
      \le Ch|\log h|,
\end{equation}
where $C$ is independent of $h$ and $\nu$. Both bounds also hold with
$\Omega_h^\nu$ replaced by $\mathcal B_h$.
\end{lemma}

\begin{proof}
We use the ball and the annuli of the proof of Lemma~\ref{gr:whole}. By
Lemma~\ref{gr:count}, the ball or annulus with index $\ell$ contains at
most $C(R_\ell/h)^{d-1}$ points of $\Omega_h^\nu$, with $C$ independent
of $\nu$. With
\eqref{gr:pointwise-bounds} of Lemma~\ref{gr:pointwise}, this gives
\[
 \begin{aligned}
 h^d\sum_{z\in\Omega_h^\nu}|G_{\Omega,h}(x,z)|
   &\le h^d\sum_\ell C\Bigl(\frac{R_\ell}h\Bigr)^{d-1}\mathcal E_d(R_\ell)
    \le Ch\sum_\ell R_\ell^{1/2}\le Ch,\\
 h^d\sum_{z\in\Omega_h^\nu}|\partial_{h,a}G_{\Omega,h}(m,z)|
   &\le h^d\sum_\ell C\Bigl(\frac{R_\ell}h\Bigr)^{d-1}R_\ell^{1-d}
    =Ch\sum_\ell1\le Ch|\log h|.
 \end{aligned}
\]
The first line uses $R_\ell^{d-1}\mathcal E_d(R_\ell)\le CR_\ell^{1/2}$
for $R_\ell\le C$ and the doubling of $R_\ell$, and the second that
there are at most $C|\log h|$ annuli. Summing over the $\nu_*$ layers
in \eqref{eq:interface-band} gives the bounds for $\mathcal B_h$.
\end{proof}

For $x\in\Gamma$ and a grid function $e$, the uncorrected normal derivative
is the normal derivative recovered from the uncorrected differences,
\begin{equation}\label{eq:rawnormal}
 \partial_{h,n}e(x)=
       \sum_{a=1}^dn_a(x)\sum_k\mu_{a,k}\partial_{h,a}e(m_{a,k}),
\end{equation}
where $m_{a,k}$ and $\mu_{a,k}$ are the edge midpoints and weights of
the gradient recovery at $x$ in Section~\ref{sec:recovery}. For grid
functions $v_h$ and $w_h$ with the same data, the corrections cancel, so
that $\cN_h^\sigma v_h-\cN_h^\sigma w_h=\partial_{h,n}(v_h-w_h)$. The
discrete normal kernel is the uncorrected normal derivative of the
discrete Green function,
\[
 k_h(x,z)=\partial_{h,n}G_{\Omega,h}(\cdot,z)(x).
\]
For $e$ and $\tau$ as in \eqref{gr:representation},
\begin{equation}\label{gr:normal-representation}
 \partial_{h,n}e(x)=h^d\sum_zk_h(x,z)\tau(z).
\end{equation}

Lemma~\ref{gr:normal} below shows that the sum
$h^d\sum_{z\in\mathcal B_h}|k_h(x,z)|$ is $O(h)$, without the
factor $|\log h|$ of \eqref{gr:band-bounds} in Lemma~\ref{gr:band}. For
sources near $\Gamma$, the kernel $n(x)\cdot\nabla_xG_\Omega(x,z)$ of
$\cK'$ in \eqref{eq:singlelayer} is less singular than
$\nabla_xG_\Omega(x,z)$, and we compare $k_h$ with it, using the
expansion \eqref{gr:lattice} of $G_{0,h}$.

\begin{lemma}\label{gr:comparison}
There is a constant $C_*$ such that, if $t(z)<r_*$, $x\in\Gamma$,
$m\in E_h^a$ satisfies the distance bound in \eqref{eq:weights}, and
$|x-z|\ge C_*h$, then
\begin{equation}\label{gr:comparison-bound}
 \left|\partial_{h,a}G_{\Omega,h}(m,z)-\partial_{x_a}G_\Omega(x,z)\right|
 \le C\left(\frac h{|x-z|^d}+h\right),
\end{equation}
where $C_*$ and $C$ are independent of $h$.
\end{lemma}

\begin{proof}
We write the discrete and the continuous Green functions of the box
each as the free-space one minus a regular part. Recall
$H_\Omega(\cdot,z)=G_0(\cdot-z)-G_\Omega(\cdot,z)$ from the proof of
Lemma~\ref{ct:holder}, and let
$H_{\Omega,h}(\cdot,z)=G_{0,h}(\cdot-z)-G_{\Omega,h}(\cdot,z)$ on
$\overline{\Omega_h}$. The two sources cancel, so $H_{\Omega,h}(\cdot,z)$
is discrete harmonic in $\Omega_h$. At the nodes other than $z$,
\begin{equation}\label{gr:split}
 G_{\Omega,h}(\cdot,z)-G_\Omega(\cdot,z)
 =(G_{0,h}-G_0)(\cdot-z)-e(\cdot,z),
 \qquad
 e(\cdot,z)=H_{\Omega,h}(\cdot,z)-H_\Omega(\cdot,z).
\end{equation}

\emph{Regularity of $H_\Omega$.}
We show that
\begin{equation}\label{gr:harmonic-correction}
 \sup_{t(z)<r_*}\|H_\Omega(\cdot,z)\|_{C^4(\overline\Omega)}\le C.
\end{equation}
Sources with $t(z)<r_*$ stay a fixed distance from $\partial\Omega$, so
$G_0(\cdot-z)$ is bounded near $\partial\Omega$ with its derivatives.
By the maximum principle, the harmonic function $H_\Omega(\cdot,z)$ with
these boundary values is bounded, and interior estimates bound its
derivatives away from $\partial\Omega$. Near $\partial\Omega$,
$G_\Omega(\cdot,z)$ is bounded, harmonic, and zero on $\partial\Omega$.
As in the proof of Lemma~\ref{ct:holder}, interior estimates after odd
reflections across the faces of the box bound its derivatives there, and
thus those of $H_\Omega(\cdot,z)$.

\emph{Bound for $e$.}
On $\partial\Omega_h$ both $G_{\Omega,h}(\cdot,z)$ and
$G_\Omega(\cdot,z)$ vanish, so
$e(\cdot,z)=(G_{0,h}-G_0)(\cdot-z)$ there, and $|e(\cdot,z)|\le Ch^2$
by \eqref{gr:lattice}, since $z$ stays a fixed distance from
$\partial\Omega$. In $\Omega_h$, $H_{\Omega,h}(\cdot,z)$ is discrete
harmonic and $H_\Omega(\cdot,z)$ is harmonic, so Taylor expansion and
\eqref{gr:harmonic-correction} give
$|\Laph e(\cdot,z)|=|\Laph H_\Omega(\cdot,z)-\Lap H_\Omega(\cdot,z)|\le Ch^2$.
The polynomial $w_\Omega(y)=\frac1{2d}\sum_{a=1}^dy_a(L_a-y_a)$ is
nonnegative on the closed box and satisfies $-\Laph w_\Omega=1$. The
discrete maximum principle, applied to
$Ch^2(1+w_\Omega)\pm e(\cdot,z)$ with a suitable constant $C$, therefore
gives
\begin{equation}\label{gr:correction-error}
 \|e(\cdot,z)\|_{\infty,\overline{\Omega_h}}\le Ch^2,
 \qquad
 \|\nabla_he(\cdot,z)\|_{\infty,E_h}
   \le2h^{-1}\|e(\cdot,z)\|_{\infty,\overline{\Omega_h}}\le Ch.
\end{equation}

\emph{Comparison of the differences.}
Let $r=|x-z|$, and let $\partial_{h,a}G_\Omega(m,z)$ denote the
difference quotient of $G_\Omega(\cdot,z)$ on the edge at $m$. By
\eqref{gr:split},
\[
 \begin{split}
 \partial_{h,a}G_{\Omega,h}(m,z)-\partial_{x_a}G_\Omega(x,z)
 ={}&\partial_{h,a}(G_{0,h}-G_0)(m-z)-\partial_{h,a}e(m,z)\\
 &+\bigl(\partial_{h,a}G_\Omega(m,z)-\partial_{x_a}G_\Omega(x,z)\bigr).
 \end{split}
\]
Since $|m-x|\le C_\lambda h$, we may choose $C_*$ so large that, for
$r\ge C_*h$, every point $y$ of the edge at $m$ and of the segment from $m$ to $x$
satisfies $|y-z|\ge r-C_\lambda h-h/2\ge r/2$. For the first two terms,
\eqref{gr:lattice} at the endpoints of the edge and
\eqref{gr:correction-error} give
$|\partial_{h,a}(G_{0,h}-G_0)(m-z)|\le Ch/r^d$ and
$|\partial_{h,a}e(m,z)|\le Ch$. For the third term, we use that
$G_\Omega=G_0-H_\Omega$ and \eqref{gr:harmonic-correction} give
$|\nabla^sG_\Omega(y,z)|\le C(r^{2-d-s}+1)$ at these points $y$, for
$s=2,3$. By Taylor expansion about $m$,
\[
 \begin{split}
 |\partial_{h,a}G_\Omega(m,z)-\partial_{x_a}G_\Omega(x,z)|
 &\le\frac{h^2}{24}\max_y|\nabla^3G_\Omega(y,z)|
    +|m-x|\max_y|\nabla^2G_\Omega(y,z)|\\
 &\le Ch^2(r^{-d-1}+1)+Ch(r^{-d}+1)\le C(h/r^d+h),
 \end{split}
\]
since $h\le r$. The three bounds prove \eqref{gr:comparison-bound}.
\end{proof}

\begin{lemma}\label{gr:normal}
For $x\in\Gamma$ and $t(z)<r_*$, with $r=|x-z|$,
\begin{equation}\label{gr:normal-pointwise}
 |k_h(x,z)|
 \le C\left(1+(r+h)^{2-d}+\frac{t(z)+h}{(r+h)^d}\right).
\end{equation}
Every distance layer $\Omega_h^\nu$ satisfies
\begin{equation}\label{gr:normal-layer}
 \sup_{x\in\Gamma}h^d\sum_{z\in\Omega_h^\nu}
                         |k_h(x,z)|\le Ch.
\end{equation}
Moreover,
\begin{equation}\label{gr:normal-sums}
 \sup_{x\in\Gamma}h^d\sum_{z\in\mathcal B_h}|k_h(x,z)|\le Ch,
 \qquad
 \sup_{x\in\Gamma}h^d\sum_z|k_h(x,z)|\le C.
\end{equation}
The constants are independent of $h$ and $\nu$.
\end{lemma}

\begin{proof}
\emph{The pointwise bound \eqref{gr:normal-pointwise}.}
We first bound the continuous kernel $n(x)\cdot\nabla_xG_\Omega(x,z)$.
Let $y$ be the point of $\Gamma$ closest to $z$, so that
$|y-z|=t(z)\le r$ and $|x-y|\le2r$. Since $\Gamma$ is $C^2$,
$|n(x)\cdot(x-y)|\le C|x-y|^2$, and therefore
$|n(x)\cdot(x-z)|\le Cr^2+t(z)$. With $G_\Omega=G_0-H_\Omega$,
$\nabla G_0(w)=w/(|\mathbb S^{d-1}|\,|w|^d)$, where
$|\mathbb S^{d-1}|$ is the measure of the unit sphere, and
\eqref{gr:harmonic-correction}, this gives, for $z\ne x$,
\[
 |n(x)\cdot\nabla_xG_\Omega(x,z)|
 \le\frac{|n(x)\cdot(x-z)|}{|\mathbb S^{d-1}|\,r^d}+|\nabla_xH_\Omega(x,z)|
 \le C\left(1+r^{2-d}+\frac{t(z)}{r^d}\right).
\]
Let $r\ge C_*h$. The vertices $m_{a,k}$ satisfy the distance bound in
\eqref{eq:weights}, and the weights $\mu_{a,k}$ are nonnegative with
unit sum. Lemma~\ref{gr:comparison}, applied at each vertex, therefore
gives
$|k_h(x,z)-n(x)\cdot\nabla_xG_\Omega(x,z)|\le C(h/r^d+h)$.
Since $r\le r+h\le2r$, the last two bounds give
\eqref{gr:normal-pointwise} for $r\ge C_*h$. For $r<C_*h$,
\eqref{gr:pointwise-bounds} of Lemma~\ref{gr:pointwise} at each vertex
gives $|k_h(x,z)|\le Ch^{1-d}\le Ch/(r+h)^d$, since $r+h<(C_*+1)h$.

\emph{The sum \eqref{gr:normal-layer} over a distance layer.}
Let $r_\nu=(\nu+1)h$. For $z\in\Omega_h^\nu$ we have
$t(z)+h\le2r_\nu$ and $r+h\ge t(z)+h\ge r_\nu$. We use the ball and the
annuli about $x$ of the proof of Lemma~\ref{gr:whole}. By
Lemma~\ref{gr:count}, the ball or annulus with index $\ell$ contains at most
$C(R_\ell/h)^{d-1}$ points of $\Omega_h^\nu$, and $r+h\ge R_\ell/2$ on
it. Thus $r+h\ge\max\{r_\nu,R_\ell\}/2$ for these points $z$, and
\eqref{gr:normal-pointwise} gives
\[
 h^d\sum_{z\in\Omega_h^\nu}|k_h(x,z)|
 \le Ch\sum_\ell R_\ell^{d-1}
   \Bigl(1+R_\ell^{2-d}+\frac{r_\nu}{\max\{r_\nu,R_\ell\}^d}\Bigr) .
\]
The sums of $R_\ell^{d-1}$ and of $R_\ell$ are bounded, since $R_\ell$
doubles with $\ell$ and $R_\ell\le C$. We split the remaining sum at
$R_\ell=r_\nu$; both parts are geometric sums, and
\[
 \sum_\ell\frac{r_\nu R_\ell^{d-1}}{\max\{r_\nu,R_\ell\}^d}
 =r_\nu^{1-d}\sum_{R_\ell\le r_\nu}R_\ell^{d-1}
  +r_\nu\sum_{R_\ell>r_\nu}R_\ell^{-1}
 \le r_\nu^{1-d}\cdot2r_\nu^{d-1}+r_\nu\cdot2r_\nu^{-1}=4.
\]
This proves \eqref{gr:normal-layer}.

\emph{The sums \eqref{gr:normal-sums}.}
Summing \eqref{gr:normal-layer} over the $\nu_*$ layers in
\eqref{eq:interface-band} gives the first bound. The second
follows from \eqref{gr:whole-bounds} of Lemma~\ref{gr:whole} at each
vertex $m_{a,k}$, since the weights are nonnegative with unit sum.
\end{proof}

\subsection{Approximation estimates}\label{sec:approximation}
\label{fi:sec:consequences}\label{sec:linear-interpolation}\label{sec:reconstruction-estimates}

Since the stencils of irregular nodes and edges cross $\Gamma$, we use
one-sided Taylor expansions about points of $\Gamma$. From here on we
take $h$ so small that the stencil of each irregular node or edge and
each simplex of \eqref{eq:weights} lies in one graph chart.

\begin{lemma}[Taylor expansion]\label{gr:taylor}
Let $\Gamma$ be $C^3$, let $p\in\Gamma$, and let
$z\in\overline{\Omega^\sigma}$ be sufficiently close to $p$. For a function
$v^\sigma$ on $\overline{\Omega^\sigma}$, its affine and quadratic Taylor
polynomials at $p$ are
\[
 v_p^{(1),\sigma}(z)=v^\sigma(p)+\nabla v^\sigma(p)\cdot(z-p),\qquad
 v_p^{(2),\sigma}(z)=v_p^{(1),\sigma}(z)
          +\tfrac12(z-p)^T\nabla^2v^\sigma(p)(z-p).
\]
If $v^\sigma$ is $C^3$ up to $\Gamma$, then
\begin{equation}\label{gr:taylor-cubic}
 \begin{gathered}
 |v^\sigma(z)-v_p^{(2),\sigma}(z)|\le C|z-p|^3,\qquad
 |\nabla v^\sigma(z)-\nabla v_p^{(2),\sigma}(z)|\le C|z-p|^2,\\
 |\nabla^2v^\sigma(z)-\nabla^2v^\sigma(p)|\le C|z-p|.
 \end{gathered}
\end{equation}
If $v^\sigma$ is $C^{1,\gamma}$ up to $\Gamma$ for some $0<\gamma<1$,
then
\begin{equation}\label{gr:taylor-holder}
 |v^\sigma(z)-v_p^{(1),\sigma}(z)|
       \le C\|v^\sigma\|_{C^{1,\gamma}(\overline{\Omega^\sigma})}|z-p|^{1+\gamma}.
\end{equation}
The constant in \eqref{gr:taylor-cubic} depends on $v$ only through
$\|v^\sigma\|_{C^3(\overline{\Omega^\sigma})}$, and the constant in
\eqref{gr:taylor-holder} is independent of $v$.
\end{lemma}

\begin{proof}
The segment from $p$ to $z$ may leave $\overline{\Omega^\sigma}$, so we
extend $v^\sigma$ across $\Gamma$, as in
\cite[Section~2]{BealeLayton2006}. In a graph chart about $p$ we flatten
$\Gamma$ and reflect across it, as in the proof of
\cite[Lemma~6.37]{GilbargTrudinger2001}. This gives a function $w$ on a
ball $\mathbb B_{r_0}(p)$, with $r_0>0$ independent of $p$, such that
$w=v^\sigma$ in $\overline{\Omega^\sigma}\cap\mathbb B_{r_0}(p)$ and, in
the two cases of the lemma,
\[
 \|w\|_{C^3(\mathbb B_{r_0}(p))}
   \le C\|v^\sigma\|_{C^3(\overline{\Omega^\sigma})}
 \qquad\text{or}\qquad
 \|w\|_{C^{1,\gamma}(\mathbb B_{r_0}(p))}
   \le C\|v^\sigma\|_{C^{1,\gamma}(\overline{\Omega^\sigma})} .
\]
The derivatives of $w$ at $p$ are the one-sided limits of those of
$v^\sigma$, so $w$ and $v^\sigma$ have the same Taylor polynomials at
$p$, and they have the same values and derivatives at $z$. For
$|z-p|<r_0$, Taylor's theorem for $w$, $\nabla w$, and $\nabla^2w$ on
the segment from $p$ to $z$, with the remainders bounded by the norms
of $w$ in the last display, gives \eqref{gr:taylor-cubic} and
\eqref{gr:taylor-holder}.
\end{proof}

The next lemma shows that $\mathcal R_\Gamma$ satisfies \eqref{fi:eq:R1} and
\eqref{fi:eq:R2} with $h_{\mathcal R}=h_\Gamma$.

\begin{lemma}[Piecewise linear interpolation]\label{fi:lem:triangles}
Let \(\Gamma\) be \(C^2\). For every nodal vector \(\psi\),
\begin{equation}\label{fi:eq:triangular-inverse}
 \norm{\mathcal R_\Gamma\psi}_{\infty,\Gamma}\le\norm{\psi}_\infty,
 \qquad
 \norm{\nabla_\Gamma \mathcal R_\Gamma\psi}_{\infty,\Gamma}
 \le Ch_\Gamma^{-1}\norm{\psi}_\infty.
\end{equation}
For \(f\in C^2(\Gamma)\),
\begin{equation}\label{fi:eq:triangular-approximation}
 \norm{\mathcal R_\Gamma \cQ_\Gamma f-f}_{\infty,\Gamma}
 +h_\Gamma\norm{\nabla_\Gamma(\mathcal R_\Gamma \cQ_\Gamma f-f)}_{\infty,\Gamma}
 \le Ch_\Gamma^2\norm{f}_{C^2(\Gamma)}.
\end{equation}
The constant \(C\) is independent of \(h_\Gamma\).
\end{lemma}

\begin{proof}
Let $d=3$ and let $K$ be a flat triangle. For a function $w$ on $K$, let
$\Pi_Kw=\sum_{x_\ell\in K}\lambda_{K,\ell}w(x_\ell)$ be its linear
interpolant. Since the lift fixes the vertices, on $K$ we have
\[
 (\mathcal R_\Gamma\psi)\circ \pi_{h_\Gamma}=\sum_{x_\ell\in K}\lambda_{K,\ell}\psi_\ell,\qquad
 (\mathcal R_\Gamma \cQ_\Gamma f-f)\circ \pi_{h_\Gamma}=\Pi_Kw-w
 \quad\text{with }w=f\circ \pi_{h_\Gamma}.
\]
The barycentric coordinates are nonnegative with unit sum. Since $K$ is
shape regular with diameter between $c_Kh_\Gamma$ and $h_\Gamma$, their
gradients are at most $Ch_\Gamma^{-1}$. Hence
$|(\mathcal R_\Gamma\psi)\circ \pi_{h_\Gamma}|\le\norm{\psi}_\infty$
and
$|\nabla((\mathcal R_\Gamma\psi)\circ \pi_{h_\Gamma})|
\le Ch_\Gamma^{-1}\norm{\psi}_\infty$ on $K$. The first of these is the
first bound in \eqref{fi:eq:triangular-inverse}. The interpolation
estimate of \cite[Chapters~11--12]{ErnGuermond2021} is
\[
 \norm{\Pi_Kw-w}_{\infty,K}+h_\Gamma\norm{\nabla(\Pi_Kw-w)}_{\infty,K}
 \le Ch_\Gamma^2|w|_{W^{2,\infty}(K)} .
\]

The bounds on the lift carry these estimates to the cell
$\pi_{h_\Gamma}(K)$. Since $\pi_{h_\Gamma}^{-1}$ has bounded tangential
derivatives, a $C^1$ function $g$ on this cell satisfies
$\norm{\nabla_\Gamma g}_{\infty,\pi_{h_\Gamma}(K)}
\le C\norm{\nabla(g\circ\pi_{h_\Gamma})}_{\infty,K}$.
For unit vectors $\boldsymbol a$ and $\boldsymbol b$ parallel to $K$,
the chain rule and the formula for the surface Hessian in the proof of
Lemma~\ref{lem:jets} give
\[
 \partial_{\boldsymbol a}\partial_{\boldsymbol b}w
 =\nabla_\Gamma^2f(\partial_{\boldsymbol a}\pi_{h_\Gamma},
                   \partial_{\boldsymbol b}\pi_{h_\Gamma})
  +\nabla_\Gamma f\cdot
     \partial_{\boldsymbol a}\partial_{\boldsymbol b}\pi_{h_\Gamma},
\]
with $\nabla_\Gamma f$ and $\nabla_\Gamma^2f$ evaluated at
$\pi_{h_\Gamma}$. With the bounds on the first and second derivatives of
the lift, this gives
$|w|_{W^{2,\infty}(K)}\le C\norm{f}_{C^2(\Gamma)}$. Applied to
$g=\mathcal R_\Gamma\psi$ and to $g=\mathcal R_\Gamma\cQ_\Gamma f-f$,
these bounds give the second bound in \eqref{fi:eq:triangular-inverse}
and \eqref{fi:eq:triangular-approximation} in the interior of each cell.
At an edge or vertex of a cell, the assigned gradient is a convex
average of one-sided gradients and satisfies the same bounds.

For $d=2$, the same argument applies on each interval
$[s_\ell,s_{\ell+1}]$, with the arclength parametrization $x(s)$ in
place of $\pi_{h_\Gamma}$. Since $\partial_sx$ is a unit tangent and
$\partial_s^2x$ is normal, the second derivative is
$\partial_s^2(f\circ x)=\nabla_\Gamma^2f(\partial_sx,\partial_sx)$, and
$|\partial_s^2(f\circ x)|\le\norm{f}_{C^2(\Gamma)}$. At an interface
node $x_\ell$, the derivative \eqref{eq:nodal-derivative} is the average
of the two adjacent slopes and satisfies the same bounds.
\end{proof}

The stability proof needs two estimates in H\"older norms, which follow
from Assumption~\ref{fi:ass:reconstruction}: an inverse estimate for
$\mathcal R\psi$ and an approximation estimate for $\mathcal R\cQ_\Gamma$.

\begin{lemma}\label{fi:lem:holder}
Under Assumption~\ref{fi:ass:reconstruction}, for every fixed
\(0<\gamma<1\), every nodal vector \(\psi\), and every
\(v\in C^\gamma(\Gamma)\),
\begin{align}
 \norm{\mathcal R\psi}_{C^\gamma(\Gamma)}
 &\le C_\gamma(1+h_{\mathcal R}^{-\gamma})\norm{\psi}_\infty,
 \label{fi:eq:rough-holder}\\
 \norm{(\mathcal R\cQ_\Gamma-I)v}_{\infty,\Gamma}
 &\le C_\gamma h_{\mathcal R}^\gamma\norm{v}_{C^\gamma(\Gamma)}.
 \label{fi:eq:holder-consistency}
\end{align}
The constant \(C_\gamma\) is independent of \(h_\Gamma\) and
\(h_{\mathcal R}\), and depends on \(\mathcal R\) only through \(C_R\).
\end{lemma}

\begin{proof}
Let \(q=\mathcal R\psi\). There is a radius \(r_1>0\), depending only on
\(\Gamma\), such that any \(x,y\in\Gamma\) with \(|x-y|<r_1\) lie in a
common graph chart and are joined by a path on \(\Gamma\) of length at
most \(C|x-y|\). Since \(q\) is continuous on \(\Gamma\) and \(C^1\) on
each cell, we may integrate \(\nabla_\Gamma q\) along this path. With
\eqref{fi:eq:R1} and \(\min\{1,t\}\le t^\gamma\) for \(t\ge0\), this
gives
\[
 \begin{aligned}
 |q(x)-q(y)|
 &\le\min\{2\norm{q}_{\infty,\Gamma},
        C\norm{\nabla_\Gamma q}_{\infty,\Gamma}|x-y|\}
  \le C\norm{\psi}_\infty\min\{1,|x-y|/h_{\mathcal R}\}\\
 &\le Ch_{\mathcal R}^{-\gamma}\norm{\psi}_\infty|x-y|^\gamma.
 \end{aligned}
\]
For \(|x-y|\ge r_1\), \eqref{fi:eq:R1} gives
\(|q(x)-q(y)|\le2C_R\norm{\psi}_\infty
\le2C_Rr_1^{-\gamma}\norm{\psi}_\infty|x-y|^\gamma\).
With \(\norm{q}_{\infty,\Gamma}\le C_R\norm{\psi}_\infty\), the two cases
give \eqref{fi:eq:rough-holder}.

For \eqref{fi:eq:holder-consistency} we approximate $v$ by a $C^2$
function, to which \eqref{fi:eq:R2} applies. In each graph chart, with a
partition of unity, we mollify $v$ at a scale proportional to
$h_{\mathcal R}$. Since the mollifier has unit integral and its
derivatives have zero integral, this gives $v_{\mathcal R}\in C^2(\Gamma)$
with
\[
 \norm{v-v_{\mathcal R}}_{\infty,\Gamma}\le C_\gamma h_{\mathcal R}^\gamma\norm{v}_{C^\gamma(\Gamma)},
 \qquad
 \norm{v_{\mathcal R}}_{C^2(\Gamma)}
 \le C_\gamma h_{\mathcal R}^{\gamma-2}\norm{v}_{C^\gamma(\Gamma)}.
\]
By \eqref{fi:eq:R1} and
$\norm{\cQ_\Gamma w}_\infty\le\norm{w}_{\infty,\Gamma}$, we have
$\norm{(\mathcal R\cQ_\Gamma-I)w}_{\infty,\Gamma}
\le(C_R+1)\norm{w}_{\infty,\Gamma}$ for $w\in C(\Gamma)$. We apply this
bound with $w=v-v_{\mathcal R}$ and \eqref{fi:eq:R2} with
$f=v_{\mathcal R}$:
\[
 \norm{(\mathcal R\cQ_\Gamma-I)v}_{\infty,\Gamma}
 \le (C_R+1)\norm{v-v_{\mathcal R}}_{\infty,\Gamma}
       +C_Rh_{\mathcal R}^2\norm{v_{\mathcal R}}_{C^2(\Gamma)}
 \le C_\gamma h_{\mathcal R}^\gamma\norm{v}_{C^\gamma(\Gamma)}.
 \qedhere
\]
\end{proof}

\section{Estimates for the corrected Cartesian grid solver}
\label{ca:section}

\subsection{Bounds in terms of the local truncation error}
\label{gr:residual-section}

\begin{lemma}\label{gr:residual}
Let $e=0$ on $\partial\Omega_h$ and $\Laph e=\tau$ in $\Omega_h$, and let
$\mathcal B_h$ be the interface band \eqref{eq:interface-band}. Then
\begin{equation}\label{gr:residual-bounds}
 \begin{split}
 \|e\|_{\infty,\Omega_h}+\|\partial_{h,n}e\|_{\infty,\Gamma}
      &\le C\bigl(h\|\tau\|_{\infty,\mathcal B_h}+\|\tau\|_{\infty,\Omega_h\setminus\mathcal B_h}\bigr),\\
 \|\nabla_he\|_{\infty,E_h}&\le C\bigl(h|\log h|\|\tau\|_{\infty,\mathcal B_h}+\|\tau\|_{\infty,\Omega_h\setminus\mathcal B_h}\bigr),\\
 \|\nabla_he\|_{2,E_h}&\le C\bigl(h\|\tau\|_{\infty,\mathcal B_h}+\|\tau\|_{\infty,\Omega_h\setminus\mathcal B_h}\bigr).
 \end{split}
\end{equation}
Moreover,
\begin{equation}\label{gr:energy}
 \|\nabla_he\|_{2,E_h}^2
 =-h^d\sum_ze(z)\tau(z)
 \le\|e\|_{\infty,\Omega_h}\|\tau\|_{1,\Omega_h}.
\end{equation}
The constants are independent of $h$.
\end{lemma}

\begin{proof}
In the representation \eqref{gr:representation} of $e$ we separate the
sources in $\mathcal B_h$ from the others:
\[
 |e(x)|\le\|\tau\|_{\infty,\mathcal B_h}h^d\sum_{z\in\mathcal B_h}|G_{\Omega,h}(x,z)|
         +\|\tau\|_{\infty,\Omega_h\setminus\mathcal B_h}h^d\sum_z|G_{\Omega,h}(x,z)| .
\]
The two sums are at most $Ch$ and $C$, by the first bounds of
Lemmas~\ref{gr:band} and~\ref{gr:whole}. The same splitting applies to
$\partial_{h,a}e(m)$, $m\in E_h^a$, with $\partial_{h,a}G_{\Omega,h}(m,z)$
in place of $G_{\Omega,h}(x,z)$, and to $\partial_{h,n}e(x)$,
$x\in\Gamma$, with the kernel $k_h(x,z)$ of
\eqref{gr:normal-representation}. The corresponding sums are at most
$Ch|\log h|$ and $C$, by the second bounds of the same lemmas, and at
most $Ch$ and $C$, by \eqref{gr:normal-sums} in Lemma~\ref{gr:normal}.
This proves the first two lines of \eqref{gr:residual-bounds}.

Summation by parts along each grid line, whose end nodes lie on
$\partial\Omega_h$, gives the identity in \eqref{gr:energy}; edges in a
boundary face have zero differences. For the last line of
\eqref{gr:residual-bounds} we use that $\mathcal B_h$ has at most
$Ch^{1-d}$ points, by Lemma~\ref{gr:count}, so that
\[
 \|\tau\|_{1,\Omega_h}\le\|\tau\|_{\infty,\mathcal B_h}h^d\,\#\mathcal B_h
   +\|\tau\|_{\infty,\Omega_h\setminus\mathcal B_h}h^d\,\#\Omega_h
 \le C\bigl(h\|\tau\|_{\infty,\mathcal B_h}+\|\tau\|_{\infty,\Omega_h\setminus\mathcal B_h}\bigr).
\]
We insert this bound and the bound for $\|e\|_{\infty,\Omega_h}$ in
\eqref{gr:residual-bounds} into \eqref{gr:energy}.
\end{proof}

\begin{remark}
Beale and Layton \cite[Lemmas~2.2 and~2.3]{BealeLayton2006} obtained
similar bounds by writing the local truncation error at irregular nodes
in discrete divergence form. The proof above uses instead the discrete
Green function estimates of Section~\ref{gr:section}.
\end{remark}

\subsection{Accuracy for prescribed jumps}
\label{ca:prescribed-section}

\begin{proposition}\label{ca:prop:prescribed}
Let the expansion points satisfy Assumption~\ref{ass:anchors}. Let
$v=\cP(\tilde f,g,q;v_{\partial\Omega})$ be piecewise $C^4$ on the closed subdomains, and let
$v_h=\cP_h(\tilde f,g,q;v_{\partial\Omega})$. All corrected differences and recovered values and derivatives
use $(\tilde f,g,q)$. Then
\begin{equation}\label{ca:eq:prescribed}
\begin{aligned}
&\|v_h-\cQ_hv\|_{\infty,\Omega_h}
 +\|\nabla_h(v_h-\cQ_hv)\|_{2,E_h}
 +\|\widehat\nabla_hv_h-\nabla v\|_{2,E_h}\\
&\quad+\max_{\sigma=\pm}\bigl(
 \|\cT_h^\sigma v_h-v^\sigma\|_{\infty,\Gamma}
 +\|\cN_h^\sigma v_h-\partial_n v^\sigma\|_{\infty,\Gamma}\bigr)
 \le Ch^2,\\
&\|\nabla_h(v_h-\cQ_hv)\|_{\infty,E_h}
 +\|\widehat\nabla_hv_h-\nabla v\|_{\infty,E_h}
 +\max_{\sigma=\pm}
 \|\cG_h^\sigma v_h-\nabla v^\sigma\|_{\infty,\Gamma}
 \le Ch^2|\log h|,
\end{aligned}
\end{equation}
where $C$ is independent of $h$ and depends on $v$ only through its
one-sided $C^4$ bounds.
\end{proposition}

\begin{proof}
We bound the local truncation error of $\cQ_hv$ by the Taylor expansions
of Lemma~\ref{gr:taylor} and the grid error $e=v_h-\cQ_hv$ by
Lemma~\ref{gr:residual}. The same expansions show that the corrected
differences and recovered values and derivatives of $\cQ_hv$ are
second-order accurate, and those of $v_h$ differ from them by values and
uncorrected differences of $e$.

We first show that the local truncation error
$\tau_h=\Laph \cQ_hv-\tilde f_h-\cC_h(\tilde f,g,q)$ satisfies
\begin{equation}\label{ca:eq:tau}
 |\tau_h(x)|\le Ch\quad(x\in\mathcal B_h),\qquad
 |\tau_h(x)|\le Ch^2\quad(x\notin\mathcal B_h).
\end{equation}
For $x\in\mathcal B_h$ we expand about a point $p\in\Gamma$: we take
$p=p_x$ if $x$ is an irregular node, and a closest point of $\Gamma$ otherwise.
Then $|z-p|\le Ch$ for $z\in S_x$,
by Assumption~\ref{ass:anchors} in the first case and by
\eqref{eq:interface-band} in the second. By \eqref{eq:J2} and
\eqref{eq:jets} in Lemma~\ref{lem:jets}, $J_p^{(2)}=v_p^{(2),+}-v_p^{(2),-}$,
where
$v_p^{(2),\pm}$ are the quadratic Taylor polynomials of $v^\pm$ at $p$
in Lemma~\ref{gr:taylor}. Thus adding $(\chi(x)-\chi(z))J_p^{(2)}$
to $v_p^{(2),\sigma(z)}$ gives $v_p^{(2),\sigma}$, where $\sigma=\sigma(x)$.
With the remainder $r_z=v^{\sigma(z)}(z)-v_p^{(2),\sigma(z)}(z)$, the
first bound in \eqref{gr:taylor-cubic} of Lemma~\ref{gr:taylor} gives
\begin{equation}\label{ca:eq:corrected-sample}
 v^{\sigma(z)}(z)+(\chi(x)-\chi(z))J_p^{(2)}(z)
   =v_p^{(2),\sigma}(z)+r_z,\qquad |r_z|\le Ch^3.
\end{equation}
At a regular node $\chi$ is constant on $S_x$, so no value is corrected
and $\cC_h(\tilde f,g,q)(x)=0$. By \eqref{eq:lapgrid} and
\eqref{eq:source}, and then by \eqref{ca:eq:corrected-sample},
\[
\begin{aligned}
 \Laph \cQ_hv(x)-\cC_h(\tilde f,g,q)(x)
 &=h^{-2}\sum_{z\sim x}\Bigl[v^{\sigma(z)}(z)
      +(\chi(x)-\chi(z))J_p^{(2)}(z)-v^\sigma(x)\Bigr]\\
 &=\Laph v_p^{(2),\sigma}(x)+h^{-2}\sum_{z\sim x}(r_z-r_x).
\end{aligned}
\]
The discrete Laplacian is exact for quadratics, so
$\Laph v_p^{(2),\sigma}(x)=\operatorname{tr}\nabla^2v^\sigma(p)$. Since
$\tilde f_h(x)=\Lap v^\sigma(x)$, the last bound in
\eqref{gr:taylor-cubic} at $z=x$ and the bound for $r_z$ give
\[
 |\tau_h(x)|
 \le |\operatorname{tr}\nabla^2v^\sigma(p)-\Lap v^\sigma(x)|
      +4dh^{-2}\max_{z\in S_x}|r_z|
 \le Ch .
\]
Outside the band, each stencil lies in one subdomain and is
uncorrected. Thus $\tau_h(x)$ is the truncation error of the centered
second differences of a $C^4$ function, which is at most $Ch^2$ by
Taylor's theorem.

The grid error $e$ vanishes on $\partial\Omega_h$ and satisfies
$\Laph e=-\tau_h$, so Lemma~\ref{gr:residual} and \eqref{ca:eq:tau} give
\begin{equation}\label{ca:eq:smooth-grid-error}
 \|e\|_{\infty,\Omega_h}+\|\partial_{h,n}e\|_{\infty,\Gamma}
       +\|\nabla_he\|_{2,E_h}\le Ch^2,
 \qquad \|\nabla_he\|_{\infty,E_h}\le Ch^2|\log h|.
\end{equation}

We now show that the corrected differences of $\cQ_hv$ are second-order
accurate:
\begin{equation}\label{ca:eq:exact-edge}
 \|\widehat\nabla_h\cQ_hv-\nabla v\|_{\infty,E_h}\le Ch^2.
\end{equation}
Let $m\in E_h^a$, with endpoints $z_\pm$, and let $\sigma=\sigma(m)$. If
the closed edge does not meet $\Gamma$, it lies in one subdomain and
carries no correction, and Taylor's theorem gives
$|\partial_{h,a}\cQ_hv(m)-\partial_av(m)|\le Ch^2$. Otherwise we take
$p=p_m$ if the edge is an irregular edge, and a point $p$ of $\Gamma$ on
the edge if it is a regular edge. Then $|z-p|\le Ch$ for $z\in S_m$, by
Assumption~\ref{ass:anchors} in the first case. In the second case
$\chi$ is constant on $S_m$, so there is no correction and the points
$z_+$, $z_-$, and $m$ lie in $\overline{\Omega^\sigma}$, as
Lemma~\ref{gr:taylor} requires. As in \eqref{ca:eq:corrected-sample},
with $m$ in place of $x$, the endpoint values converted to side $\sigma$
in \eqref{eq:edge} equal $v_p^{(2),\sigma}(z_\pm)+r_\pm$ with
$|r_\pm|\le Ch^3$. The centered difference is exact for quadratics, so
the corrected difference of $\cQ_hv$ at $m$ equals
$\partial_av_p^{(2),\sigma}(m)+(r_+-r_-)/h$. By the second bound in
\eqref{gr:taylor-cubic} at $z=m$,
\[
 |\widehat\partial_{h,a}\cQ_hv(m)-\partial_av^\sigma(m)|
 \le|\partial_av_p^{(2),\sigma}(m)-\partial_av^\sigma(m)|
   +\frac{|r_+|+|r_-|}h
 \le Ch^2.
\]

Next we show that the recovered values and derivatives of $\cQ_hv$ have
errors $O(h^2)$. Let $x\in\Gamma$ and $\sigma\in\{-,+\}$, and let $z_k$
be the vertices of the simplex used in \eqref{eq:T}, so that
$|z_k-x|\le C_\lambda h$ by \eqref{eq:weights}. Since
$J_x^{(1)}=v_x^{(1),+}-v_x^{(1),-}$,
\[
 \bigl|v^{\sigma(z_k)}(z_k)+(\chi_\sigma-\chi(z_k))J_x^{(1)}(z_k)
        -v_x^{(1),\sigma}(z_k)\bigr|
 =\bigl|v^{\sigma(z_k)}(z_k)-v_x^{(1),\sigma(z_k)}(z_k)\bigr|
 \le Ch^2.
\]
The inequality follows from the first bound in \eqref{gr:taylor-cubic}
and the bound $C|z_k-x|^2$ for the quadratic term of
$v_x^{(2),\sigma(z_k)}(z_k)$. By \eqref{eq:weights}, the weights are
nonnegative with unit sum and reproduce affine functions, so
$\sum_k\lambda_kv_x^{(1),\sigma}(z_k)=v^\sigma(x)$ and
$|\cT_h^\sigma\cQ_hv(x)-v^\sigma(x)|\le Ch^2$.

For a gradient component, let $m=m_{a,k}$ be an edge midpoint used in
\eqref{eq:Gtrace}, so that $|m-x|\le C_\lambda h$. Since
$\partial_aJ_x^{(2)}=\partial_av_x^{(2),+}-\partial_av_x^{(2),-}$,
\[
\begin{aligned}
 &\bigl|\widehat\partial_{h,a}\cQ_hv(m)
  +(\chi_\sigma-\chi(m))\partial_aJ_x^{(2)}(m)
   -\partial_av_x^{(2),\sigma}(m)\bigr|\\
 &\quad\le\bigl|\widehat\partial_{h,a}\cQ_hv(m)-\partial_av^{\sigma(m)}(m)\bigr|
    +\bigl|\partial_av^{\sigma(m)}(m)-\partial_av_x^{(2),\sigma(m)}(m)\bigr|
 \le Ch^2,
\end{aligned}
\]
by \eqref{ca:eq:exact-edge} and the second bound in
\eqref{gr:taylor-cubic} with $p=x$. The function
$\partial_av_x^{(2),\sigma}$ is affine and equals $\partial_av^\sigma(x)$
at $x$, and the weights $\mu_{a,k}$ reproduce affine functions, so
$\sum_k\mu_{a,k}\partial_av_x^{(2),\sigma}(m_{a,k})=\partial_av^\sigma(x)$.
Hence $|\cG_{h,a}^\sigma\cQ_hv(x)-\partial_av^\sigma(x)|\le Ch^2$, and
taking the normal component gives
$|\cN_h^\sigma\cQ_hv(x)-\partial_nv^\sigma(x)|\le Ch^2$.

It remains to pass from $\cQ_hv$ to $v_h$. For fixed data the correction
terms in \eqref{eq:edge}, \eqref{eq:T}, and \eqref{eq:Gtrace} do not
depend on the grid function, so they cancel in the differences:
\[
 \begin{gathered}
 \widehat\nabla_hv_h-\widehat\nabla_h\cQ_hv=\nabla_he,\qquad
 \cT_h^\sigma v_h(x)-\cT_h^\sigma \cQ_hv(x)=\sum_k\lambda_ke(z_k),\\
 \cG_{h,a}^\sigma v_h(x)-\cG_{h,a}^\sigma \cQ_hv(x)
   =\sum_k\mu_{a,k}\partial_{h,a}e(m_{a,k}),\qquad
 \cN_h^\sigma v_h(x)-\cN_h^\sigma \cQ_hv(x)=\partial_{h,n}e(x) .
 \end{gathered}
\]
Since the weights are nonnegative with unit sum, the bounds for
$\cQ_hv$, including \eqref{ca:eq:exact-edge}, give
\begin{equation}\label{ca:eq:recovery-transfer}
\begin{gathered}
 |\cT_h^\sigma v_h(x)-v^\sigma(x)|\le\|e\|_{\infty,\Omega_h}+Ch^2,\qquad
 |\cN_h^\sigma v_h(x)-\partial_n v^\sigma(x)|\le|\partial_{h,n}e(x)|+Ch^2,\\
 |\cG_{h,a}^\sigma v_h(x)-\partial_av^\sigma(x)|
     \le\|\nabla_he\|_{\infty,E_h}+Ch^2,\qquad
 \|\widehat\nabla_hv_h-\nabla v\|_{\infty,E_h}
     \le\|\nabla_he\|_{\infty,E_h}+Ch^2 .
\end{gathered}
\end{equation}
On $E_h$ the discrete $L^2$ norm is at most a constant times the maximum
norm, so \eqref{ca:eq:exact-edge} also gives
$\|\widehat\nabla_hv_h-\nabla v\|_{2,E_h}\le\|\nabla_he\|_{2,E_h}+Ch^2$.
With \eqref{ca:eq:smooth-grid-error}, these bounds give
\eqref{ca:eq:prescribed}.
\end{proof}

\subsection{Consistency of the discrete single-layer potential}
\label{ca:comparison-section}

We now compare $\cS_h$ and $\Kh$ with $\cS$ and $\cK'$ for densities of
low regularity. The dependence of the bounds on the density norms gives
the perturbation bound for the BIE matrix in the proof of
Proposition~\ref{fi:thm:stability}.

We first treat a scheme that uses only the affine part of the jump
corrections. In \eqref{eq:source} and \eqref{eq:edge} we replace the
correction polynomial $J_p^{(2)}$ by its affine part \eqref{eq:J1},
which for the data $(0,0,q)$ is $J_p^{(1)}(z)=q(p)n(p)\cdot(z-p)$.
In the recovered gradient \eqref{eq:Gtrace} we replace
$\nabla J_x^{(2)}$ by $\nabla J_x^{(1)}=q(x)n(x)$. The grid, expansion
points, sides, and simplices of \eqref{eq:weights} are unchanged. A
superscript $(1)$ marks the correction term, solution, corrected
differences, and recovered values and derivatives of this affine scheme.
Thus $\cS_h^{(1)}q$ denotes its solution for the data $(0,0,q)$, and
$\cK'^{(1)}_hq$ its average recovered normal derivative. The affine
scheme uses no surface gradient of $q$, so it is defined for every
$q\in C^\gamma(\Gamma)$.

\begin{lemma}[Consistency with affine jump corrections]\label{ca:lem:affine}
Let the expansion points satisfy Assumption~\ref{ass:anchors}. For
$0<\gamma<1$ and every $q\in C^\gamma(\Gamma)$,
\begin{equation}\label{ca:eq:affine-comparison}
 \|\cK'^{(1)}_hq-\cK'q\|_{\infty,\Gamma}
 \le Ch^\gamma\|q\|_{C^\gamma(\Gamma)},
\end{equation}
and
\begin{equation}\label{ca:eq:affine-gradient-comparison}
\begin{aligned}
 &\|\widehat\nabla_h^{(1)}\cS_h^{(1)}q-\nabla\cS q\|_{\infty,E_h}
  +\max_{\sigma=\pm}\|\cG_h^{\sigma,(1)}\cS_h^{(1)}q
                   -\nabla(\cS q)^\sigma\|_{\infty,\Gamma}
 \le Ch^\gamma|\log h|\|q\|_{C^\gamma(\Gamma)}.
\end{aligned}
\end{equation}
The constant is independent of $h$ and $q$.
\end{lemma}

\begin{proof}
Let $v=\cS q$. As in the proof of Proposition~\ref{ca:prop:prescribed},
we bound the local truncation error of $\cQ_hv$, then the grid error,
and finally the errors of the corrected differences and recovered
derivatives.

We first estimate the local truncation error. Lemma~\ref{ct:holder}
gives $\jump{v}=0$, $\jump{\nabla v}=qn$, and
\begin{equation}\label{ca:eq:continuous-holder}
 \sum_{\sigma=\pm}\|v^\sigma\|_{C^{1,\gamma}(\overline{\Omega^\sigma})}
 \le C\|q\|_{C^\gamma(\Gamma)}.
\end{equation}
Let $\tau_h=\Laph \cQ_hv-\cC_h^{(1)}(0,0,q)$ and
$e=\cS_h^{(1)}q-\cQ_hv$, so that $e=0$ on $\partial\Omega_h$ and
$\Laph e=-\tau_h$. For $x\in\mathcal B_h$ we choose $p\in\Gamma$ as in
the proof of Proposition~\ref{ca:prop:prescribed}, so that
$|z-p|\le Ch$ for $z\in S_x$. The affine Taylor polynomials
of Lemma~\ref{gr:taylor} satisfy $v_p^{(1),+}-v_p^{(1),-}=J_p^{(1)}$, so
\eqref{gr:taylor-holder} and \eqref{ca:eq:continuous-holder} give, for
$z\in S_x$,
\[
 v^{\sigma(z)}(z)+(\chi(x)-\chi(z))J_p^{(1)}(z)
 =v_p^{(1),\sigma(x)}(z)+r_z,
 \qquad |r_z|\le Ch^{1+\gamma}\|q\|_{C^\gamma(\Gamma)}.
\]
The discrete Laplacian annihilates affine functions, so by
\eqref{eq:lapgrid} and \eqref{eq:source}
\[
 |\tau_h(x)|=\Bigl|h^{-2}\sum_{z\sim x}(r_z-r_x)\Bigr|
 \le4dh^{-2}\max_{z\in S_x}|r_z|
 \le Ch^{\gamma-1}\|q\|_{C^\gamma(\Gamma)}\qquad(x\in\mathcal B_h).
\]

Now let $\nu_* h\le t(x)<r_*$, and write $t=t(x)$. Since $\nu_*\ge5$, the
stencil of $x$ lies in $\mathbb B_{t/4}(x)$. The ball
$\mathbb B_{t/2}(x)$ lies on one side of $\Gamma$, so $x$ is a regular node and
$v$ is harmonic in this ball. Thus $\tau_h(x)$ is the sum over $a$ of
the truncation errors of the second differences. Let $v_x^{(1)}$ be the
affine Taylor polynomial of $v$ at $x$. By Taylor's theorem, interior
estimates for the harmonic function $v-v_x^{(1)}$, and
\eqref{ca:eq:continuous-holder},
\[
 |\tau_h(x)|\le\frac{dh^2}{12}\sup_{\mathbb B_{t/4}(x)}|\nabla^4v|
 \le Ch^2t^{-4}\sup_{\mathbb B_{t/2}(x)}|v-v_x^{(1)}|
 \le Ch^2t^{\gamma-3}\|q\|_{C^\gamma(\Gamma)} .
\]
Since $t(x)+h\le(\nu_*+1)h$ on $\mathcal B_h$ and $t(x)+h\le2t(x)$ off
it, the two bounds for $\tau_h$ combine to
\begin{equation}\label{ca:eq:affine-residual}
 |\tau_h(x)|\le Ch^2(t(x)+h)^{\gamma-3}\|q\|_{C^\gamma(\Gamma)}
 \qquad(t(x)<r_*).
\end{equation}
Where $t\ge r_*$, $v$ is harmonic. Odd reflections across the box faces,
repeated at edges and corners, extend it harmonically across
$\partial\Omega$. Interior estimates and
\eqref{ca:eq:continuous-holder} then bound its derivatives through
order four by $C\|q\|_{C^\gamma(\Gamma)}$ up to $\partial\Omega$, so
$|\tau_h|\le Ch^2\|q\|_{C^\gamma(\Gamma)}$ where $t\ge r_*$.

Next we bound the grid error. In \eqref{gr:normal-representation} we
group the sources with $t(z)<r_*$ by the distance layers
$\Omega_h^\nu$, on which $t(z)+h\ge(\nu+1)h$. For $x\in\Gamma$,
\begin{equation}\label{ca:eq:affine-grid-normal}
\begin{aligned}
 |\partial_{h,n}e(x)|
 &\le Ch^2\|q\|_{C^\gamma(\Gamma)}\Bigl[
  \sum_{\nu\ge0}((\nu+1)h)^{\gamma-3}\,
       h^d\!\!\sum_{z\in\Omega_h^\nu}|k_h(x,z)|
    +h^d\sum_z|k_h(x,z)|\Bigr]\\
 &\le Ch^\gamma\|q\|_{C^\gamma(\Gamma)}\sum_{\nu\ge0}(\nu+1)^{\gamma-3}
       +Ch^2\|q\|_{C^\gamma(\Gamma)}
 \le Ch^\gamma\|q\|_{C^\gamma(\Gamma)}.
\end{aligned}
\end{equation}
The first inequality uses \eqref{ca:eq:affine-residual} and the bound
for $\tau_h$ where $t\ge r_*$. The second uses \eqref{gr:normal-layer}
and \eqref{gr:normal-sums} in Lemma~\ref{gr:normal}, and the series
converges since $\gamma-3<-1$. For $\partial_{h,a}e(m)$ with
$m\in E_h^a$, we use the difference of \eqref{gr:representation} in the
same way. By Lemma~\ref{gr:band}, each layer sum
$h^d\sum_{z\in\Omega_h^\nu}|\partial_{h,a}G_{\Omega,h}(m,z)|$ is at most
$Ch|\log h|$, and by Lemma~\ref{gr:whole} the sum over all $z$ is at
most $C$. Thus
\begin{equation}\label{ca:eq:affine-grid-grad}
\begin{aligned}
 \|\nabla_he\|_{\infty,E_h}
 &\le Ch^3|\log h|\,\|q\|_{C^\gamma(\Gamma)}
      \sum_{\nu\ge0}((\nu+1)h)^{\gamma-3}
   +Ch^2\|q\|_{C^\gamma(\Gamma)}\\
 &\le Ch^\gamma|\log h|\,\|q\|_{C^\gamma(\Gamma)}.
\end{aligned}
\end{equation}

We now show that the corrected differences of $\cQ_hv$ in the affine
scheme satisfy, for every $m\in E_h^a$,
\begin{equation}\label{ca:eq:affine-exact-edge}
 |\widehat\partial_{h,a}^{(1)}\cQ_hv(m)-\partial_av^{\sigma(m)}(m)|
 \le Ch^\gamma\|q\|_{C^\gamma(\Gamma)}.
\end{equation}
Let $z_\pm$ be the endpoints of the edge, and let $\sigma=\sigma(m)$. If
the closed edge does not meet $\Gamma$, it lies in one subdomain and
carries no correction. By the mean value theorem,
$\partial_{h,a}\cQ_hv(m)=\partial_av(\xi)$ at a point $\xi$ of the edge,
and \eqref{ca:eq:continuous-holder} gives
\eqref{ca:eq:affine-exact-edge}. Otherwise we choose $p\in\Gamma$ as in
the proof of Proposition~\ref{ca:prop:prescribed}, so that
$|z-p|\le Ch$ for $z\in S_m$. By \eqref{gr:taylor-holder} in
Lemma~\ref{gr:taylor} and \eqref{ca:eq:continuous-holder}, the endpoint
values converted to side $\sigma$ equal $v_p^{(1),\sigma}(z_\pm)+r_\pm$
with $|r_\pm|\le Ch^{1+\gamma}\|q\|_{C^\gamma(\Gamma)}$. Since
$v_p^{(1),\sigma}$ is affine with gradient $\nabla v^\sigma(p)$,
the corrected difference at $m$ equals
$\partial_av^\sigma(p)+(r_+-r_-)/h$, and
\[
 |\widehat\partial_{h,a}^{(1)}\cQ_hv(m)-\partial_av^\sigma(m)|
 \le|\partial_av^\sigma(p)-\partial_av^\sigma(m)|+\frac{|r_+|+|r_-|}h
 \le Ch^\gamma\|q\|_{C^\gamma(\Gamma)},
\]
where the first term is bounded by \eqref{ca:eq:continuous-holder}.

Next we bound the recovered gradient of $\cQ_hv$ in the affine scheme.
Let $x\in\Gamma$ and $\sigma\in\{-,+\}$, and let $m=m_{a,k}$, so that
$|m-x|\le C_\lambda h$ by \eqref{eq:weights}. Since
$\jump{\nabla v}=qn$, we have
$\partial_av^{\sigma(m)}(x)+(\chi_\sigma-\chi(m))q(x)n_a(x)
=\partial_av^\sigma(x)$, and therefore
\[
\begin{aligned}
 &\bigl|\widehat\partial_{h,a}^{(1)}\cQ_hv(m)
   +(\chi_\sigma-\chi(m))q(x)n_a(x)-\partial_av^\sigma(x)\bigr|\\
 &\quad\le\bigl|\widehat\partial_{h,a}^{(1)}\cQ_hv(m)
              -\partial_av^{\sigma(m)}(m)\bigr|
   +\bigl|\partial_av^{\sigma(m)}(m)-\partial_av^{\sigma(m)}(x)\bigr|
 \le Ch^\gamma\|q\|_{C^\gamma(\Gamma)},
\end{aligned}
\]
by \eqref{ca:eq:affine-exact-edge} and \eqref{ca:eq:continuous-holder}.
The weights $\mu_{a,k}$ are nonnegative with unit sum, so the same bound
holds for $|\cG_{h,a}^{\sigma,(1)}\cQ_hv(x)-\partial_av^\sigma(x)|$.

It remains to pass from $\cQ_hv$ to $\cS_h^{(1)}q$. The correction terms
cancel in the differences, so, as in \eqref{ca:eq:recovery-transfer},
this bound and \eqref{ca:eq:affine-exact-edge} give
\[
\begin{aligned}
 |\cN_h^{\sigma,(1)}\cS_h^{(1)}q(x)-\partial_nv^\sigma(x)|
   &\le|\partial_{h,n}e(x)|+Ch^\gamma\|q\|_{C^\gamma(\Gamma)},\\
 |\cG_{h,a}^{\sigma,(1)}\cS_h^{(1)}q(x)-\partial_av^\sigma(x)|
   &\le\|\nabla_he\|_{\infty,E_h}+Ch^\gamma\|q\|_{C^\gamma(\Gamma)},\\
 \|\widehat\nabla_h^{(1)}\cS_h^{(1)}q-\nabla v\|_{\infty,E_h}
   &\le\|\nabla_he\|_{\infty,E_h}+Ch^\gamma\|q\|_{C^\gamma(\Gamma)} .
\end{aligned}
\]
With \eqref{ca:eq:affine-grid-grad}, the last two lines prove
\eqref{ca:eq:affine-gradient-comparison}. By \eqref{ct:eq:jumps} in
Lemma~\ref{ct:holder}, $\cK'q=\tfrac12(\partial_n v^++\partial_n v^-)$,
and $\cK'^{(1)}_hq$ is the average of
$\cN_h^{\pm,(1)}\cS_h^{(1)}q$. Averaging the first line over
$\sigma=\pm$ and using \eqref{ca:eq:affine-grid-normal}, we obtain
\eqref{ca:eq:affine-comparison}.
\end{proof}

Quadratic corrections also use the surface gradient of the density.
For the data $(0,0,q)$, the Hessian jump in \eqref{eq:jets} of
Lemma~\ref{lem:jets} is
\begin{equation}\label{ca:eq:layer-hessian}
 \jump{\nabla^2\cS q}=-q\mathsf B
   +\nabla_\Gamma q\otimes n+n\otimes\nabla_\Gamma q
   +q\operatorname{tr}(\mathsf B)\,n\otimes n.
\end{equation}
For piecewise $C^1$ densities, this formula uses the assigned gradient
of Section~\ref{sec:triangles}. Since $\mathsf B$ is bounded on
$\Gamma$,
\begin{equation}\label{ca:eq:layer-hessian-bound}
 \|\jump{\nabla^2\cS q}\|_{\infty,\Gamma}
 \le C\bigl(\|q\|_{\infty,\Gamma}+\|\nabla_\Gamma q\|_{\infty,\Gamma}\bigr).
\end{equation}

\begin{lemma}[Consistency with quadratic jump corrections]\label{ca:lem:comparison}
Let the expansion points satisfy Assumption~\ref{ass:anchors}, let
$0<\gamma<1$, and let $q$ be a continuous piecewise $C^1$ density. If
all corrected differences and recovered values and derivatives use the
data $(0,0,q)$, then
\begin{equation}\label{ca:eq:comparison}
 \|\Kh q-\cK'q\|_{\infty,\Gamma}
 \le C\bigl(h^\gamma\|q\|_{C^\gamma(\Gamma)}
        +h\|\nabla_\Gamma q\|_{\infty,\Gamma}+h\|q\|_{\infty,\Gamma}\bigr),
\end{equation}
and
\begin{equation}\label{ca:eq:gradient-comparison}
\begin{aligned}
 &\|\widehat\nabla_h\cS_hq-\nabla\cS q\|_{\infty,E_h}
  +\max_{\sigma=\pm}
    \|\cG_h^\sigma\cS_hq-\nabla(\cS q)^\sigma\|_{\infty,\Gamma}\\
 &\qquad\le C|\log h|\bigl(h^\gamma\|q\|_{C^\gamma(\Gamma)}
            +h\|\nabla_\Gamma q\|_{\infty,\Gamma}+h\|q\|_{\infty,\Gamma}\bigr).
\end{aligned}
\end{equation}
The constant is independent of $h$, of $q$, and of the cells on which
$q$ is $C^1$.
\end{lemma}

\begin{proof}
If $\|\nabla_\Gamma q\|_{\infty,\Gamma}$ is infinite, there is nothing
to prove. Otherwise $q$ is Lipschitz and therefore in
$C^\gamma(\Gamma)$, so Lemma~\ref{ca:lem:affine} applies, and we compare
the quadratic scheme with the affine scheme.

We first bound the grid difference $w=\cS_hq-\cS_h^{(1)}q$, which
vanishes on $\partial\Omega_h$. The two correction polynomials differ by
their quadratic term
$(J_p^{(2)}-J_p^{(1)})(z)=\tfrac12(z-p)^T\jump{\nabla^2\cS q}(p)(z-p)$,
and $|z-p|\le C_p h$ on the stencils of irregular nodes and edges by
Assumption~\ref{ass:anchors}. Thus, by \eqref{eq:source},
\[
 |\Laph w(x)|
 =|\cC_h(0,0,q)(x)-\cC_h^{(1)}(0,0,q)(x)|
 \le C\|\jump{\nabla^2\cS q}\|_{\infty,\Gamma}\mathbf1_{\mathcal B_h}(x).
\]
Since $\Laph w$ vanishes outside $\mathcal B_h$, Lemma~\ref{gr:residual}
gives
\begin{equation}\label{ca:eq:quadratic-grid}
 \|\partial_{h,n}w\|_{\infty,\Gamma}\le Ch\|\jump{\nabla^2\cS q}\|_{\infty,\Gamma},
 \qquad \|\nabla_hw\|_{\infty,E_h}\le Ch|\log h|\|\jump{\nabla^2\cS q}\|_{\infty,\Gamma}.
\end{equation}

Next we bound the changes in the correction terms. For an edge with
midpoint $m$ and endpoints $z_\pm$, the correction term in
\eqref{eq:edge} changes by at most
$h^{-1}\sum_\pm|(J_{p_m}^{(2)}-J_{p_m}^{(1)})(z_\pm)|
\le Ch\|\jump{\nabla^2\cS q}\|_{\infty,\Gamma}$, again by
Assumption~\ref{ass:anchors}. In the recovered gradient at
$x\in\Gamma$, the conversion terms use
$\partial_aJ_x^{(2)}(m)=q(x)n_a(x)+\ee_a^T\jump{\nabla^2\cS q}(x)(m-x)$
in place of $q(x)n_a(x)$. Since $|m_{a,k}-x|\le Ch$ and the weights
$\mu_{a,k}$ are nonnegative with unit sum by \eqref{eq:weights}, the
weighted sum of the conversion terms in each component changes by at
most $Ch\|\jump{\nabla^2\cS q}\|_{\infty,\Gamma}$. By \eqref{eq:Gtrace}
and \eqref{eq:rawnormal}, the recovered normal derivative changes by
$\partial_{h,n}w(x)$ and by the normal component of the weighted
averages of these two changes. Thus \eqref{ca:eq:quadratic-grid} gives
\[
 |\cN_h^\sigma\cS_hq(x)-\cN_h^{\sigma,(1)}\cS_h^{(1)}q(x)|
 \le|\partial_{h,n}w(x)|+Ch\|\jump{\nabla^2\cS q}\|_{\infty,\Gamma}
 \le Ch\|\jump{\nabla^2\cS q}\|_{\infty,\Gamma} ,
\]
and averaging over $\sigma=\pm$ bounds
$\|\Kh q-\cK'^{(1)}_hq\|_{\infty,\Gamma}$ by the same quantity. For the
gradients, the same calculation with $\nabla_hw$ in place of
$\partial_{h,n}w$ and the second bound in \eqref{ca:eq:quadratic-grid}
give
\begin{equation}\label{ca:eq:quadratic-gradient}
 \|\widehat\nabla_h\cS_hq-\widehat\nabla_h^{(1)}\cS_h^{(1)}q\|_{\infty,E_h}
  +\max_{\sigma=\pm}\|\cG_h^\sigma\cS_hq
                  -\cG_h^{\sigma,(1)}\cS_h^{(1)}q\|_{\infty,\Gamma}
 \le Ch|\log h|\|\jump{\nabla^2\cS q}\|_{\infty,\Gamma}.
\end{equation}
It remains to combine these bounds with Lemma~\ref{ca:lem:affine}. By
the triangle inequality and \eqref{ca:eq:affine-comparison},
$\|\Kh q-\cK'q\|_{\infty,\Gamma}\le
Ch\|\jump{\nabla^2\cS q}\|_{\infty,\Gamma}
+Ch^\gamma\|q\|_{C^\gamma(\Gamma)}$, and
\eqref{ca:eq:layer-hessian-bound} gives \eqref{ca:eq:comparison}. In the
same way, \eqref{ca:eq:quadratic-gradient} and
\eqref{ca:eq:affine-gradient-comparison} give
\eqref{ca:eq:gradient-comparison}.
\end{proof}

\subsection{Boundedness of the discrete single-layer potential}
\label{ca:response-section}\label{cv:sec:maximum-gradient}

Finally, to bound the effect of density errors on the solution, we bound
the discrete single-layer potential and its recovered values and
derivatives.

\begin{lemma}\label{ca:lem:response}
Let the expansion points satisfy Assumption~\ref{ass:anchors}, and let
$q$ be a continuous piecewise $C^1$ density. If all corrected
differences and recovered values and derivatives use the data $(0,0,q)$, then
\begin{equation}\label{ca:eq:response}
\begin{aligned}
 &\|\cS_hq\|_{\infty,\Omega_h}+\|\nabla_h\cS_hq\|_{2,E_h}
 +\|\widehat\nabla_h\cS_hq\|_{2,E_h}\\
 &\quad+\max_{\sigma=\pm}
   \bigl(\|\cT_h^\sigma\cS_hq\|_{\infty,\Gamma}
         +\|\cN_h^\sigma\cS_hq\|_{\infty,\Gamma}\bigr)
 \le C\trinorm{q}_h.
\end{aligned}
\end{equation}
The constant is independent of $h$, of $q$, and of the cells on which
$q$ is $C^1$.
\end{lemma}

\begin{proof}
We first bound the correction terms. By \eqref{eq:J2}
and \eqref{ca:eq:layer-hessian-bound},
\[
 |J_p^{(2)}(z)|\le Ch\|q\|_{\infty,\Gamma}
   +Ch^2\bigl(\|q\|_{\infty,\Gamma}+\|\nabla_\Gamma q\|_{\infty,\Gamma}\bigr)
 \qquad (|z-p|\le Ch).
\]
By Assumption~\ref{ass:anchors}, this bound applies to each of the $2d$
terms of the source formula \eqref{eq:source}, so
\begin{equation}\label{ca:eq:source-bound}
 |\cC_h(0,0,q)(x)|
 \le C\bigl(h^{-1}\|q\|_{\infty,\Gamma}+\|q\|_{\infty,\Gamma}
        +\|\nabla_\Gamma q\|_{\infty,\Gamma}\bigr)\mathbf1_{\mathcal B_h}(x)
 \le Ch^{-1}\trinorm{q}_h\mathbf1_{\mathcal B_h}(x).
\end{equation}
Since $\Laph\cS_hq=\cC_h(0,0,q)$ vanishes outside $\mathcal B_h$,
Lemma~\ref{gr:residual} gives
\begin{equation}\label{ca:eq:raw-response}
 \|\cS_hq\|_{\infty,\Omega_h}+\|\partial_{h,n}\cS_hq\|_{\infty,\Gamma}
 \le C\trinorm{q}_h.
\end{equation}
The corrected and uncorrected differences of $\cS_hq$ at an edge
midpoint $m$ differ by the correction term in \eqref{eq:edge}. By
Assumption~\ref{ass:anchors}, the bound for $J_p^{(2)}$ with $p=p_m$
gives the first line of \eqref{ca:eq:direct-response}. For
$x\in\Gamma$, $|m_{a,k}-x|\le Ch$ and $|z_k-x|\le Ch$ by
\eqref{eq:weights}, and \eqref{ca:eq:layer-hessian-bound} gives the
other two:
\begin{equation}\label{ca:eq:direct-response}
\begin{aligned}
 |\widehat\partial_{h,a}\cS_hq(m)-\partial_{h,a}\cS_hq(m)|
   &\le C\trinorm{q}_h,\\
 |\nabla J_x^{(2)}(m_{a,k})|
   &\le \|q\|_{\infty,\Gamma}+Ch\bigl(\|q\|_{\infty,\Gamma}+\|\nabla_\Gamma q\|_{\infty,\Gamma}\bigr)
   \le C\trinorm{q}_h,\\
 |J_x^{(1)}(z_k)|&\le Ch\|q\|_{\infty,\Gamma}.
\end{aligned}
\end{equation}

Next we bound the recovered values and derivatives. The weights in
\eqref{eq:weights} are nonnegative with unit sum. Thus, by \eqref{eq:T},
\eqref{ca:eq:raw-response}, and the last line of
\eqref{ca:eq:direct-response},
\[
 |\cT_h^\sigma\cS_hq(x)|
 \le\max_k\bigl(|\cS_hq(z_k)|+|J_x^{(1)}(z_k)|\bigr)
 \le\|\cS_hq\|_{\infty,\Omega_h}+Ch\|q\|_{\infty,\Gamma}
 \le C\trinorm{q}_h.
\]
By \eqref{eq:Gtrace} and \eqref{eq:rawnormal},
\[
\begin{aligned}
 \cN_h^\sigma\cS_hq(x)=\partial_{h,n}\cS_hq(x)
 +\sum_{a=1}^dn_a(x)\sum_k\mu_{a,k}
   \Bigl[&\widehat\partial_{h,a}\cS_hq(m_{a,k})-\partial_{h,a}\cS_hq(m_{a,k})\\
     &+(\chi_\sigma-\chi(m_{a,k}))
        \partial_aJ_x^{(2)}(m_{a,k})\Bigr],
\end{aligned}
\]
and \eqref{ca:eq:raw-response} and the first two lines of
\eqref{ca:eq:direct-response} bound the right side by
$C\trinorm{q}_h$.

It remains to bound $\nabla_h\cS_hq$ and $\widehat\nabla_h\cS_hq$ in the
discrete $L^2$ norm. By the energy bound \eqref{gr:energy} of
Lemma~\ref{gr:residual}, \eqref{ca:eq:raw-response},
\eqref{ca:eq:source-bound}, and Lemma~\ref{gr:count},
\[
 \|\nabla_h\cS_hq\|_{2,E_h}^2
 \le \|\cS_hq\|_{\infty,\Omega_h}\|\cC_h(0,0,q)\|_{1,\Omega_h}
 \le C\trinorm{q}_h\cdot Ch^{d-1}\,\#\mathcal B_h\,\trinorm{q}_h
 \le C\trinorm{q}_h^2.
\]
The corrected and uncorrected differences differ only at irregular
edges. The midpoints of these edges lie within $h/2$ of $\Gamma$, on the
translated lattices $E_h^a$ of spacing $h$, so the counting argument of
Lemma~\ref{gr:count} shows that there are at most $Ch^{1-d}$ of them.
By the first bound in \eqref{ca:eq:direct-response},
$\|\widehat\nabla_h\cS_hq-\nabla_h\cS_hq\|_{2,E_h}
\le(Ch^dh^{1-d})^{1/2}C\trinorm{q}_h\le Ch^{1/2}\trinorm{q}_h$, which
completes the proof of \eqref{ca:eq:response}.
\end{proof}

The next lemma bounds the gradient of $\cS_hq$ in the maximum norm, with
$|\log h_{\mathcal R}|$ in place of the factor $|\log h|$ of
\eqref{ca:eq:gradient-comparison}. It holds for any number
$h_{\mathcal R}$ with $h\le h_{\mathcal R}\le1/2$ and does not use
Assumption~\ref{fi:ass:reconstruction}; it will be applied with
$h_{\mathcal R}$ the reconstruction scale.

\begin{lemma}\label{cv:lem:scaled-gradient}
Let the expansion points satisfy Assumption~\ref{ass:anchors}, let
\(0<h\le h_{\mathcal R}\le1/2\) with \(h\) sufficiently small, and let
\(q\) be a continuous piecewise \(C^1\) density. If all corrected
differences and recovered values and derivatives use the data
\((0,0,q)\), then
\begin{equation}\label{cv:eq:scaled-gradient}
 \norm{\widehat\nabla_h\cS_hq}_{\infty,E_h}
 +\max_{\sigma=\pm}
    \norm{\cG_h^\sigma\cS_hq}_{\infty,\Gamma}
 \le C|\log h_{\mathcal R}|\bigl(\norm{q}_{\infty,\Gamma}
       +h_{\mathcal R}\norm{\nabla_\Gamma q}_{\infty,\Gamma}\bigr).
\end{equation}
The constant is independent of \(h\), \(h_{\mathcal R}\), \(q\), and
the cells on which \(q\) is \(C^1\).
\end{lemma}

\begin{proof}
Let \(\kappa=\norm{q}_{\infty,\Gamma}
+h_{\mathcal R}\norm{\nabla_\Gamma q}_{\infty,\Gamma}\). We may assume
that \(\kappa\) is finite. Then \(q\) is Lipschitz, with
\(\norm{q}_{\infty,\Gamma}\le\kappa\) and
\(\norm{\nabla_\Gamma q}_{\infty,\Gamma}\le\kappa/h_{\mathcal R}\). We
combine the bound for \(\nabla\cS q\) in Lemma~\ref{ct:dini} with
Lemma~\ref{ca:lem:comparison}.

We first bound the continuous gradient. In \eqref{ct:eq:dini} of
Lemma~\ref{ct:dini}, the two bounds on \(q\) give
\(\min\{2\norm{q}_{\infty,\Gamma},
s\norm{\nabla_\Gamma q}_{\infty,\Gamma}\}
\le2\kappa\min\{1,s/h_{\mathcal R}\}\), so
\begin{equation}\label{cv:eq:continuous-scaled-gradient}
 \max_{\sigma=\pm}
   \norm{\nabla(\cS q)^\sigma}_{\infty,\Omega^\sigma}
 \le C\kappa\left(1+
       \int_0^{t_*}\frac{\min\{1,s/h_{\mathcal R}\}}{s}\dd s\right)
 \le C\kappa|\log h_{\mathcal R}|,
\end{equation}
including the one-sided limits on \(\Gamma\). The last inequality
follows by splitting the integral at \(s=h_{\mathcal R}\), since
\(|\log h_{\mathcal R}|\ge\log2\).

Next we apply Lemma~\ref{ca:lem:comparison} with \(\gamma=1/2\). The
proof of \eqref{fi:eq:rough-holder} in Lemma~\ref{fi:lem:holder} uses
only the two bounds on \(q\), with \(\kappa\) in place of
\(C_R\norm{\psi}_\infty\), and therefore
\(\norm{q}_{C^{1/2}(\Gamma)}\le C\kappa(1+h_{\mathcal R}^{-1/2})
\le C\kappa h_{\mathcal R}^{-1/2}\). Let \(r=h/h_{\mathcal R}\le1\), so
that \(h\le r\le r^{1/2}\). Inserting the three bounds on \(q\) into
\eqref{ca:eq:gradient-comparison}, we obtain
\begin{equation}\label{cv:eq:two-log-scales}
\begin{aligned}
 &\norm{\widehat\nabla_h\cS_hq-\nabla\cS q}_{\infty,E_h}
  +\max_{\sigma=\pm}
    \norm{\cG_h^\sigma\cS_hq-\nabla(\cS q)^\sigma}_{\infty,\Gamma}\\
 &\qquad\le C\kappa|\log h|\bigl(r^{1/2}+r+h\bigr)
 \le C\kappa\,r^{1/2}|\log h|
 \le C\kappa|\log h_{\mathcal R}| .
\end{aligned}
\end{equation}
The last inequality holds since
\(|\log h|=|\log h_{\mathcal R}|+\log(1/r)\) and
\(r^{1/2}\log(1/r)\le2/\mathrm e\). Together,
\eqref{cv:eq:continuous-scaled-gradient} and
\eqref{cv:eq:two-log-scales} prove \eqref{cv:eq:scaled-gradient}.
\end{proof}

\section{Stability and convergence}\label{sec:stability}\label{fi:sec:stability}\label{sec:errors}

\subsection{The reference matrix}\label{fi:sec:reference}

By Proposition~\ref{ct:operator}, the operator \(\mathcal A=I+2\theta\cK'\)
of the second-kind integral equation \eqref{eq:continuousBIE} has a
bounded inverse on \(C(\Gamma)\). Replacing the discrete adjoint double-layer operator
\(\Kh\) in the BIE matrix of \eqref{eq:reconstruction-system} by
\(\cK'\) gives the reference matrix
\begin{equation}\label{fi:eq:reference-matrix}
 \widetilde A_h=I+2\theta \cQ_\Gamma\cK'\mathcal R.
\end{equation}
For \(\mathcal R=\mathcal R_\Gamma\), it is the collocation matrix of \(\mathcal A\)
with piecewise linear trial functions.

\begin{lemma}\label{fi:lem:reference}
Suppose Assumption~\ref{fi:ass:reconstruction} holds, and fix
\(0<\gamma<1\). There is \(\varepsilon_*>0\) such that, for \(h_{\mathcal R}\le\varepsilon_*\), the
reference matrix is invertible and
\begin{equation}\label{fi:eq:reference-inverse}
 \norm{(\widetilde A_h)^{-1}}_{\infty\to\infty}
 \le M_*,
 \qquad
 M_*=1+4|\theta|C_R
          \norm{\cK'}_{C\to C}\norm{\mathcal A^{-1}}_{C\to C}.
\end{equation}
The constant \(\varepsilon_*\) is independent of \(h\), \(h_\Gamma\),
and \(h_{\mathcal R}\), and depends on \(\mathcal R\) only through
\(C_R\) and \(\varepsilon_0\).
\end{lemma}

\begin{proof}
Let \(\cL=2\theta \cQ_\Gamma\cK'\), which maps \(C(\Gamma)\) to nodal
vectors, so that \(\widetilde A_h=I+\cL\mathcal R\). We first bound the
inverse of the operator
\(I+\mathcal R\cL=I+2\theta\mathcal R\cQ_\Gamma\cK'\) on \(C(\Gamma)\)
and then transfer the bound to \(\widetilde A_h\).

Since \(I+\mathcal R\cL-\mathcal A=2\theta(\mathcal R\cQ_\Gamma-I)\cK'\),
\eqref{fi:eq:holder-consistency} in Lemma~\ref{fi:lem:holder} applied to
\(\cK'v\), followed by \eqref{ct:eq:K-holder} in
Proposition~\ref{ct:operator}, gives
\begin{equation}\label{fi:eq:function-reference-error}
 \norm{(I+\mathcal R\cL-\mathcal A)v}_{\infty,\Gamma}
 \le2|\theta|C_\gamma h_{\mathcal R}^\gamma\norm{\cK'v}_{C^\gamma(\Gamma)}
 \le C_1|\theta|h_{\mathcal R}^\gamma\norm{v}_{\infty,\Gamma},
 \qquad v\in C(\Gamma).
\end{equation}
We choose \(\varepsilon_*\le \varepsilon_0\) with
\(\norm{\mathcal A^{-1}}_{C\to C}C_1|\theta|\varepsilon_*^\gamma\le1/2\). Then
\(\norm{\mathcal A^{-1}(I+\mathcal R\cL-\mathcal A)}_{C\to C}\le1/2\)
for \(h_{\mathcal R}\le\varepsilon_*\), and a Neumann series for the
second factor in
\(I+\mathcal R\cL
 =\mathcal A[I+\mathcal A^{-1}(I+\mathcal R\cL-\mathcal A)]\)
gives
\(\norm{(I+\mathcal R\cL)^{-1}}_{C\to C}\le2\norm{\mathcal A^{-1}}_{C\to C}\).

Next we transfer this bound to \(\widetilde A_h\). Multiplying out shows
that \(I-\cL(I+\mathcal R\cL)^{-1}\mathcal R\) is a right inverse of the
square matrix \(\widetilde A_h=I+\cL\mathcal R\), so \(\widetilde A_h\)
is invertible and
\begin{equation}\label{fi:eq:inverse-transfer}
 (\widetilde A_h)^{-1}
 =I-\cL(I+\mathcal R\cL)^{-1}\mathcal R.
\end{equation}
(The same identity relates a collocation matrix to the corresponding
projection operator on \(C(\Gamma)\)
\cite[Lemma~3.4.1 and (3.4.84)]{Atkinson1997}.) Since
\(\norm{\cQ_\Gamma}=1\), we have
\(\norm{\cL}\le2|\theta|\,\norm{\cK'}_{C\to C}\), and
\(\norm{\mathcal R}\le C_R\) by \eqref{fi:eq:R1}. With the bound for
\((I+\mathcal R\cL)^{-1}\), \eqref{fi:eq:inverse-transfer} gives
\[
 \norm{(\widetilde A_h)^{-1}}_{\infty\to\infty}
 \le1+2|\theta|\,\norm{\cK'}_{C\to C}\cdot2\norm{\mathcal A^{-1}}_{C\to C}\cdot C_R
 =M_* .
\qedhere
\]
\end{proof}

\subsection{Stability of the BIE matrix}
\label{fi:sec:cartesian-stability}

The BIE matrix \(A_h=I+2\theta \cQ_\Gamma\Kh\mathcal R\) of
\eqref{eq:reconstruction-system} differs from the reference matrix by
\(2\theta \cQ_\Gamma(\Kh-\cK')\mathcal R\).
Lemma~\ref{ca:lem:comparison} bounds this difference in terms of \(h\)
and the ratio \(h/h_{\mathcal R}\).

\begin{proposition}[Uniform stability]\label{fi:thm:stability}
Suppose Assumptions~\ref{ass:anchors}
and~\ref{fi:ass:reconstruction} hold. There are
\(\rho_0>0\), \(h_0>0\), and \(\varepsilon_*>0\) such that
\begin{equation}\label{fi:eq:stable-scales}
       0<h\le h_0,\qquad 0<h_\Gamma\le h_{\mathcal R}\le \varepsilon_*,
       \qquad h/h_{\mathcal R}\le\rho_0
\end{equation}
implies that \(A_h\) is invertible and
\begin{equation}\label{fi:eq:actual-inverse}
       \norm{A_h^{-1}}_{\infty\to\infty}\le2M_*,
\end{equation}
with \(M_*\) as in \eqref{fi:eq:reference-inverse}. The constants
\(\rho_0\), \(h_0\), and \(\varepsilon_*\) are independent of \(h\),
\(h_\Gamma\), and \(h_{\mathcal R}\), and depend on \(\mathcal R\) only
through \(C_R\) and \(\varepsilon_0\).
\end{proposition}

\begin{proof}
We fix \(0<\gamma<1\) and take \(\varepsilon_*\) from
Lemma~\ref{fi:lem:reference}, so that \eqref{fi:eq:reference-inverse}
holds. We take \(h_0\) small enough for the estimates of
Section~\ref{ca:section}.

We first bound the difference \(A_h-\widetilde A_h\). Let
\(\norm{\psi}_\infty\le1\), and let \(q=\mathcal R\psi\), a continuous
piecewise \(C^1\) density. By \eqref{fi:eq:R1} and
\eqref{fi:eq:rough-holder} in Lemma~\ref{fi:lem:holder},
\[
 \norm{q}_{\infty,\Gamma}\le C_R,\qquad
 \norm{\nabla_\Gamma q}_{\infty,\Gamma}\le C_R/h_{\mathcal R},\qquad
 \norm{q}_{C^\gamma(\Gamma)}\le C_\gamma(1+h_{\mathcal R}^{-\gamma}).
\]
Since \((A_h-\widetilde A_h)\psi=2\theta \cQ_\Gamma(\Kh-\cK')q\),
\[
\begin{aligned}
 \norm{(A_h-\widetilde A_h)\psi}_\infty
 &\le2\norm{\Kh q-\cK'q}_{\infty,\Gamma}
  \le C\bigl(h^\gamma\norm{q}_{C^\gamma(\Gamma)}
        +h\norm{\nabla_\Gamma q}_{\infty,\Gamma}
        +h\norm{q}_{\infty,\Gamma}\bigr)\\
 &\le C\bigl[h^\gamma(1+h_{\mathcal R}^{-\gamma})+h/h_{\mathcal R}+h\bigr].
\end{aligned}
\]
The first inequality uses \(\norm{\cQ_\Gamma}=1\) and \(|\theta|\le1\),
the second is \eqref{ca:eq:comparison} in
Lemma~\ref{ca:lem:comparison}, and the third uses the bounds for \(q\).
Since \(h\le h^\gamma\), taking the supremum over \(\psi\) gives
\begin{equation}\label{fi:eq:cartesian-perturbation}
 \norm{A_h-\widetilde A_h}_{\infty\to\infty}
 \le C_2\bigl[(h/h_{\mathcal R})^\gamma+h/h_{\mathcal R}+h^\gamma\bigr].
\end{equation}

Next we choose \(\rho_0\) and decrease \(h_0\), if necessary, so
that \(M_*C_2(\rho_0^\gamma+\rho_0)\le\tfrac14\) and
\(M_*C_2h_0^\gamma\le\tfrac14\). Under \eqref{fi:eq:stable-scales},
\eqref{fi:eq:reference-inverse} and
\eqref{fi:eq:cartesian-perturbation} give
\[
 \norm{(\widetilde A_h)^{-1}
       (A_h-\widetilde A_h)}_{\infty\to\infty}
 \le M_*C_2(\rho_0^\gamma+\rho_0+h_0^\gamma)
 \le\tfrac12 .
\]
A Neumann series for the second factor in
\(A_h=\widetilde A_h[I+(\widetilde A_h)^{-1}(A_h-\widetilde A_h)]\)
bounds its inverse by \(2\), and \eqref{fi:eq:reference-inverse} gives
\eqref{fi:eq:actual-inverse}.
\end{proof}

\subsection{Proof of the main theorem}\label{cv:sec:density}\label{cv:sec:values}

\begin{proof}[Proof of Theorem~\ref{thm:convergence}]
We take \(\rho_0\), \(h_0\), and \(\varepsilon_*\) from
Proposition~\ref{fi:thm:stability}, decrease \(\rho_0\) if necessary
so that \(\rho_0\le1\), and set \(h_*=\min\{h_0,\varepsilon_*\}\). By \eqref{cv:eq:main-condition}
and Assumption~\ref{fi:ass:reconstruction},
\begin{equation}\label{cv:eq:scales}
 h\le h_{\mathcal R}\le h_0,\qquad
 h_\Gamma\le h_{\mathcal R}\le\min\{\varepsilon_*,\tfrac12\},\qquad
 h/h_{\mathcal R}\le\rho_0 .
\end{equation}
This implies \eqref{fi:eq:stable-scales}, so
Proposition~\ref{fi:thm:stability} applies: \(A_h\) is invertible and
satisfies \eqref{fi:eq:actual-inverse}, and the discrete BIE has a
unique solution. Since \(s^2\) and \(s^2|\log s|\) are increasing for
\(0<s\le1/2\), \eqref{cv:eq:scales} also gives
\begin{equation}\label{cv:eq:scale-absorb}
 h^2+h_{\mathcal R}^2\le2h_{\mathcal R}^2,\qquad
 h^2|\log h|+h_{\mathcal R}^2|\log h_{\mathcal R}|
 \le2h_{\mathcal R}^2|\log h_{\mathcal R}|.
\end{equation}

We write the nodal error and the reconstruction error of the exact
density as
\begin{equation}\label{cv:eq:error-components}
 \delta=\varphi_h-\cQ_\Gamma\varphi,\qquad
 \eta=\mathcal R\cQ_\Gamma\varphi-\varphi.
\end{equation}
We first prove the bound for the density in \eqref{cv:eq:main-interface}.
Proposition~\ref{ct:regularity} gives
\(\varphi\in C^{3,\alpha}(\Gamma)\) and piecewise \(C^{4,\alpha}\)
regularity of \(u_0\) and \(\cS\varphi\). By \eqref{fi:eq:R2} with
\(f=\varphi\), and \(h\le h_{\mathcal R}\),
\begin{equation}\label{cv:eq:exact-reconstruction}
 \norm{\eta}_{\infty,\Gamma}\le Ch_{\mathcal R}^2,\qquad
 \norm{\nabla_\Gamma \eta}_{\infty,\Gamma}\le Ch_{\mathcal R},\qquad
 \trinorm{\eta}_h\le Ch_{\mathcal R}^2.
\end{equation}

To bound \(\delta\), we compare the discrete BIE with the second-kind
integral equation \eqref{eq:continuousBIE}. We apply
Proposition~\ref{ca:prop:prescribed} to \(v=\cS\varphi\) with data
\((0,0,\varphi)\), so that \(v_h=\cS_h\varphi\), and to \(v=u_0\) with
data \((\tilde f,g,0)\), so that \(v_h=u_{0,h}\). By their definitions
in Section~\ref{sec:schur}, \(\Kh\varphi\) and \(\zeta_h\) are the
averages over \(\sigma=\pm\) of the recovered normal derivatives of
\(\cS_h\varphi\) and \(u_{0,h}\).
The averages of the exact normal derivatives are
\(\avg{\partial_n\cS\varphi}=\cK'\varphi\) and
\(\avg{\partial_n u_0}=\zeta\). Thus
\begin{equation}\label{cv:eq:rhs-error}
 \norm{\Kh\varphi-\cK'\varphi}_{\infty,\Gamma}\le Ch^2,\qquad
 \norm{\zeta_h-\zeta}_{\infty,\Gamma}\le Ch^2,\qquad
 \norm{b_h-\cQ_\Gamma b}_\infty\le Ch^2.
\end{equation}
The last bound follows from the second, since the flux jump $j$ is
sampled exactly and therefore
\(b_h-\cQ_\Gamma b=-2\theta \cQ_\Gamma(\zeta_h-\zeta)\) by
\eqref{eq:reconstruction-system} and \eqref{eq:continuousBIE}.
Sampling \eqref{eq:continuousBIE} at the interface nodes gives
\(\cQ_\Gamma\varphi+2\theta \cQ_\Gamma\cK'\varphi=\cQ_\Gamma b\). Since
\(\mathcal R\cQ_\Gamma\varphi=\varphi+\eta\) by
\eqref{cv:eq:error-components}, it follows that
\[
 A_h\cQ_\Gamma\varphi
 =\cQ_\Gamma\varphi+2\theta \cQ_\Gamma\Kh(\varphi+\eta)
 =\cQ_\Gamma b+2\theta \cQ_\Gamma\bigl[(\Kh-\cK')\varphi+\Kh \eta\bigr].
\]
Subtracting this from \(A_h\varphi_h=b_h\),
we obtain
\begin{equation}\label{cv:eq:density-residual}
 A_h\delta
 =b_h-\cQ_\Gamma b
   -2\theta \cQ_\Gamma\bigl[
       (\Kh-\cK')\varphi+\Kh \eta\bigr].
\end{equation}
Since \(\Kh \eta\) is the average of the two recovered normal derivatives of
\(\cS_h\eta\), Lemma~\ref{ca:lem:response} gives
\(\norm{\Kh \eta}_{\infty,\Gamma}\le C\trinorm{\eta}_h\). By the inverse
bound \eqref{fi:eq:actual-inverse}, then
\eqref{cv:eq:density-residual} with \eqref{cv:eq:rhs-error} and the
bound for \(\Kh\eta\), and finally \eqref{cv:eq:exact-reconstruction},
\begin{equation}\label{cv:eq:nodal-error}
 \norm{\delta}_\infty\le2M_*\norm{A_h\delta}_\infty
 \le C(h^2+\trinorm{\eta}_h)\le C(h^2+h_{\mathcal R}^2),
\end{equation}
which, with \eqref{cv:eq:scale-absorb}, proves the bound for the density.

Next we prove the remaining bounds in \eqref{cv:eq:main} and \eqref{cv:eq:main-interface}. By
\eqref{cv:eq:error-components}, the reconstructed density
\(q_h=\mathcal R\varphi_h\) satisfies
\(q_h-\varphi=\eta+\mathcal R\delta\). Let
\(w_h=\cP_h(\tilde f,g,\varphi;u_{\partial\Omega})\) be the Cartesian solution with the
exact density. By linearity,
\begin{equation}\label{cv:eq:solution-split}
 u_h-\cQ_hu
   =(w_h-\cQ_hu)+\cS_h\eta+\cS_h\mathcal R\delta.
\end{equation}
The three terms carry the data \((\tilde f,g,\varphi)\), \((0,0,\eta)\), and
\((0,0,\mathcal R\delta)\). The recovered values and derivatives are
jointly linear in the grid values and the data, so they split in the
same way. Proposition~\ref{ca:prop:prescribed}, applied to
\(v=u=u_0+\cS\varphi\) with data \((\tilde f,g,\varphi)\), bounds the
contribution of the first term by \(Ch^2\).
Lemma~\ref{ca:lem:response} bounds those of the second and third by
\(C\trinorm{\eta}_h\) and \(C\trinorm{\mathcal R\delta}_h\). By
\eqref{fi:eq:R1}, \eqref{cv:eq:nodal-error}, and \(h\le h_{\mathcal R}\),
\(\trinorm{\mathcal R\delta}_h
\le C(1+h/h_{\mathcal R})\norm{\delta}_\infty
\le C(h^2+h_{\mathcal R}^2)\). With
\eqref{cv:eq:exact-reconstruction}, this gives
\begin{equation}\label{cv:eq:omega-error}
 \trinorm{q_h-\varphi}_h\le\trinorm{\eta}_h+\trinorm{\mathcal R\delta}_h
 \le C(h^2+h_{\mathcal R}^2).
\end{equation}
Thus the remaining terms on the left of \eqref{cv:eq:main} and \eqref{cv:eq:main-interface} are at most
\(C(h^2+\trinorm{\eta}_h+\trinorm{\mathcal R\delta}_h)
\le C(h^2+h_{\mathcal R}^2)\le Ch_{\mathcal R}^2\), by
\eqref{cv:eq:scale-absorb}.

Next we prove \eqref{cv:eq:main-bulk-gradient}, again with the three
terms of \eqref{cv:eq:solution-split}. Proposition~\ref{ca:prop:prescribed}
bounds \(\norm{\nabla_h(w_h-\cQ_hu)}_{\infty,E_h}\) by
\(Ch^2|\log h|\). Since \(h\le h_{\mathcal R}\),
Lemma~\ref{cv:lem:scaled-gradient} applies to \(q=\eta\) and to
\(q=\mathcal R\delta\), with \(h_{\mathcal R}\) the reconstruction
scale. By the first line of \eqref{ca:eq:direct-response} and
\eqref{cv:eq:scaled-gradient},
\[
 \norm{\nabla_h\cS_hq}_{\infty,E_h}
 \le\norm{\widehat\nabla_h\cS_hq}_{\infty,E_h}+C\trinorm{q}_h
 \le C|\log h_{\mathcal R}|\bigl(\norm{q}_{\infty,\Gamma}
       +h_{\mathcal R}\norm{\nabla_\Gamma q}_{\infty,\Gamma}\bigr) .
\]
The second inequality also uses
\(\trinorm{q}_h\le\norm{q}_{\infty,\Gamma}
+h_{\mathcal R}\norm{\nabla_\Gamma q}_{\infty,\Gamma}\) and
\(|\log h_{\mathcal R}|\ge\log2\). The last factor is at most
\(Ch_{\mathcal R}^2\) for \(q=\eta\), by
\eqref{cv:eq:exact-reconstruction}, and at most
\(C\norm{\delta}_\infty\) for \(q=\mathcal R\delta\), by
\eqref{fi:eq:R1}. With the bound for the first term,
\[
 \norm{\nabla_h(u_h-\cQ_hu)}_{\infty,E_h}
 \le C\bigl[h^2|\log h|+(h_{\mathcal R}^2+\norm{\delta}_\infty)|\log h_{\mathcal R}|\bigr]
 \le C(h^2|\log h|+h_{\mathcal R}^2|\log h_{\mathcal R}|),
\]
where the second inequality follows from \eqref{cv:eq:nodal-error} and
\(h^2|\log h_{\mathcal R}|\le h^2|\log h|\). With
\eqref{cv:eq:scale-absorb}, this proves
\eqref{cv:eq:main-bulk-gradient}.
\end{proof}

\section{Numerical experiments}\label{sec:checks}\label{sec:testsetup}
\begingroup
\renewcommand{\floatpagefraction}{0.6}
\renewcommand{\topfraction}{0.9}
\renewcommand{\textfraction}{0.08}
\widowpenalty=10000
\clubpenalty=10000

We test the method in two and three dimensions on the unit box
$\Omega=(0,1)^d$ with coefficients $\beta^-=1$ and $\beta^+=3$ and a
centered interface $\Gamma$ (Figure~\ref{fig:geometry}). In two
dimensions, $\Gamma$ is either the circle or the ellipse
\[
 (x-\tfrac12)^2+(y-\tfrac12)^2=r_\Gamma^2,\quad r_\Gamma=0.3,
 \qquad\text{or}\qquad
 \frac{(x-\tfrac12)^2}{0.3^2}+\frac{(y-\tfrac12)^2}{0.4^2}=1 .
\]
On the circle, we use the harmonic polar solution about
$(\tfrac12,\tfrac12)$,
\begin{equation}\label{eq:circleexact}
u(r,\vartheta)=-\frac{r_\Gamma}6\cos(3\vartheta)
\begin{cases}(r/r_\Gamma)^3,&r<r_\Gamma,\\(r_\Gamma/r)^3,&r>r_\Gamma,\end{cases}
\end{equation}
which has $\tilde f=g=0$ and exact density $\varphi=\cos(3\vartheta)$; on
the ellipse, we take
\begin{equation}\label{eq:ellipse-manufactured}
u^-(x,y)=\mathrm e^x\cos y,\qquad
u^+(x,y)=\sin(2\pi x)\cos(2\pi y)+x^2+y^2.
\end{equation}
In three dimensions, $\Gamma$ is the sphere of radius $0.3$ centered at
$(\tfrac12,\tfrac12,\tfrac12)$ or the ellipsoid
\[
 \frac{(x_1-\tfrac12)^2}{0.2^2}+\frac{(x_2-\tfrac12)^2}{0.3^2}
 +\frac{(x_3-\tfrac12)^2}{0.4^2}=1,
\]
with exact solution
\[
 u^-=\mathrm e^{x_1}\cos x_2+0.2x_3^2,\qquad
 u^+=\sin(\pi x_1)\cos(\pi x_2)\cos(\pi x_3)+x_1^2+0.5x_2^2+0.7x_3^2.
\]
Source terms, interface jumps, and Dirichlet boundary data are evaluated
from $u^\pm$.

\begin{figure}[!htbp]\centering
\begin{subfigure}[t]{0.24\linewidth}\includegraphics[width=\linewidth]{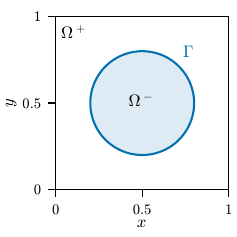}\caption{}\end{subfigure}\hfill
\begin{subfigure}[t]{0.24\linewidth}\includegraphics[width=\linewidth]{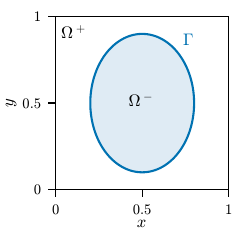}\caption{}\end{subfigure}\hfill
\begin{subfigure}[t]{0.24\linewidth}\includegraphics[width=\linewidth]{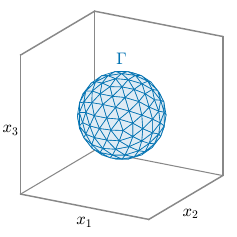}\caption{}\end{subfigure}\hfill
\begin{subfigure}[t]{0.24\linewidth}\includegraphics[width=\linewidth]{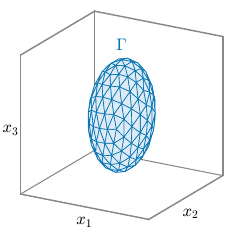}\caption{}\end{subfigure}
\caption{The domain $\Omega$ and the interface $\Gamma$ in the tests: (a) the circle, (b) the ellipse, (c) the sphere, and (d) the ellipsoid.}\label{fig:geometry}
\end{figure}

The Cartesian grid has $N$ subintervals in each coordinate direction,
so that $h=1/N$, and the expansion points are closest points on
$\Gamma$. For $d=2$, the $M$ interface nodes are equally spaced in
arclength, and $h_\Gamma=|\Gamma|/M$. For $d=3$, the triangulation of
the sphere is obtained from an icosahedron by repeated uniform
refinement, with the new vertices projected radially onto the sphere,
and the triangulation of the ellipsoid is its image under the affine
map that takes the sphere to the ellipsoid. On both surfaces,
$h_\Gamma$ is the length of the longest edge and $\pi_{h_\Gamma}$ is the
radial projection from the center; the triangulations are shape regular
and quasiuniform at all levels of refinement. The Cartesian Poisson
problems are solved by fast sine transforms. The discrete BIE
$A_h\varphi_h=b_h$ is solved by restarted GMRES without preconditioning,
with relative tolerance $10^{-12}$. The iteration converged in every
run, and the residual $R_A=\|A_h\varphi_h-b_h\|_\infty$ is well below
the discretization error.

We report the errors estimated in Theorem~\ref{thm:convergence}: the
error $E_u$ of the grid solution and its gradient error $E_{\nabla,2}$
in \eqref{cv:eq:main}, the density error $E_\varphi$ and the error
$E_{\partial n}$ of the normal derivatives in
\eqref{cv:eq:main-interface}, and the maximum gradient error
$E_{\nabla,\infty}$ in \eqref{cv:eq:main-bulk-gradient}. The maximum over
$\Gamma$ in $E_{\partial n}$ is evaluated at the interface nodes and at a
finer set of points. In Figures~\ref{fig:unfiltered}
and~\ref{fig:filtered} the two meshes are refined at a fixed ratio
$h/h_\Gamma$, and the errors are plotted against $\max\{h,h_\Gamma\}$,
which is then proportional to $h_{\mathcal R}$. The reference lines show
the rates $h_{\mathcal R}^2$ and $h_{\mathcal R}^2|\log h_{\mathcal R}|$
of these estimates.

\subsection{Convergence without filtering}\label{sec:testA}

We first take $\mathcal R=\mathcal R_\Gamma$, so that
$h_{\mathcal R}=h_\Gamma$, and refine the two meshes together with
$h/h_\Gamma\simeq0.8$. Five meshes are used on each interface, with
$N=32,\ldots,512$ for $d=2$. The errors are shown in
Figure~\ref{fig:unfiltered}. On all four interfaces, $E_u$ and
$E_{\nabla,2}$ decrease at second order. The interface errors $E_\varphi$
and $E_{\partial n}$ are also of second order, although they decrease less
regularly from one mesh to the next. The maximum gradient error
$E_{\nabla,\infty}$ also decreases at about second order, in agreement
with \eqref{cv:eq:main-bulk-gradient}. The number of
GMRES iterations does not grow as the meshes are refined.

\begin{figure}[!htbp]\centering
\includegraphics[width=\linewidth]{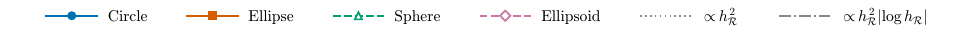}\par\smallskip
\begin{subfigure}[t]{0.32\linewidth}\includegraphics[width=\linewidth]{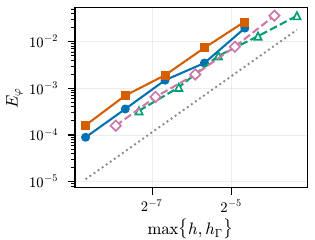}\caption{}\end{subfigure}\hfill
\begin{subfigure}[t]{0.32\linewidth}\includegraphics[width=\linewidth]{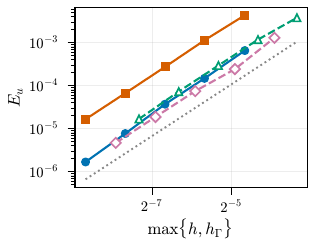}\caption{}\end{subfigure}\hfill
\begin{subfigure}[t]{0.32\linewidth}\includegraphics[width=\linewidth]{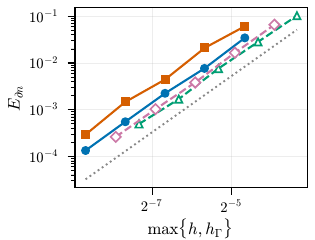}\caption{}\end{subfigure}
\par\medskip
\begin{subfigure}[t]{0.32\linewidth}\includegraphics[width=\linewidth]{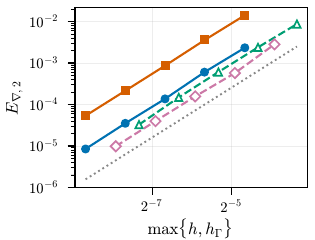}\caption{}\end{subfigure}\hfill
\begin{subfigure}[t]{0.32\linewidth}\includegraphics[width=\linewidth]{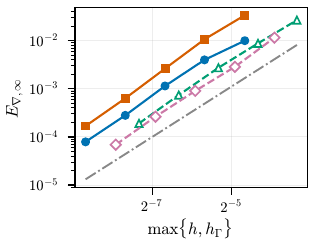}\caption{}\end{subfigure}\hfill
\begin{subfigure}[t]{0.32\linewidth}\includegraphics[width=\linewidth]{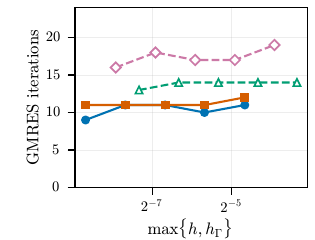}\caption{}\end{subfigure}
\caption{Convergence without filtering at $h/h_\Gamma\simeq0.8$ on the four interfaces. (a)--(e) The errors $E_\varphi$, $E_u$, $E_{\partial n}$, $E_{\nabla,2}$, and $E_{\nabla,\infty}$ against $\max\{h,h_\Gamma\}$; the reference lines show the rates of Theorem~\ref{thm:convergence}. (f) The number of GMRES iterations.}\label{fig:unfiltered}
\end{figure}

\subsection{Dependence on the mesh ratio}\label{sec:testD}

We next vary the mesh ratio. On the circle, we fix the Cartesian grid
at $N=512$ and refine the interface mesh from $h_\Gamma=64h$ to
$h_\Gamma=h/16$, without filtering. The errors are shown in
Figure~\ref{fig:ratio-errors}. For $h_\Gamma>h$, $E_u$ and
$E_{\partial n}$ decrease at second order in $h_\Gamma$, and $E_\varphi$
decreases more slowly. For $h_\Gamma\le h$, the three errors remain
nearly constant, at the level determined by the Cartesian grid, up to the
largest ratio $h/h_\Gamma=16$. The accuracy of the method without
filtering is thus determined by $\max\{h,h_\Gamma\}$ and is not lost when
$h_\Gamma$ is much smaller than $h$.

The conditioning of the discrete BIE, in contrast, depends on the mesh
ratio. Figures~\ref{fig:ratio-condition} and~\ref{fig:ratio-inverse}
show the $2$-norm condition number $\kappa_2(A_h)$ and the norm
$\|A_h^{-1}\|_{\infty\to\infty}$ on the circle for $N=32$ and $N=64$,
computed from the assembled matrices. Without filtering, both quantities
increase with $h/h_\Gamma$ once $h_\Gamma<h$, and so does the number of
GMRES iterations. The values on the two grids nearly coincide, so that
the growth depends on the mesh ratio and not on $h$. With either filter
and $c=1$ in \eqref{eq:filt-definition}, $\kappa_2(A_h)$ and
$\|A_h^{-1}\|_{\infty\to\infty}$ remain bounded over the whole range of
ratios, in agreement with Proposition~\ref{fi:thm:stability}.

\begin{figure}[!htbp]\centering
\begin{subfigure}[t]{0.32\linewidth}\includegraphics[width=\linewidth]{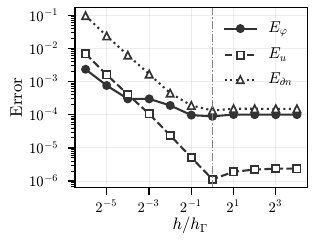}\caption{}\label{fig:ratio-errors}\end{subfigure}\hfill
\begin{subfigure}[t]{0.32\linewidth}\includegraphics[width=\linewidth]{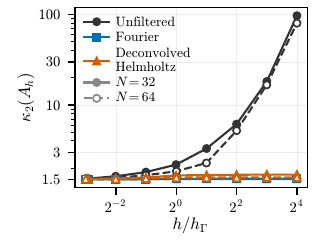}\caption{}\label{fig:ratio-condition}\end{subfigure}\hfill
\begin{subfigure}[t]{0.32\linewidth}\includegraphics[width=\linewidth]{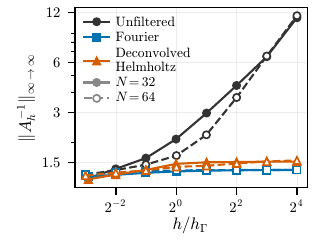}\caption{}\label{fig:ratio-inverse}\end{subfigure}
\caption{Dependence on the mesh ratio $h/h_\Gamma$ on the circle. (a) The errors $E_\varphi$, $E_u$, and $E_{\partial n}$ without filtering for $N=512$; the vertical line marks $h_\Gamma=h$. (b) The condition number $\kappa_2(A_h)$ and (c) the norm $\|A_h^{-1}\|_{\infty\to\infty}$, without filtering and with the two filters for $c=1$, for $N=32$ and $N=64$.}\label{fig:mesh-ratio}
\end{figure}

\subsection{Convergence with filtering}\label{sec:testB}

Finally, we test the filtered method when the interface mesh is finer
than the Cartesian grid. We take $c=1$ in \eqref{eq:filt-definition}, so
that $h_{\mathcal R}=h$, and refine the two meshes at a fixed ratio:
$h/h_\Gamma\simeq2$ and $8$ on the circle, with both filters, and
$h/h_\Gamma\simeq3.4$ and $6.7$ on the sphere, with the deconvolved
Helmholtz filter. The unfiltered method is run on the same meshes for
comparison.

\begin{figure}[!htbp]\centering
\includegraphics[width=\linewidth]{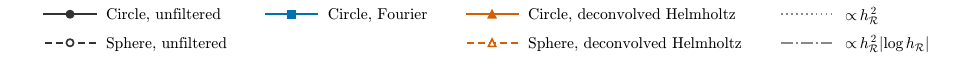}\par\smallskip
\begin{subfigure}[t]{0.32\linewidth}\includegraphics[width=\linewidth]{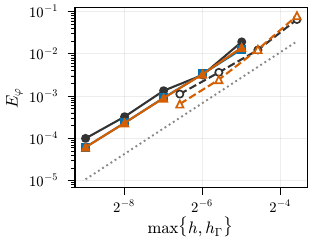}\caption{}\end{subfigure}\hfill
\begin{subfigure}[t]{0.32\linewidth}\includegraphics[width=\linewidth]{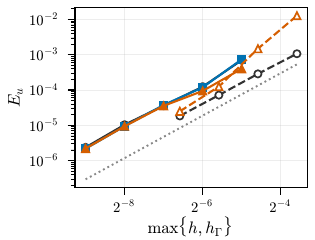}\caption{}\end{subfigure}\hfill
\begin{subfigure}[t]{0.32\linewidth}\includegraphics[width=\linewidth]{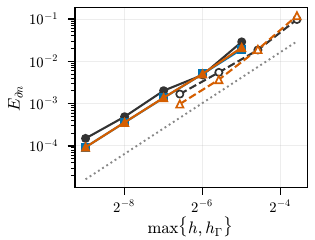}\caption{}\end{subfigure}
\par\medskip
\begin{subfigure}[t]{0.32\linewidth}\includegraphics[width=\linewidth]{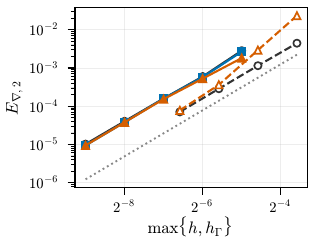}\caption{}\end{subfigure}\hfill
\begin{subfigure}[t]{0.32\linewidth}\includegraphics[width=\linewidth]{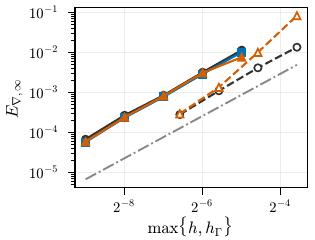}\caption{}\end{subfigure}\hfill
\begin{subfigure}[t]{0.32\linewidth}\includegraphics[width=\linewidth]{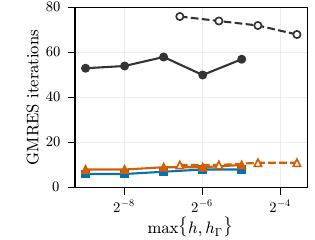}\caption{}\end{subfigure}
\caption{Convergence with filtering for $c=1$, on the circle at $h/h_\Gamma\simeq8$ and on the sphere at $h/h_\Gamma\simeq6.7$, compared with the unfiltered method on the same meshes. (a)--(e) The errors $E_\varphi$, $E_u$, $E_{\partial n}$, $E_{\nabla,2}$, and $E_{\nabla,\infty}$ against $\max\{h,h_\Gamma\}$; the reference lines show the rates of Theorem~\ref{thm:convergence}. (f) The number of GMRES iterations.}\label{fig:filtered}
\end{figure}

Figure~\ref{fig:filtered} shows the results for the larger ratio on each
interface. On the circle, the errors with either filter are of second
order and of nearly the same size as without filtering. On the sphere,
filtering increases $E_u$ and the gradient errors on the coarse grids, on which the filter width
$h_{\mathcal R}=h$ is not small compared with the radius. The difference
decreases under refinement, and on the finest grid the errors are close
to those of the unfiltered method. On both interfaces, the filtered
method needs at most $11$ GMRES iterations on every mesh, compared with
$50$ to $76$ without filtering. The results at the smaller ratios
$h/h_\Gamma\simeq2$ and $3.4$ are similar, except that the unfiltered
method needs fewer iterations.
\FloatBarrier
\endgroup
\section{Concluding remarks}\label{sec:scope}

We have proved stability in the maximum norm and second-order
convergence, in two and three dimensions, for an interface-augmented
finite difference method in which the interface unknown is stored on a
mesh independent of the Cartesian grid. Without filtering, the inverse of
the BIE matrix is bounded uniformly in $h$ and $h_\Gamma$ when $h$,
$h_\Gamma$, and $h/h_\Gamma$ are sufficiently small. With a
reconstruction of the density at the scale
$h_{\mathcal R}=\max\{h_\Gamma,h/c\}$ that satisfies
Assumption~\ref{fi:ass:reconstruction}, and with $c$ sufficiently small,
no restriction on $h/h_\Gamma$ is needed, and the errors are
$O(h^2+h_\Gamma^2)$.

The stability proof compares the BIE matrix with the continuous
second-kind integral equation, using H\"older estimates for the
single-layer potential and estimates for the discrete Green function. We
expect that the same argument applies to boundary value problems on
irregular domains, and to other elliptic systems in which the interface
unknown satisfies a second-kind equation. Methods in which the augmented
variable is a Lagrange multiplier, such as fictitious-domain methods
\cite{GlowinskiPanPeriaux1994} and rigid-body immersed boundary
formulations \cite{KallemovBhallaGriffithDonev2016}, usually lead to an
equation of the first kind, and their analysis would require different
arguments. Moving interface problems are a natural direction for future
work.

\appendix
\section{Verification of the reconstruction assumption in two dimensions}\label{app:filters}

In this appendix $d=2$. We show that the Fourier filter and the
deconvolved Helmholtz filter of Section~\ref{sec:reconstruction} satisfy
\eqref{fi:eq:R1} and \eqref{fi:eq:R2} for every filter width
$h_{\mathcal R}\ge h_\Gamma$, with a constant $C_R$ independent of $h$,
$h_\Gamma$, and $h_{\mathcal R}$.
Assumption~\ref{fi:ass:reconstruction} then holds for both filters with
$\varepsilon_0=\tfrac12$. Since neither $C_R$ nor $\varepsilon_0$
depends on the parameter $c$ in \eqref{eq:filt-definition},
Theorem~\ref{thm:convergence} applies to both filters for every
$0<c\le\rho_0$. The interface nodes are equally spaced in arclength, so
both filters are Fourier filters: each multiplies the Fourier
coefficients of $\mathcal R_\Gamma\psi$ by a symbol. A Fourier filter is
also a convolution, and the bounds we need in the maximum norm are
bounds for its kernel.

We identify functions on $\Gamma$ with $|\Gamma|$-periodic functions of
the arclength $s$, so that $|\nabla_\Gamma q|=|\partial_sq|$. For
$f\in C^2(\Gamma)$ we have
$\norm{\partial_s^2f}_{\infty,\Gamma}\le C\norm{f}_{C^2(\Gamma)}$, as in
the proof of Lemma~\ref{fi:lem:triangles}. We also use the standard
bounds for piecewise linear interpolation on intervals of length
$h_\Gamma$,
\begin{equation}\label{app:eq:interp}
\begin{gathered}
 \norm{\mathcal R_\Gamma\psi}_{\infty,\Gamma}\le\norm{\psi}_\infty,\\
 \norm{\mathcal R_\Gamma \cQ_\Gamma f-f}_{\infty,\Gamma}\le\tfrac18h_\Gamma^2\norm{\partial_s^2f}_{\infty,\Gamma},
 \qquad
 \norm{\partial_s(\mathcal R_\Gamma \cQ_\Gamma f-f)}_{\infty,\Gamma}\le\tfrac12h_\Gamma\norm{\partial_s^2f}_{\infty,\Gamma} .
\end{gathered}
\end{equation}
The last bound holds at the nodes as well, because the derivative
assigned there by \eqref{eq:nodal-derivative} is the average of the two
adjacent slopes.

Both filters have the following form. Let $\mu$ be a finite signed
measure on $\R$: either $\varrho(y)\dd y$ with an integrable function
$\varrho$, or a sum of point masses $g_j$ at the points $jh_\Gamma$,
$j\in\mathbb Z$, with $\sum_j|g_j|<\infty$. For a continuous periodic
function $q$, let
\begin{equation}\label{app:eq:conv}
 \mathcal F q(s)=\int_{\R}q(s-y)\dd\mu(y) .
\end{equation}
Then $\mathcal F$ multiplies the Fourier coefficient of $q$ at the
wavenumber $\xi_k=2\pi k/|\Gamma|$ by
$\widehat\mu(\xi_k)=\int_{\R}\mathrm e^{-\mathrm i\xi_ky}\dd\mu(y)$. If
$q$ is also piecewise $C^1$ with breakpoints at the interface nodes, then
$\partial_s(\mathcal Fq)=\mathcal F(\partial_sq)$. For point masses, the
derivatives at the nodes are understood here as the averages of the
one-sided limits, as in \eqref{eq:nodal-derivative}.

\begin{proposition}\label{app:prop:conv}
Let $h_{\mathcal R}\ge h_\Gamma$. Suppose that $\mu$ is even and that,
for some constant $C_\mu$ and every nodal vector $\psi$,
\begin{equation}\label{app:eq:moments}
\begin{gathered}
 \int_{\R}\dd\mu=1,\qquad |\mu|(\R)\le C_\mu,\qquad
 \int_{\R}y^2\dd|\mu|(y)\le C_\mu h_{\mathcal R}^2,\\
 \norm{\partial_s(\mathcal F\mathcal R_\Gamma\psi)}_{\infty,\Gamma}
 \le C_\mu h_{\mathcal R}^{-1}\norm{\psi}_\infty .
\end{gathered}
\end{equation}
Then the reconstruction $\mathcal R=\mathcal F\mathcal R_\Gamma$
satisfies \eqref{fi:eq:R1} and \eqref{fi:eq:R2} with a constant $C_R$
that depends only on $C_\mu$ and $\Gamma$.
\end{proposition}

\begin{proof}
We first prove \eqref{fi:eq:R1}. Since $|\mu|(\R)\le C_\mu$, the
definition \eqref{app:eq:conv} gives
$\norm{\mathcal Fq}_{\infty,\Gamma}\le C_\mu\norm{q}_{\infty,\Gamma}$,
and also
$\norm{\partial_s(\mathcal Fq)}_{\infty,\Gamma}
\le C_\mu\norm{\partial_sq}_{\infty,\Gamma}$ when $q$ is piecewise $C^1$
as above. The first of these bounds with $q=\mathcal R_\Gamma\psi$ and
the first bound in \eqref{app:eq:interp} give
$\norm{\mathcal R\psi}_{\infty,\Gamma}\le C_\mu\norm{\psi}_\infty$.
Together with the last condition in \eqref{app:eq:moments}, this is
\eqref{fi:eq:R1} with the constant $2C_\mu$.

For \eqref{fi:eq:R2}, we write
$\mathcal R\cQ_\Gamma f-f=\mathcal F e+(\mathcal F f-f)$, where
$e=\mathcal R_\Gamma \cQ_\Gamma f-f$ is the interpolation error. By the
two bounds for $\mathcal F$ above, \eqref{app:eq:interp}, and
$h_\Gamma\le h_{\mathcal R}$,
\[
 \norm{\mathcal F e}_{\infty,\Gamma}
 +h_{\mathcal R}\norm{\partial_s(\mathcal F e)}_{\infty,\Gamma}
 \le C_\mu\bigl(\norm{e}_{\infty,\Gamma}
   +h_{\mathcal R}\norm{\partial_se}_{\infty,\Gamma}\bigr)
 \le C_\mu h_{\mathcal R}^2\norm{\partial_s^2f}_{\infty,\Gamma} .
\]
For the second term, we use that $\mu$ is even and $\int\dd\mu=1$, so
that
\[
 \mathcal F f(s)-f(s)
 =\int_{\R}\bigl[f(s-y)-f(s)+y\,\partial_sf(s)\bigr]\dd\mu(y),
 \quad
 \partial_s(\mathcal F f-f)(s)
 =\int_{\R}\bigl[\partial_sf(s-y)-\partial_sf(s)\bigr]\dd\mu(y) .
\]
By Taylor's theorem, the brackets are at most
$\tfrac12y^2\norm{\partial_s^2f}_{\infty,\Gamma}$ and
$|y|\norm{\partial_s^2f}_{\infty,\Gamma}$ in absolute value. Moreover,
$\int|y|\dd|\mu|\le(|\mu|(\R)\int y^2\dd|\mu|)^{1/2}\le C_\mu h_{\mathcal R}$
by the Cauchy--Schwarz inequality. Hence
$\norm{\mathcal F f-f}_{\infty,\Gamma}
+h_{\mathcal R}\norm{\partial_s(\mathcal F f-f)}_{\infty,\Gamma}
\le\tfrac32C_\mu h_{\mathcal R}^2\norm{\partial_s^2f}_{\infty,\Gamma}$.
Adding the two bounds and using
$\norm{\partial_s^2f}_{\infty,\Gamma}\le C\norm{f}_{C^2(\Gamma)}$ gives
\eqref{fi:eq:R2}.
\end{proof}

\paragraph{The Fourier filter.}
The profile $w$ of \eqref{eq:filt-profile} is smooth and even, vanishes
outside $(-1,1)$, and satisfies $w(0)=1$. Its inverse Fourier transform
$\varrho(x)=\frac1{2\pi}\int_{\R}w(\xi)\mathrm e^{\mathrm i\xi x}\dd\xi$
is therefore a real, even Schwartz function. Let
$\varrho_{\mathcal R}(x)=h_{\mathcal R}^{-1}\varrho(x/h_{\mathcal R})$,
and let $\mu$ be the measure $\varrho_{\mathcal R}(y)\dd y$. By Fourier
inversion, $\widehat\mu(\xi)=w(h_{\mathcal R}\xi)$, so
\eqref{app:eq:conv} is the Fourier filter of
Section~\ref{sec:reconstruction}. The measure $\mu$ is even, with
$\int\dd\mu=w(0)=1$, $|\mu|(\R)=\|\varrho\|_{L^1}$, and
$\int y^2\dd|\mu|(y)=h_{\mathcal R}^2\|x^2\varrho\|_{L^1}$. It remains to
check the last condition in \eqref{app:eq:moments}. Differentiating
$\mathcal F q(s)=\int\varrho_{\mathcal R}(s-y)q(y)\dd y$ under the
integral sign and using
$\|\varrho_{\mathcal R}'\|_{L^1}=h_{\mathcal R}^{-1}\|\varrho'\|_{L^1}$,
we obtain
\[
 \norm{\partial_s(\mathcal F\mathcal R_\Gamma\psi)}_{\infty,\Gamma}
 \le h_{\mathcal R}^{-1}\|\varrho'\|_{L^1}
     \norm{\mathcal R_\Gamma\psi}_{\infty,\Gamma}
 \le h_{\mathcal R}^{-1}\|\varrho'\|_{L^1}\norm{\psi}_\infty .
\]
Thus Proposition~\ref{app:prop:conv} applies with
$C_\mu=\max\{\|\varrho\|_{L^1},\|x^2\varrho\|_{L^1},\|\varrho'\|_{L^1}\}$,
which depends only on $w$.

\paragraph{The deconvolved Helmholtz filter.}
On the uniform periodic interface mesh, the matrices in
\eqref{eq:helmholtz-two} are circulant,
\[
 (M_{\Gamma}v)_\ell=\tfrac16h_\Gamma(v_{\ell-1}+4v_\ell+v_{\ell+1}),
 \qquad
 (S_{\Gamma}v)_\ell=h_\Gamma^{-1}(2v_\ell-v_{\ell-1}-v_{\ell+1}),
\]
with indices modulo $M$. The vectors
$(\mathrm e^{\mathrm i\theta\ell})_{\ell=1}^M$ with $\theta=2\pi k/M$,
$k=1,\ldots,M$, form a basis of eigenvectors of both matrices, with the
eigenvalues $\tfrac13h_\Gamma(2+\cos\theta)$ and
$h_\Gamma^{-1}(2-2\cos\theta)$. Hence $H$ multiplies each of them by
\[
 \eta(\theta)=\frac{2+\cos\theta}{3\,\tau(\theta)},\qquad
 \tau(\theta)=\frac{2+\cos\theta}3
  +\frac{h_{\mathcal R}^2}{h_\Gamma^2}(2-2\cos\theta)
  =\frac{1-2r\cos\theta+r^2}{(1-r)^2},
\]
where $r\in(0,1)$ is the solution of
$r/(1-r)^2=h_{\mathcal R}^2/h_\Gamma^2-\tfrac16$. The formula
$\sum_{j\in\mathbb Z}r^{|j|}\mathrm e^{-\mathrm ij\theta}
=(1-r^2)/(1-2r\cos\theta+r^2)$ for the Poisson kernel gives the Fourier
series of $1/\tau$, and hence that of $\eta$:
\begin{equation}\label{app:eq:p}
 \eta(\theta)=\sum_{j\in\mathbb Z}p_j\mathrm e^{-\mathrm ij\theta},
 \qquad p_j=\tfrac23t_j+\tfrac16(t_{j-1}+t_{j+1}),
 \qquad t_j=\frac{1-r}{1+r}\,r^{|j|} .
\end{equation}
Thus $H$ and the convolution with the weights $p_j$ agree on a basis,
and therefore, for every nodal vector $\psi$, extended $M$-periodically
in the index,
\begin{equation}\label{app:eq:H}
 (H\psi)_\ell=\sum_{j\in\mathbb Z}p_j\psi_{\ell-j} .
\end{equation}
The weights $p_j$ are positive and even, and $\sum_jp_j=\eta(0)=1$.
Since the sequences $t_j$ and $\tfrac16,\tfrac23,\tfrac16$ are even and
sum to one, the second moment of $p_j$ is the sum of their second
moments, and the differences of $p_j$ are averages of those of $t_j$.
With $\sum_{j\ge1}j^2r^j=r(1+r)/(1-r)^3$ and the definition of $r$, this
gives
\begin{equation}\label{app:eq:T-bounds}
 \sum_{j\in\mathbb Z}j^2p_j
 =\frac{2r}{(1-r)^2}+\frac13=\frac{2h_{\mathcal R}^2}{h_\Gamma^2},
 \qquad
 \sum_{j\in\mathbb Z}|p_j-p_{j-1}|
 \le\sum_{j\in\mathbb Z}|t_j-t_{j-1}|
 =\frac{2(1-r)}{1+r}
 \le2\sqrt{6/5}\,\frac{h_\Gamma}{h_{\mathcal R}} .
\end{equation}
The last step uses
$(1-r)^2\le\tfrac65h_\Gamma^2/h_{\mathcal R}^2$, which follows from
the definition of $r$ and $h_{\mathcal R}\ge h_\Gamma$. In other words,
$H$ averages the nodal values with positive weights over a distance
comparable to $h_{\mathcal R}$.

We now turn to the deconvolved filter. By \eqref{app:eq:H},
$\bigl((2H-H^2)\psi\bigr)_\ell=\sum_jg_j\psi_{\ell-j}$ with
$g_j=2p_j-\sum_ip_{j-i}p_i$. Shifting the index of a nodal vector by
$j$ translates its interpolant by $jh_\Gamma$. Hence
$\mathcal R_\Gamma(2H-H^2)\psi=\mathcal F\mathcal R_\Gamma\psi$, where
$\mathcal F$ is the filter \eqref{app:eq:conv} and $\mu$ is the sum of
the point masses $g_j$ at the points $jh_\Gamma$. We check the
conditions \eqref{app:eq:moments}. The sequence $g_j$ is even, and
$\sum_jg_j=2-1=1$. Moreover, $|g_j|\le2p_j+\sum_ip_{j-i}p_i$, and the
second moment of $\sum_ip_{j-i}p_i$ is twice that of $p_j$. With
\eqref{app:eq:T-bounds},
\[
 |\mu|(\R)=\sum_{j\in\mathbb Z}|g_j|\le3,\qquad
 \int_{\R}y^2\dd|\mu|(y)=h_\Gamma^2\sum_{j\in\mathbb Z}j^2|g_j|
 \le h_\Gamma^2\,(2+2)\,\frac{2h_{\mathcal R}^2}{h_\Gamma^2}
 =8h_{\mathcal R}^2 .
\]
For the last condition, note that $\mathcal F\mathcal R_\Gamma\psi$ is
piecewise linear. Its derivative is
$h_\Gamma^{-1}\sum_j(g_j-g_{j-1})\psi_{\ell+1-j}$ on
$(s_\ell,s_{\ell+1})$ and, by \eqref{eq:nodal-derivative}, the average
of the two adjacent values at a node. Since
$g_j-g_{j-1}=2(p_j-p_{j-1})-\sum_i(p_{j-i}-p_{j-1-i})p_i$ and
$\sum_ip_i=1$, the last bound in \eqref{app:eq:T-bounds} gives
\[
 \norm{\partial_s(\mathcal F\mathcal R_\Gamma\psi)}_{\infty,\Gamma}
 \le h_\Gamma^{-1}\sum_{j\in\mathbb Z}|g_j-g_{j-1}|\,\norm{\psi}_\infty
 \le3h_\Gamma^{-1}\sum_{j\in\mathbb Z}|p_j-p_{j-1}|\,\norm{\psi}_\infty
 \le6\sqrt{6/5}\,h_{\mathcal R}^{-1}\norm{\psi}_\infty .
\]
Thus Proposition~\ref{app:prop:conv} applies with $C_\mu=8$.

\section*{Acknowledgments}
The author thanks Wenjun Ying, from whom the author learned the
kernel-free boundary integral method, and Yoichiro Mori and Te-Sheng Lin
for earlier discussions on this topic.

\section*{Use of AI tools}
In preparing this paper the author used the AI assistant Claude
(Anthropic), through the Claude Code tool. It was used to edit the
language and organization of the text, to help draft and check the
written proofs, to typeset the formulas, and to write the scripts that
run the numerical experiments and draw the figures. The author has
reviewed all of this material and is responsible for the content of the
paper.

\bibliographystyle{plainnat}
\bibliography{manuscript}
\end{document}